\documentclass[11pt]{article}
\usepackage[T1]{fontenc}
\usepackage[utf8]{inputenc}
\usepackage{amsmath,amssymb,amsthm,microtype,array}
\usepackage[colorlinks=true,linkcolor=blue,citecolor=blue,urlcolor=blue]{hyperref}
\newtheorem{theorem}{Theorem}[section]
\newtheorem{lemma}[theorem]{Lemma}
\newtheorem{proposition}[theorem]{Proposition}
\newtheorem{corollary}[theorem]{Corollary}
\theoremstyle{definition}
\newtheorem{definition}[theorem]{Definition}

\newtheorem{question}[theorem]{Question}
\newtheorem{example}[theorem]{Example}
\newcommand{\R}{\mathbb R}
\newcommand{\T}{\mathbb T}
\newcommand{\N}{\mathbb N}
\newcommand{\Z}{\mathbb Z}
\newcommand{\cc}{\mathfrak c}
\newcommand{\full}[1]{\cite[#1]{PVGfull}}
\newcommand{\two}[1]{\cite[#1]{PVGtwo}}
\title{Further results on pseudotopological vector groups on the real line, II}
\author{Irina Yaroshevskaya}
\date{}
\hypersetup{pdftitle={Further results on pseudotopological vector groups on the real line, II},pdfauthor={Irina Yaroshevskaya}}
\begin{document}
\maketitle

\begin{abstract}
A pseudotopological vector group (PVG) is a real vector space with a notion of convergence for filters in which addition is continuous, and so is multiplication by each fixed scalar. Scalar multiplication need not be continuous in both variables at once. This article continues earlier work on PVGs on the real line.

We first study group topologies between the Bohr and the Euclidean topology that induce the Bohr topology on parts of a lacunary ideal. A sequence $\delta_k\to0$ determines which parts, through a set of coefficients. The finest such topology was known for one very sparse sequence.

Let $\delta_k=2^{-L_k}$ with increasing integers $L_k$. The known description of the finest topology holds exactly when the sequence has a property called rigidity, so two earlier open questions become one. If there are only countably many coefficients, the sequence is rigid exactly when the gaps $L_{k+1}-L_k$ are bounded.

We also give a sufficient condition for rigidity. Suppose that the distance from $L_k$ to the next square above it is at least $ck^{2+\eta}$, with $c,\eta>0$. Then the sequence is rigid exactly when the distance from $L_k$ to the square below it tends to infinity, and exactly when there are uncountably many coefficients. For example, $2^{-(4^k+k)}$ is rigid and $2^{-(4^k+1)}$ is not. The exponent $2$ cannot be lowered: some sequence is not rigid although its coefficients form a set of Hausdorff dimension $1$.

We decide rigidity when $L_k$ is eventually a quartic polynomial with integer coefficients and a square leading coefficient, and give further criteria and obstructions.

Finally, we replace the numbers $2^{n^2}$ that define the lacunary ideal by other sequences, compare different bases, study the geometric sequences $q^n$, and add observations and arithmetic examples.
\end{abstract}

\tableofcontents

\section{Introduction}\label{sec:intro}
The following articles come before this one.
\begin{itemize}
\item The full version~\cite{PVGfull} studies PVGs on the real line. The same study is also presented in two shorter parts, \cite{PVGI} and~\cite{PVGII}.
\item \emph{Further results on pseudotopological vector groups on the real line}~\cite{PVGtwo} studies group topologies between the Bohr and the Euclidean topology, asks for which sets of coefficients they induce the Bohr topology on parts of the lacunary ideal, and gives a Fr\'echet--Urysohn PVG that is not pretopological.
\end{itemize}

Section~\ref{sec:setting} fixes the notation and Section~\ref{sec:recalled} recalls the results used as a starting point. Section~\ref{sec:rigid} shows that for dyadic sequences the finest topology that serves $A(\delta)$ has the form found for the sparse sequence exactly when the sequence is rigid, and decides rigidity for some classes of sequences; it ends with the finest topology for a countable group of coefficients (Section~\ref{sec:countfinest}). Section~\ref{sec:arith} gives further observations and arithmetic examples, Section~\ref{sec:other} replaces the numbers $2^{n^2}$ by other sequences, Section~\ref{sec:measure} sharpens a construction with a measure, Section~\ref{sec:lean} describes the formalization, and Section~\ref{sec:open} states the questions.

Statement numbers cited from~\cite{PVGfull} and~\cite{PVGtwo} are those of the versions in the bibliography. The recalled statements are quoted and not proved again.

Coarse and minimal convergence structures on groups were studied earlier by Fri\v{c} and Zanolin~\cite{FZ90,FZ97}. The second paper refers to an unpublished talk \emph{Minimal pseudotopological groups} (Prague, 1988) that the author has not seen. The classification of the Hausdorff coarsenings of the real Bohr pseudotopology by real subspaces of the compactification, recalled from~\cite{PVGfull}, is not claimed here to be absent from that work, and it has not been compared with it.

Many of the results have been checked in Lean~4; Section~\ref{sec:lean} lists them and what is not formalized. They have not been reviewed by a referee.

\section{Notation}\label{sec:setting}
The notation is that of~\cite{PVGtwo}.

\medskip
\noindent\textbf{Topologies on the line.} We write $\tau_E$ for the Euclidean topology and $\tau_B$ for the Bohr topology of $\R$. For $u\in\R$ let $\lVert u\rVert$ be the distance from $u$ to the nearest integer, and let $\T=\R/\Z$. We write $\cc=\lvert\R\rvert$.

\medskip
\noindent\textbf{The lacunary set.} Put $s_n=2^{n^2}$ and $S=\{0\}\cup\{\pm s_n:n\ge1\}$. The \emph{lacunary ideal} $\mathcal I_S$ consists of the subsets of the sets $[-m,m]+a_1S+\dots+a_kS$. The \emph{lacunary PVG} $\xi$ is the convergence in which $F\to x$ if $F$ converges to $x$ in $\tau_B$ and has a member in $\mathcal I_S$.

\medskip
\noindent\textbf{Serving.} A group topology $\gamma$ on $(\R,+)$ with $\tau_B\subsetneq\gamma\subseteq\tau_E$ \emph{serves} a set $A\subseteq\R$ if it induces the Bohr topology on $J_a=[-1,1]+aS+(-a)S$ for every $a\in A$.

\medskip
\noindent\textbf{The topologies $\gamma_\delta$.} Let $\delta=(\delta_k)_{k\ge1}$ be a bounded real sequence. The group topology $\gamma_\delta$ has at $0$ the base of the sets
\[
\{x:\ \lVert\omega_jx\rVert<\eta\ (j\le r),\ \ \sup_k\lVert\delta_kx\rVert<\eta\},\qquad\omega_1,\dots,\omega_r\in\R,\ \eta>0.
\]
For $\delta_k\to0$ put $A(\delta)=\{a\in\R:\sup_n\lVert a\delta_ks_n\rVert\to0\}$ and, for $\varepsilon>0$,
\[
U(\varepsilon)=\{x\in\R:\ \lVert\delta_kx\rVert\le\varepsilon\text{ for all }k\}.
\]

\medskip
\noindent\textbf{The sparse sequence.} Put $\ell_1=8$, $L_k=\ell_k^2+\ell_k$, $\ell_{k+1}=L_k^2$ and $\delta_k=2^{-L_k}$.

\medskip
\noindent\textbf{The parity topologies.} Let $\delta_k\to0$ and $\theta\in\T^{\N}$. Let $m_k(x)=\lfloor\delta_kx+\frac12\rfloor$ and $\Phi_\theta(x)=\sum_km_k(x)\,\theta_k\in\T$. The group topology $\gamma_{\delta,\theta}$ has at $0$ the base of the sets
\[
\{x\in B:\ \lVert\delta_kx\rVert\le\varepsilon\text{ for all }k,\ \lVert\Phi_\theta(x)\rVert\le\eta\},
\]
where $B$ is a neighbourhood of $0$ for $\tau_B$, $0<\varepsilon\le\frac15$ and $\eta>0$ \two{Theorem~7.18}.

\section{Results used as a starting point}\label{sec:recalled}
All statements in this section are from~\cite{PVGtwo}.

\subsection{Which sets can be served}
\begin{itemize}
\item Let $\tau_B\subseteq\gamma\subseteq\tau_E$. The set $H_\gamma=\{a:aS\text{ is }\gamma\text{-totally bounded}\}$ is a subgroup of $\R$, and $a\in H_\gamma$ if and only if $\gamma$ induces the Bohr topology on $J_a$ \two{Theorem~7.1}.
\item Let $\gamma\subseteq\tau_E$ be not precompact and $T\subseteq\R$ unbounded. The numbers $a$ for which $aT$ is $\gamma$-totally bounded lie in countably many closed null sets \two{Theorem~5.1}. So no group topology strictly above $\tau_B$ and below $\tau_E$ serves $\R$ \two{Theorem~5.3}.
\item A set can be served if and only if there is a group topology $\gamma_0\subseteq\tau_E$ that is not precompact, has a countable base at $0$ and makes $aS$ totally bounded for every $a$ in the set \two{Proposition~7.3}.
\item For the sparse sequence there is a number $c$ such that no group topology serves $A(\delta)\cup\{c\}$ \two{Theorem~7.8}.
\item For the sparse sequence the groups $2^{-m}A(\delta)=A(2^m\delta)$ increase, each of them is served by $\gamma_{2^m\delta}$, and their union is not served by any group topology \two{Corollary~7.13}.
\end{itemize}

\subsection{The finest topology that serves a set}
\begin{itemize}
\item If a set can be served, then among the group topologies that serve it there is a finest one \two{Proposition~7.15}.
\end{itemize}
The remaining statements of this list concern the sparse sequence $\delta$.
\begin{itemize}
\item Let $\gamma\subseteq\tau_E$ be a group topology in which $aS$ is totally bounded for all $a\in A(\delta)$. For every $\gamma$-neighbourhood $V$ of $0$ there are $\varepsilon>0$ and a finite set $F$ with $U(\varepsilon)\subseteq F+V$ \two{Theorem~7.11}.
\item $\gamma_\delta$ is the finest locally quasi-convex group topology that serves $A(\delta)$ \two{Theorem~7.16, Corollary~7.19}.
\item There are exactly $2^{\cc}$ group topologies that serve $A(\delta)$ and are finer than $\gamma_\delta$ \two{Theorem~7.21}.
\item The finest group topology that serves $A(\delta)$ is the topology generated by all the $\gamma_{\delta,\theta}$, $\theta\in\T^{\N}$ \two{Theorem~7.23}.
\item A group topology $\gamma$ serves $A(\delta)$ if and only if $\tau_B\subsetneq\gamma$ and $\gamma$ is contained in that topology \two{Corollary~7.24}.
\end{itemize}
Neither the conclusion of \two{Theorem~7.11} nor the description of \two{Theorem~7.23} holds for every sequence $\delta_k\to0$ \two{Remarks~7.14 and~7.25}.

\subsection{A Fr\'echet--Urysohn PVG}
For $N\ge1$ put $S_N=\{0\}\cup\{\pm s_n:n\ge N\}$, and for $a=(a_1,\dots,a_r)\in\R^r$, $r\ge0$, put $B_a(N)=(-\frac1N,\frac1N)+a_1S_N+\dots+a_rS_N$. Say that an ultrafilter $U$ on $\R$ converges to $x$ if there is $a$ such that $x+B_a(N)\in U$ for all $N$, and that a filter converges to $x$ if every ultrafilter finer than it does. This convergence $\zeta$ is a Hausdorff PVG, coarser than the Euclidean one, in which $s_n\to0$. It is Fr\'echet--Urysohn and not pretopological \two{Theorem~8.2}.

Since $s_n\to0$ in $\zeta$ and $(s_n)$ is unbounded, any two nonempty open sets of the topological modification of $\zeta$ intersect \full{Theorem~11.15}. Two consequences follow. A continuous map from $(\R,\zeta)$ into a Hausdorff space is constant, because two different values would have disjoint neighbourhoods, and their preimages would be disjoint nonempty open sets. And a group topology in which all $\zeta$-convergent filters converge is indiscrete: if $U\ne\R$ were a neighbourhood of $0$, take a symmetric open neighbourhood $V$ of $0$ with $V-V\subseteq U$ and $a\notin U$; then $V$ and $a+V$ are disjoint.

\section{Rigidity and the finest serving topology}\label{sec:rigid}
Throughout this section $\delta=(\delta_k)$ is a sequence with $\delta_k\to0$ and infinitely many nonzero terms. Then $\gamma_\delta$ serves $A(\delta)$ \two{Lemma~4.1, Proposition~4.2, Theorem~7.1}, so there is a finest topology that serves $A(\delta)$ \two{Proposition~7.15}.

The passage from traces to total boundedness is general. Let $\beta$ be a precompact group topology on an abelian group $H$, let $A\subseteq H$, and let $W\subseteq H$ contain $(A-A)\cap B$ for some $\beta$-neighbourhood $B$ of $0$. Then $A\subseteq F+W$ for a finite set $F\subseteq A$. Indeed, take a $\beta$-neighbourhood $U$ of $0$ with $U-U\subseteq B$. Finitely many sets $f+U$ cover $H$; choose a point in each of the sets $A\cap(f+U)$ that is not empty, and let $F$ consist of these points. If $x$ and $y$ lie in $A\cap(f+U)$, then $x-y\in(A-A)\cap(U-U)\subseteq W$. Consequently, if a group topology $\gamma$ on $H$ induces on $A-A$ the same topology as $\beta$, then $A$ is totally bounded for $\gamma$. For $H=\R$, $\beta=\tau_B$ and $A=aS$ this is the passage from the traces on $J_a$ to the total boundedness of $aS$ \full{Proposition~16.4}, since $aS-aS\subseteq J_a$.

\begin{definition}\label{def:rigid}
Call $\delta$ \emph{rigid} if the conclusion of \two{Theorem~7.11} holds for it: whenever $\gamma\subseteq\tau_E$ is a group topology in which $aS$ is totally bounded for all $a\in A(\delta)$, and $V$ is a $\gamma$-neighbourhood of $0$, there are $\varepsilon>0$ and a finite set $F$ with $U(\varepsilon)\subseteq F+V$.
\end{definition}

The sparse sequence is rigid \two{Theorem~7.11}, and the sequence of \two{Remark~7.14} is not. Let $\gamma^\circ$ be the topology generated by all the parity topologies $\gamma_{\delta,\theta}$. Each $\gamma_{\delta,\theta}$ serves $A(\delta)$ \two{Theorem~7.18}, so $\gamma^\circ$ is contained in the finest topology that serves $A(\delta)$. The question is when the two are equal.

\noindent\textbf{Finitely many terms do not matter.} Let $\delta'$ be obtained from $\delta$ by deleting finitely many terms. Then $\delta$ is rigid if and only if $\delta'$ is rigid. Indeed $A(\delta')=A(\delta)$, and $U(\varepsilon)$ for $\delta$ is contained in $U'(\varepsilon)$, the set for $\delta'$; so rigidity of $\delta'$ implies that of $\delta$. Conversely, let $\delta$ be rigid, let $\gamma$ and $V$ be as in Definition~\ref{def:rigid}, and take $\eta$ and $F$ with $U(\eta)\subseteq F+V$. The deleted terms give finitely many characters $x\mapsto\delta_kx$ modulo $1$. So there is a finite set $R\subseteq U'(\eta/2)$ such that for every $x\in U'(\eta/2)$ some $r\in R$ has $\lVert\delta_k(x-r)\rVert\le\eta$ for all deleted $k$. For the other $k$ this holds because $x,r\in U'(\eta/2)$. So $x-r\in U(\eta)$ and $U'(\eta/2)\subseteq R+F+V$.

\noindent\textbf{A constant factor does not matter.} Let $\lambda\ne0$ be real. Then $\delta$ is rigid if and only if the sequence $\lambda\delta=(\lambda\delta_k)$ is rigid. Indeed $A(\lambda\delta)=\lambda^{-1}A(\delta)$, and $U(\varepsilon)$ for $\lambda\delta$ is $\lambda^{-1}U(\varepsilon)$. Let $\delta$ be rigid, let $\gamma$ and $V$ be as in Definition~\ref{def:rigid} for $\lambda\delta$, and let $\gamma'$ be the image of $\gamma$ under $x\mapsto\lambda x$. Then $\gamma'\subseteq\tau_E$, and $bS$ is totally bounded for $\gamma'$ when $b\in A(\delta)$. So $U(\varepsilon)\subseteq F+\lambda V$ for some $\varepsilon$ and some finite $F$, that is, $\lambda^{-1}U(\varepsilon)\subseteq\lambda^{-1}F+V$. For the converse replace $\lambda$ by $\lambda^{-1}$. In particular, adding one integer to all the exponents $L_k$ does not change whether $2^{-L_k}$ is rigid.

\subsection{The description implies rigidity}

\begin{theorem}\label{thm:descrigid}
If $\gamma^\circ$ is the finest topology that serves $A(\delta)$, then $\delta$ is rigid.
\end{theorem}
\begin{proof}
Let $\gamma$ be as in Definition~\ref{def:rigid}. The topology generated by $\gamma$ and $\gamma_\delta$ serves $A(\delta)$, because total boundedness passes to the topology generated by two group topologies. So it is contained in $\gamma^\circ$. Hence a $\gamma$-neighbourhood $V$ of $0$ contains a set
\[
\{x\in B:\ \lVert\delta_kx\rVert\le\eta'\text{ for all }k,\ \lVert\Phi_{\theta^{(i)}}(x)\rVert\le\eta\text{ for }i\le p\}
\]
with $B$ a neighbourhood of $0$ for $\tau_B$. Take $\varepsilon\le\min(\eta'/2,\frac1{10})$. Since $\tau_B$ is precompact and $\T^p$ is compact, $U(\varepsilon)$ is a finite union of sets such that for any two points $x,y$ of one of them $x-y\in B$ and $\lVert\Phi_{\theta^{(i)}}(x)-\Phi_{\theta^{(i)}}(y)\rVert\le\eta$ for $i\le p$. For such $x,y$ we have $m_k(x-y)=m_k(x)-m_k(y)$ for all $k$, so $\Phi_{\theta^{(i)}}(x-y)=\Phi_{\theta^{(i)}}(x)-\Phi_{\theta^{(i)}}(y)$, and $x-y$ lies in the displayed set. Choosing one point in each of the finitely many sets gives $F$.
\end{proof}

\subsection{Dyadic sequences}
From now on $\delta_k=2^{-L_k}$ with positive integers $L_1<L_2<\cdots$. The next theorem rests, as \two{Theorem~7.23} does, on the theorem of Kalton and Roberts~\cite[Theorem~4.1]{KaltonRoberts}.

\begin{theorem}\label{thm:rigiddesc}
Let $\delta$ be rigid.
\begin{enumerate}
\item[\textup{(a)}] $\gamma_\delta$ is the finest locally quasi-convex group topology that serves $A(\delta)$.
\item[\textup{(b)}] The finest group topology that serves $A(\delta)$ is $\gamma^\circ$.
\item[\textup{(c)}] A group topology $\gamma$ serves $A(\delta)$ if and only if $\tau_B\subsetneq\gamma\subseteq\gamma^\circ$.
\end{enumerate}
\end{theorem}
\begin{proof}
These are \two{Theorem~7.16, Theorem~7.23 and Corollary~7.24} for the sparse sequence, and the proofs given there apply. They use the sparse sequence in two ways only. The first is the conclusion of \two{Theorem~7.11}, which is the assumption here. The second, in the proof of \two{Theorem~7.23}, is that the exponents $L_k$ are increasing integers: the coordinates $x=\sum_{k\ge0}d_ke_k+s$ used there, with $e_k=2^{L_k}$ for $k\ge1$ and box widths $R_k$ that vanish when $L_{k+1}-L_k$ is small, are defined for every such sequence.

We record the estimates on these coordinates, the only place where the exponents enter. Put $g_k=L_{k+1}-L_k\ge1$, let $\varepsilon$ be as in that proof, take an integer $a$ with $2^{-a}\le\min(\varepsilon/3,\frac1{20})$ and an integer $q\ge a+3$, and put $h=2^{-q}$, $e_0=h$, $R_0=2^{L_1+q-a-1}$, and for $k\ge1$ let $e_k=2^{L_k}$, with $R_k=2^{g_k-a-1}$ if $g_k\ge a+1$ and $R_k=0$ otherwise. For finitely supported integers $d=(d_k)_{k\ge0}$ let $x(d)=\sum_kd_ke_k$.

First, if $|d_k|\le2R_k$ for all $k$, then $x(d)\in U(3\cdot2^{-a})$: in $\delta_jx(d)$ the terms with $k\ge j$ are integers, those with $1\le k<j$ add up to at most $2^{-a}\sum_{k<j}2^{L_{k+1}-L_j}\le2^{1-a}$, and the term with $k=0$ is at most $2^{-a}$.

Secondly, let $x\in U(2^{-a-3})$, $m_k=m_k(x)$ and $d_k=m_k-2^{g_k}m_{k+1}$ for $k\ge1$. Then $|d_k|\le(2^{g_k}+1)2^{-a-3}$. If $g_k\le a$, this is less than $1$, so $d_k=0$; otherwise it is at most $R_k$. Since $m_k=0$ for large $k$, we have $m_j=\sum_{k\ge j}d_k2^{L_k-L_j}$ for $j\ge1$. Let $t=x-2^{L_1}m_1$, so that $|t|\le2^{L_1-a-3}$, and let $d_0$ be an integer nearest to $t/h$. Then $|d_0|\le R_0$ and $x=x(d)+s$ with $|s|\le h/2$.

The parity lemma \two{Lemma~7.17} and the counting of topologies \two{Theorem~7.21}, which use that $L_{k+1}-L_k\to\infty$, are not needed here and are not claimed.
\end{proof}

\begin{corollary}\label{cor:equivalence}
A sequence $\delta_k=2^{-L_k}$ with increasing integers $L_k$ is rigid if and only if the finest topology that serves $A(\delta)$ is generated by the parity topologies $\gamma_{\delta,\theta}$.
\end{corollary}
\begin{proof}
Theorem~\ref{thm:descrigid} and Theorem~\ref{thm:rigiddesc}\textup{(b)}.
\end{proof}

So for these sequences the questions of \two{Question~9.7} about the description of the finest topology and about the conclusion of \two{Theorem~7.11} have the same answer.

\subsection{Which dyadic sequences are rigid?}

\begin{proposition}\label{prop:bounded}
If the gaps $L_{k+1}-L_k$ are bounded, then $U(\varepsilon)$ is bounded for some $\varepsilon>0$, and $\delta$ is rigid. Moreover $\gamma_\delta=\tau_E$ and $A(\delta)=\{0\}$.
\end{proposition}
\begin{proof}
Let $L_{k+1}-L_k\le G$, let $\varepsilon=2^{-G-3}$, and let $x\in U(\varepsilon)$. Write $\delta_kx=m_k+r_k$ with $m_k=m_k(x)$ and $|r_k|\le\varepsilon$. With $g_k=L_{k+1}-L_k$ we have $m_k-2^{g_k}m_{k+1}=2^{g_k}r_{k+1}-r_k$, which has absolute value less than $1$. So $m_k=2^{g_k}m_{k+1}$. Since $m_k=0$ for large $k$, all $m_k$ vanish, and $|x|\le\varepsilon2^{L_1}$. Hence $U(\varepsilon)$ is bounded. A bounded set is totally bounded for every group topology contained in $\tau_E$, so $\delta$ is rigid. For $0<\eta\le\varepsilon$ the same argument gives $|x|\le\eta2^{L_1}$ for $x\in U(\eta)$, so $\gamma_\delta=\tau_E$. Finally $aS$ is totally bounded for $\gamma_\delta$ when $a\in A(\delta)$, hence bounded, so $a=0$.
\end{proof}

\subsection{Countably many coefficients}
The next lemma is the tool. It says that a point that is far from the lacunary set can be seen by a character that is almost invisible on finitely many dilates of that set.

\textbf{Relation to known results.} Every countable subgroup of the circle can be characterized by a sequence of integers: it consists of the points at which the corresponding sequence of characters tends to $0$~\cite{BDS}, and the same holds for countable subgroups of metrizable compact abelian groups~\cite{BSW}. Such theorems give convergence at each point of the subgroup separately. Here more is needed: for each fixed $a$ the numbers $\lVert ay_is_n\rVert$ must tend to $0$ uniformly in all $n$, and at the same time $y_ix_i$ must stay near $\frac12$ for points $x_i$ taken from the sets $U(\varepsilon)$. The lemma below refines the construction of small frequencies in \two{Lemmas~4.4 and~4.5}.

\begin{lemma}\label{lem:tune}
Let $a_1,\dots,a_r\in\R$ and $\rho>0$. There is $Q\ge1$ with the following property. If $x\ge Q$ and for every $n$ either $Qs_n\le x$ or $Qx\le s_n$, then there is $y$ with $|yx-\frac12|\le\frac18$ and $\lVert a_iys_n\rVert\le\rho$ for all $i\le r$ and all $n$.
\end{lemma}
\begin{proof}
By \two{Lemma~4.4} there is $L$ such that every closed interval of length $L$ contains an integer $p$ with $\lVert a_ip\rVert<\rho/2$ for all $i\le r$. Put $K=L+1$ and $\Lambda=1+\sum_i|a_i|$, take $N$ with $s_{n+1}/s_n\ge4\Lambda K/\rho$ for all $n\ge N$, and let $Q>\max\{1,16K,\Lambda/\rho,4\Lambda K/\rho,s_N\}$. Let $x$ be as stated, let $n_1$ be the least $n$ with $s_n>x$, and put $t=1/(2x)$. Then $Qs_n\le x$ for $n<n_1$ and $Qx\le s_{n_1}$; moreover $n_1>N$, because $s_{n_1}>x\ge Q>s_N$.

Put $y_{n_1-1}=t$. For $n\ge n_1$ choose an integer $p_n$ with $|p_n-y_{n-1}s_n|\le K$ and $\lVert a_ip_n\rVert<\rho/2$ for all $i$, and put $y_n=p_n/s_n$. Then $|y_n-y_{n-1}|\le K/s_n$. Since $s_{n+1}\ge2s_n$, the numbers $y_n$ converge to a number $y$ with $|y-y_n|\le2K/s_{n+1}$ for $n\ge n_1-1$.

For $n\ge n_1$ we have $a_iys_n=a_ip_n+a_i(y-y_n)s_n$, and the last term is at most $2\Lambda Ks_n/s_{n+1}$ in absolute value, which is at most $\rho/2$ because $n>N$. For $n<n_1$,
\[
|a_iys_n|\le\Lambda ts_n+\Lambda|y-t|s_n\le\frac{\Lambda}{2Q}+\frac{2\Lambda Ks_n}{s_{n_1}}\le\frac{\Lambda}{2Q}+\frac{2\Lambda K}{Q^2}\le\rho .
\]
Finally $|yx-\frac12|=|y-t|\,x\le2Kx/s_{n_1}\le2K/Q\le\frac18$.
\end{proof}

\begin{theorem}\label{thm:countablecoef}
Let $A(\delta)$ be countable. Suppose that for every $\varepsilon>0$ and every $Q\ge1$ there is $x\in U(\varepsilon)$ with $x\ge Q$ such that for every $n$ either $Qs_n\le x$ or $Qx\le s_n$. Then $\delta$ is not rigid.
\end{theorem}
\begin{proof}
Write $A(\delta)=\{a_1,a_2,\dots\}$, repetitions allowed. We choose $x_i$ and $y_i$ inductively, with $x_0=0$. Let $Q_i$ be given by Lemma~\ref{lem:tune} for $a_1,\dots,a_i$ and $\rho=1/i$, and put $Q=\max(Q_i,16x_{i-1},i)$. Take $x_i\in U(1/i)$ with $x_i\ge Q$ that is far from the lacunary set in the sense of the assumption, with this $Q$; then it is so with $Q_i$ too. Let $y_i$ be the number that Lemma~\ref{lem:tune} gives for $x_i$.

Since $y_ix_i\in[\frac38,\frac58]$, we have $0<y_i\le5/(8x_i)$, so $y_i\to0$. If $a=a_j$, then $\lVert ay_is_n\rVert\le1/i$ for all $i\ge j$ and all $n$. Hence $A(\delta)\subseteq A(y)$, and $aS$ is totally bounded for $\gamma_y$ for every $a\in A(\delta)$.

For every $\varepsilon>0$ we have $x_i\in U(\varepsilon)$ for all large $i$. Also $\lVert y_ix_i\rVert\ge\frac38$, and $y_jx_i\le5x_i/(8x_j)\le\frac5{128}$ for $j>i$. The set $V=\{x:\lVert y_jx\rVert\le\frac1{16}\text{ for all }j\}$ is a neighbourhood of $0$ for $\gamma_y$. If $U(\varepsilon)\subseteq F+V$ with $F$ finite, there are $i<j$ with $x_i,x_j\in f+V$ for the same $f\in F$. Then $\lVert y_j(x_j-x_i)\rVert\le\frac18$, while it is at least $\frac38-\frac5{128}$. So $\gamma=\gamma_y$ violates the conclusion of \two{Theorem~7.11}.
\end{proof}

\begin{corollary}\label{cor:classify}
Let $\delta_k=2^{-L_k}$ and let $A(\delta)$ be countable. Then $\delta$ is rigid if and only if the gaps $L_{k+1}-L_k$ are bounded.
\end{corollary}
\begin{proof}
If the gaps are bounded, apply Proposition~\ref{prop:bounded}. Let them be unbounded, and let $\varepsilon>0$ and $Q\ge1$. Take a positive integer $h$ with $2^{-h}\le\varepsilon$ and $2^{h-1}\ge Q$. The gaps stay unbounded when finitely many indices are removed, so there is $k$ with $L_{k+1}-L_k\ge5h+2$ and $L_k\ge(3h+3)^2$. Of the two numbers $L_k+2h+1$ and $L_k+4h+2$ at least one, say $M$, satisfies $|n^2-M|\ge h$ for every integer $n$: otherwise there would be two different squares, both greater than $(3h+2)^2$, whose difference is at most $4h+1$. Put $x=2^{M-1}$. For $j\le k$ the number $\delta_jx$ is an integer, and for $j>k$ it is at most $2^{M-1-L_{k+1}}\le2^{-h}$; so $x\in U(\varepsilon)$, and $x\ge Q$. Finally $s_n/x=2^{n^2-M+1}$ is at least $2^{h+1}$ or at most $2^{1-h}$. Apply Theorem~\ref{thm:countablecoef}.
\end{proof}

\begin{corollary}\label{cor:squares}
Suppose that the gaps $L_{k+1}-L_k$ are unbounded and that there is an integer $j$ such that $L_k+j$ is a square for infinitely many $k$. Then $\delta_k=2^{-L_k}$ is not rigid.
\end{corollary}
\begin{proof}
Let $a\in A(\delta)$. For the $k$ in question write $L_k+j=n^2$; then $a\delta_ks_n=a2^j$. So $\lVert a2^j\rVert=0$. Hence $A(\delta)\subseteq2^{-j}\Z$ is countable, and Corollary~\ref{cor:classify} applies.
\end{proof}

\subsection{A sufficient condition for rigidity}
For integers $w_k\ge0$ let
\[
W=\bigcup_{k\ge1}[L_k-w_k,\,L_k).
\]

\begin{theorem}\label{thm:avoid}
Let $\delta_k=2^{-L_k}$. Suppose that there are integers $w_k\ge0$ with $w_k\to\infty$ such that for every integer $p_0\ge1$ there are arbitrarily large $n$ with
\[
m^2-n^2+p\notin W\qquad\text{for all }m>n\text{ and }0\le p<p_0.
\]
Then $\delta$ is rigid.
\end{theorem}
The proof follows that of \two{Theorem~7.11}. The growth of the sequence enters only in the second step.
\begin{proof}
Removing the first term of $\delta$ only enlarges the sets $U(\varepsilon)$ and keeps the assumption, so let $L_1\ge2$. The assumption also holds for every smaller choice of the $w_k$. Let $\gamma$ and $V$ be as in Definition~\ref{def:rigid}, and suppose that there are no $\varepsilon$ and $F$. We can choose points $x_1,x_2,\dots$ with $\lVert\delta_kx_i\rVert\le1/(8i)$ for all $k$ and $x_i-x_j\notin V$ for $j<i$.

\emph{The widths.} Let $v_k$ be the largest integer $v\le w_k$ with $\lVert\delta_kx_i\rVert\le2^{-v-3}$ for all $i$; the value $v=0$ has this property. Then $v_k\to\infty$: for a fixed $v$, the points with $i\ge2^v$ satisfy the inequality for every $k$, and the finitely many others satisfy it for all large $k$. Put $w'_1=0$ and $w'_{k+1}=\min(w'_k+1,v_{k+1})$. Then $w'_k\to\infty$ and $w'_k\le w_k$. So we may assume that $w_1=0$, $w_{k+1}\le w_k+1$, and $\lVert\delta_kx_i\rVert\le2^{-w_k-3}$ for all $i$ and $k$. Then $L_k-w_k\ge2$, and $L_k-w_k$ does not decrease with $k$.

\emph{Step 1.} Let $C$ be the set of sequences $d\in\{0,1\}^{\{1,2,\dots\}}$ with $d_i=0$ whenever $i=n^2-q$ for some $n$ and some $q\in W$, and let $a(d)=\sum_id_i2^{-i}$. Then $a(d)\in A(\delta)$. Indeed $a(d)\delta_ks_n=a(d)2^{n^2-L_k}$. The binary digits of this number in the places $1,\dots,w_k$ after the point are the $d_{n^2-q}$ with $q\in[L_k-w_k,L_k)$ and $n^2-q\ge1$, and places that correspond to $n^2-q\le0$ also carry the digit $0$. Hence $\lVert a(d)\delta_ks_n\rVert\le2^{-w_k}$ for all $n$.

\emph{Step 2.} Let $Y$ be the set of finite sums $\sum_{p\in P}2^p$ with integers $p\ge0$, $p\notin W$. We show that $Y$ is $\gamma$-totally bounded. Let $V_1$ be a symmetric $\gamma$-neighbourhood of $0$. For $d\in C$ the set $a(d)S$ is $\gamma$-totally bounded and $\mathbb Q$ is $\gamma$-dense, so there is a finite $G\subseteq\mathbb Q$ with $a(d)S\subseteq G+\overline{V_1+V_1}$, closure for $\gamma$. There are countably many such $G$, and for each the $d$ with $a(d)S\subseteq G+\overline{V_1+V_1}$ form a closed subset of the compact space $C$, since $\gamma\subseteq\tau_E$. By the theorem of Baire one of these sets contains all $d\in C$ that agree with some $d^0$ in the places $1,\dots,M$; we may take $d^0_i=0$ for $i>M$. Let $y=\sum_{p\in P}2^p\in Y$, and let $n$ be given by the assumption with $p_0>\max P$, so large that $n^2>M+p_0$ and $n>p_0$. The number $y/s_n$ has the digit $1$ exactly in the places $n^2-p$, $p\in P$, all of which are greater than $M$. These places are allowed in $C$: if $n^2-p=m^2-q$ with $q\in W$, then $q=m^2-n^2+p$; this is excluded for $m>n$ by the choice of $n$, for $m=n$ because $p\notin W$, and for $m<n$ because then $q<0$. So $d^0$ and the sequence of digits of $a(d^0)+y/s_n$ both belong to this closed set. Hence $y=(a(d^0)+y/s_n)s_n-a(d^0)s_n$ lies in $G-G+\overline{V_1+V_1}-\overline{V_1+V_1}$. Given a $\gamma$-neighbourhood $V_2$ of $0$, we can choose $V_1$ so small that $\overline{V_1+V_1}-\overline{V_1+V_1}\subseteq V_2$. So $Y$ is $\gamma$-totally bounded.

\emph{Step 3.} Let $\lVert\delta_kz\rVert\le2^{-w_k-3}$ for all $k$, let $z'$ be an integer nearest to $z$, and let $t_k$ be the residue of $z'$ modulo $2^{L_k}$ of least absolute value. Then $|t_k|=2^{L_k}\lVert\delta_kz'\rVert\le2^{L_k-w_k-3}+\frac12\le2^{L_k-w_k-2}$. So $u_k=t_{k+1}-t_k$ is divisible by $2^{L_k}$ and $|u_k|\le2^{L_{k+1}-w_{k+1}-1}$. Hence $|u_k|$ is a sum of distinct powers $2^p$ with $L_k\le p<L_{k+1}-w_{k+1}$, and these $p$ are not in $W$. Moreover $t_k=z'$ for large $k$, so $z'=t_1+\sum_ku_k$. The intervals $[L_k,L_{k+1}-w_{k+1})$ are disjoint, so no carries occur when we add the $|u_k|$ with $u_k\ge0$ and those with $u_k<0$ separately. This gives $y_1,y_2\in Y$ with
\[
|z-(y_1-y_2)|\le\tfrac12+|t_1|\le2^{L_1}+1.
\]

\emph{Conclusion.} By Step 3 all $x_i$ lie in $Y-Y+[-2^{L_1}-1,\,2^{L_1}+1]$. By Step 2, and since $\gamma\subseteq\tau_E$, this set is $\gamma$-totally bounded. So there are $j<i$ with $x_i-x_j\in V$, a contradiction.
\end{proof}

\begin{corollary}\label{cor:far}
Suppose that there are integers $w_k\to\infty$ such that for infinitely many $K$ no interval $[L_k-w_k,\,L_k+L_K^2]$ with $k>K$ contains a square. Then $\delta_k=2^{-L_k}$ is rigid.
\end{corollary}
\begin{proof}
Given $p_0$, take such a $K$ with $L_K\ge p_0$, and put $n=L_K$. Let $m>n$, $0\le p<p_0$ and $q=m^2-n^2+p\in[L_k-w_k,L_k)$. Then $q\ge2n+1>L_K$, so $k>K$. But $m^2=q+n^2-p$ lies in $[L_k-w_k,\,L_k+L_K^2)$. Apply Theorem~\ref{thm:avoid}.
\end{proof}
Only infinitely many large jumps of the sequence matter here; the terms before them are arbitrary.

\begin{theorem}\label{thm:sparse}
Let $\delta_k=2^{-L_k}$, put $c_k=\lfloor\sqrt{L_k}\rfloor$, and suppose that there are constants $c,\eta>0$ with
\[
(c_k+1)^2-L_k\ge ck^{2+\eta}\qquad\text{for all }k.
\]
The following are equivalent.
\begin{enumerate}
\item[\textup{(a)}] $\delta$ is rigid.
\item[\textup{(b)}] $L_k-c_k^2\to\infty$.
\item[\textup{(c)}] $A(\delta)$ is uncountable.
\end{enumerate}
\end{theorem}
\begin{proof}
Since $(c_k+1)^2-L_k\le2c_k+1$, the numbers $L_k\ge c_k^2$ grow at least like a constant times $k^{4+2\eta}$, so the gaps are unbounded. Hence \textup{(a)} implies \textup{(c)} by Corollary~\ref{cor:classify}. If \textup{(b)} fails, there is an integer $j\ge0$ with $L_k-j=c_k^2$ for infinitely many $k$, and $A(\delta)$ is countable, as in the proof of Corollary~\ref{cor:squares}. So \textup{(c)} implies \textup{(b)}.

Assume \textup{(b)}, and put $w_k=\min(\lfloor(L_k-c_k^2)/2\rfloor,\lfloor k^{\eta/4}\rfloor)$, so that $w_k\to\infty$. Let $p_0\ge1$ and let $k_0$ be such that $L_k-c_k^2\ge2p_0+2$ for $k\ge k_0$. Call $n\le N$ bad if there are $m>n$, $0\le p<p_0$ and $k$ with $q=m^2-n^2+p\in[L_k-w_k,L_k)$. Since $q\ge2n+1$, for large $n$ this forces $k\ge k_0$. Then $q-p>c_k^2$, so $m\ge c_k+1$ and
\[
n^2=m^2-q+p\ge(c_k+1)^2-L_k+1>ck^{2+\eta}.
\]
Hence $k\le(N^2/c)^{1/(2+\eta)}$. For such $k$ there are at most $k^{\eta/4}$ values of $q$ and $p_0$ values of $p$.

Fix $q$ and $p$ and put $M=q-p>0$. The number of $n\le N$ for which $n^2+M$ is a square $m^2$ is $O(N^{4\epsilon})$, for every $\epsilon>0$ and uniformly in $M$. If $M\le N^4$, then $(m-n)(m+n)=M$, so $n$ is determined by the divisor $m-n$ of $M$, and an integer $M$ has $O(M^{\epsilon})$ divisors. If $M>N^4$, there is at most one such $n$: for two of them, $n<n'\le N$, the corresponding $m<m'$ would satisfy $2m+1\le m'^2-m^2=n'^2-n^2\le N^2$, while $m>N^2$.

So the number of bad $n\le N$ is
\[
O_{p_0}\bigl(N^{(2+\eta/2)/(2+\eta)}\cdot N^{4\epsilon}\bigr)+O(1),
\]
which is $o(N)$ when $\epsilon<\eta/(16+8\eta)$. Thus there are arbitrarily large $n$ that are not bad, and $\delta$ is rigid by Theorem~\ref{thm:avoid}.
\end{proof}
The assumption holds for instance when $L_k\ge ck^{\alpha}$ with $\alpha>4$ and $(c_k+1)^2-L_k\ge bc_k$ for some $b>0$. The last inequality is true when $L_k\le c_k^2+c_k$, that is, when $L_k$ lies in the first half between consecutive squares. It also covers sequences in the second half: for $L_k=k^6+\lfloor3k^3/2\rfloor$ we have $c_k=k^3$ and $(c_k+1)^2-L_k\ge k^3/2$, so this sequence is rigid.

\begin{corollary}\label{cor:examples}
\textup{(a)} The sequence $\delta_k=2^{-(4^k+k)}$ is rigid. Hence the finest topology that serves $A(\delta)$ is generated by its parity topologies.\\
\textup{(b)} The sequence $\delta_k=2^{-(4^k+1)}$ is not rigid.
\end{corollary}
\begin{proof}
Here $c_k=2^k$ and $(c_k+1)^2-L_k\ge2^k$, so Theorem~\ref{thm:sparse} applies in both cases. In \textup{(a)} we have $L_k-c_k^2=k\to\infty$; then use Theorem~\ref{thm:rigiddesc}. In \textup{(b)} we have $L_k-c_k^2=1$.
\end{proof}
For the sequence in \textup{(a)} the group $A(\delta)$ has Hausdorff dimension $1$ \two{Theorem~4.7}. The sparse sequence also satisfies the assumptions of Theorem~\ref{thm:sparse}, with $c_k=\ell_k$, $(c_k+1)^2-L_k=\ell_k+1$ and $L_k-c_k^2=\ell_k$; this gives its rigidity \two{Theorem~7.11} again.

In Corollary~\ref{cor:examples}\textup{(b)} the group is $A(\delta)=2\Z$. Indeed, for $n=2^k$ we have $a\delta_ks_n=a/2$, so every $a\in A(\delta)$ lies in $2\Z$. Conversely $2\delta_ks_n=2^{n^2-4^k}$ is an integer for $n\ge2^k$ and at most $2^{1-2^{k+1}}$ for $n<2^k$.

The assumption of Theorem~\ref{thm:sparse} cannot be dropped from the implication from \textup{(b)} to \textup{(c)}. For $L_k=4^k-1$ we have $c_k=2^k-1$, so that $L_k-c_k^2=2^{k+1}-2\to\infty$, but $(c_k+1)^2-L_k=1$. The same computation gives $A(\delta)=\frac12\Z$: for $n=2^k$ we have $a\delta_ks_n=2a$, and $\frac12\delta_ks_n=2^{n^2-4^k}$. So $\delta$ is not rigid, by Corollary~\ref{cor:classify}.

\subsection{A sequence with many coefficients that is not rigid}
\begin{theorem}\label{thm:dominated}
Let $\delta_k=2^{-L_k}$, and let $M_1<M_2<\cdots$ be positive integers such that $A(\delta)\subseteq A(\eta)$, where $\eta_i=2^{-M_i}$. Suppose that for every $h$ and all large $i$ no $L_k$ lies in $[M_i,M_i+h]$. Then $\delta$ is not rigid. Moreover $\gamma_\delta$ is not the finest locally quasi-convex group topology that serves $A(\delta)$.
\end{theorem}
\begin{proof}
Since $A(\delta)\subseteq A(\eta)$, the topology $\gamma_\eta$ serves $A(\delta)$ \two{Lemma~4.1, Proposition~4.2, Theorem~7.1}. Put $x_i=2^{M_i-1}$. Given $\varepsilon>0$, take $h$ with $2^{-h}\le\varepsilon$. For large $i$ each $\delta_kx_i$ is an integer, if $L_k<M_i$, or at most $2^{-h}$, if $L_k>M_i+h$. So $x_i\in U(\varepsilon)$. The set $V=\{x:\lVert\eta_jx\rVert\le\frac1{16}\text{ for all }j\}$ is a $\gamma_\eta$-neighbourhood of $0$. If $U(\varepsilon)\subseteq F+V$ with $F$ finite, there are large $i<j$ with $x_i,x_j\in f+V$ for the same $f\in F$, so $\lVert\eta_j(x_j-x_i)\rVert\le\frac18$. But $\eta_jx_j=\frac12$ and $0<\eta_jx_i\le\frac14$. So $\gamma=\gamma_\eta$ violates the condition of Definition~\ref{def:rigid}.

The topology generated by $\gamma_\delta$ and $\gamma_\eta$ is locally quasi-convex and serves $A(\delta)$. Suppose that it equals $\gamma_\delta$. Then $V$ contains a set $\{x\in B:\lVert\delta_kx\rVert\le\varepsilon'\text{ for all }k\}$ with $B$ a neighbourhood of $0$ for $\tau_B$. Since $\tau_B$ is precompact, $U(\varepsilon'/2)$ is a finite union of sets in which any two points differ by an element of $B$, and the differences lie in $U(\varepsilon')$. Choosing one point in each set gives a finite $F$ with $U(\varepsilon'/2)\subseteq F+V$, which is impossible by the first part.
\end{proof}

\begin{theorem}\label{thm:shadow}
There are increasing positive integers $L_k$ with the following properties, where $\delta_k=2^{-L_k}$ and $c_k=\lfloor\sqrt{L_k}\rfloor$.
\begin{enumerate}
\item[\textup{(a)}] $L_k-c_k^2\to\infty$.
\item[\textup{(b)}] For every $\epsilon>0$ we have $(c_k+1)^2-L_k\ge k^{2-\epsilon}$ for all large $k$.
\item[\textup{(c)}] $A(\delta)$ has Hausdorff dimension $1$.
\item[\textup{(d)}] $\delta$ is not rigid.
\end{enumerate}
\end{theorem}
\begin{proof}
Let $r_i=4^i$ and $M_i=r_i(r_i+1)$ for $i\ge1$. Consider the pairs $(i,n)$ with $n>r_i$, and put $D=n^2-M_i$; then $D\ge r_i+1$. For every $x$ the number of pairs with $D\le x$ is at most $(\sqrt x+1)\log_4x$: such a pair has $r_i<x$, and $r_i<n\le r_i+\sqrt x+1$. So we can arrange all pairs into a sequence $(i_k,n_k)$, $k\ge1$, for which $D_k=n_k^2-M_{i_k}$ does not decrease. Note that $n_k\le D_k+1$. Choose integers $m_k$ with $m_k\ge8D_k+2^k+15$ and $m_{k+1}\ge2m_k+16$, and put $L_k=m_k^2-D_k$. These increase, the gaps tend to infinity, $c_k=m_k-1$, $(c_k+1)^2-L_k=D_k$ and $L_k-c_k^2=2m_k-1-D_k$. This gives \textup{(a)}. The first $k$ pairs have $D\le D_k$, so $k\le(\sqrt{D_k}+1)\log_4D_k$, which gives \textup{(b)}.

\textup{(d)} Let $a\in A(\delta)$ and $\eta_i=2^{-M_i}$. If $n\le r_i$, then $n^2-M_i\le-r_i$ and $|a\eta_is_n|\le|a|\,2^{-r_i}$. If $n>r_i$, then $(i,n)=(i_k,n_k)$ for some $k$, and
\[
a\delta_ks_{m_k}=a2^{m_k^2-L_k}=a2^{n^2-M_i}=a\eta_is_n .
\]
For every $K$ there are only finitely many pairs with index below $K$. So $\sup_n\lVert a\eta_is_n\rVert\to0$ as $i\to\infty$, that is, $A(\delta)\subseteq A(\eta)$. Next, if $M_i\le L_k$, then $r_i^2<L_k<m_k^2$, so $r_i<m_k$, $M_i\le m_k^2-m_k$ and
\[
L_k-M_i\ge m_k-D_k\ge m_k/2>r_i/2 .
\]
So Theorem~\ref{thm:dominated} applies.

\textup{(c)} Let $w_k=\lfloor\log_2n_k\rfloor$. Only finitely many pairs have $n$ below a given bound, so $w_k\to\infty$. Let $Z$ be the set of the places $j\ge1$ of the form $j=s^2-L_k+t$ with $s\ge1$, $k\ge1$ and $1\le t\le w_k$. If $a=\sum_jd_j2^{-j}$ with $d_j\in\{0,1\}$ and $d_j=0$ for $j\in Z$, then $\lVert a\delta_ks_s\rVert\le2^{-w_k}$ for all $s$, as in Step~1 of the proof of Theorem~\ref{thm:avoid}; so $a\in A(\delta)$. We show that $Z$ has density $0$. Let $j\in Z$, $j\le N$. If $s=m_k$, then $j=D_k+t$; there are at most $(\sqrt N+1)\log_4N$ such $k$, and $t\le\log_2(N+1)$. If $s<m_k$, then $j\le-2m_k+1+D_k+t\le0$, which is impossible. If $s>m_k$, then $j>2m_k$, so $2^k\le m_k<N$; moreover $s\le m_k+\sqrt N+1$ and $t\le\log_2n_k\le\log_2N$. So $Z$ has $O(\sqrt N\log^2N)$ elements up to $N$. As in the proof of \two{Theorem~4.7}, the numbers $a$ above form a set of Hausdorff dimension $1$.
\end{proof}

So for dyadic sequences neither unbounded gaps together with uncountably many coefficients, nor a set of coefficients of dimension $1$, decides rigidity: compare with Corollary~\ref{cor:examples}\textup{(a)}. By Theorem~\ref{thm:descrigid} the finest topology that serves $A(\delta)$ is, for the sequence of Theorem~\ref{thm:shadow}, not generated by the parity topologies; the earlier example of this \two{Remark~7.25} has $A(\delta)=\{0\}$. Property \textup{(b)} shows that in Theorem~\ref{thm:sparse} the exponent $2+\eta$ cannot be replaced by $2-\eta$.

The example does not decide the case of the exponent $2$ itself, because its numbers $D_k=(c_k+1)^2-L_k$ are $o(k^2)$. Indeed, let $D=D_k$ be large. The pairs with $r_i\le\sqrt D/4$ and $n=r_i+s$, $1\le s\le\sqrt D/2$, satisfy $n^2-M_i=2r_is+s^2-r_i\le D/2$, so they all come before the pair with index $k$. There are at least $\frac14\log_4D$ such $i$ and at least $\sqrt D/4$ such $s$. Hence $k\ge\frac1{16}\sqrt D\log_4D$ and $D_k/k^2\le256/(\log_4D_k)^2\to0$. The exponent $2$ is treated in Theorem~\ref{thm:density}.

\subsection{Uniformity, and two criteria}
The first statement holds for every sequence $\delta$.
\begin{lemma}\label{lem:uniform}
Let $\gamma\subseteq\tau_E$ be a group topology in which $aS$ is totally bounded for all $a\in A(\delta)$, and let $V$ be a $\gamma$-neighbourhood of $0$. There are $\eta>0$ and a finite set $F$ with $bS\subseteq F+V$ for every $b\in A(\delta)$ such that $|b|\le\eta$ and $\lVert b\delta_ks_n\rVert\le\eta$ for all $k$ and $n$.
\end{lemma}
\begin{proof}
With the metric $d(a,b)=|a-b|+\sup_{k,n}\lVert(a-b)\delta_ks_n\rVert$ the group $A(\delta)$ is complete: a $d$-Cauchy sequence converges in $\R$, the convergence of the numbers $a\delta_ks_n$ modulo $1$ is uniform in $(k,n)$, and so the limit lies in $A(\delta)$. Take a symmetric $\gamma$-neighbourhood $W$ of $0$ so small that $\overline{W+W}-\overline{W+W}\subseteq V$, closures for $\gamma$. For finite $G\subseteq\mathbb Q$ let $E_G=\{a\in A(\delta):aS\subseteq G+\overline{W+W}\}$. These countably many sets are closed for $d$, since $d$ is finer than the Euclidean metric and $\gamma\subseteq\tau_E$. They cover $A(\delta)$, since $aS$ is totally bounded and $\mathbb Q$ is $\gamma$-dense. By the theorem of Baire some $E_G$ contains all $a\in A(\delta)$ within a distance $\rho$ of some $a_0\in A(\delta)$. If $b\in A(\delta)$ and $d(b,0)<\rho$, then $a_0$ and $a_0+b$ lie in $E_G$, so $bs=(a_0+b)s-a_0s\in G-G+V$ for all $s\in S$.
\end{proof}
The metric $d$ is that of a closed subgroup. Let $Y=\T^{\N}$ with the metric of uniform convergence, and let $c_0(Y)$ be the space of the sequences in $Y$ that tend to $0$, again with the metric of uniform convergence. Then $a\mapsto\bigl(a,((a\delta_ks_n)_n)_k\bigr)$ embeds $A(\delta)$ as a closed subgroup of $\R\times c_0(Y)$, and there $d$ is the sum of the two metrics.

The argument is general. Let $H$ be a Baire abelian topological group, $G$ a separable abelian topological group and $f_i\colon H\to G$, $i\in I$, continuous homomorphisms such that $\{f_i(a):i\in I\}$ is totally bounded for every $a\in H$. Then for every neighbourhood $V$ of $0$ in $G$ there are a neighbourhood $U$ of $0$ in $H$ and a finite set $F$ with $f_i(U)\subseteq F+V$ for all $i$. Indeed, take a closed neighbourhood $C$ of $0$ with $C-C\subseteq V$ and a countable dense set $Q$ in $G$. The closed sets of the $a\in H$ with $\{f_i(a):i\in I\}\subseteq E+C$, where $E\subseteq Q$ is finite, cover $H$; if one of them contains $a_0+U$, then $F=E-E$ will do.

From now on let again $\delta_k=2^{-L_k}$. For an integer $h\ge1$ put $W_h=\bigcup_k[L_k-h,L_k)$, and say that a finite set $P$ of integers $p\ge0$ is \emph{served at width $h$} by $n$ if $m^2-n^2+p\notin W_h$ for all $m>n$ and $p\in P$.

\begin{theorem}\label{thm:classes}
Suppose that every dyadic rational lies in $A(\delta)$, and that there is a number $c$ with the following property. For every $h$ there are $p_1$ and a splitting of the integers $p\ge p_1$ into $c$ classes such that every finite set $P$ that lies in one class and is disjoint from $W_h$ is served at width $h$ by arbitrarily large $n$. Then $\delta$ is rigid.
\end{theorem}
\begin{proof}
Let $\gamma$ and $V$ be as in Definition~\ref{def:rigid}, and suppose that there are no $\varepsilon$ and $F$. Choose points $x_1,x_2,\dots$ with $\lVert\delta_kx_i\rVert\le1/(8i)$ for all $k$ and $x_i-x_j\notin V$ for $j<i$. Take a symmetric $\gamma$-neighbourhood $V_0$ of $0$ whose sum with itself $4c+4$ times lies in $V$, let $\eta$ and $F$ be given by Lemma~\ref{lem:uniform} for $V_0$, take $h$ with $2^{2-h}\le\eta$, and take $p_1$ and the classes for $h$. Let $Y$ be the set of finite sums $\sum_{p\in P}2^p$ with $P$ disjoint from $W_h$ and $p\ge p_1$.

Let $P$ lie in one class, let $y$ be its sum, and let $n$ be large and serve $P$. The number $b=y/s_n$ is a dyadic rational, so $b\in A(\delta)$, and $0\le b\le2^{-h}$. Moreover $\lVert b\delta_ks_m\rVert=\lVert y2^{m^2-n^2-L_k}\rVert\le2^{1-h}$ for all $k$ and $m$: for $m<n$ already $y2^{m^2-n^2}\le2^{-h}$; for $m=n$ the binary places of $y$ avoid $[L_k-h,L_k)$; and for $m>n$ the same is true of the places $p+m^2-n^2$ of $y2^{m^2-n^2}$, by the choice of $n$. By the lemma $y=bs_n\in F+V_0$. So $Y$ lies in a sum of $c$ copies of $F+V_0$.

Take $k_0$ with $L_{k_0}\ge p_1+h+2$. Step~3 of the proof of Theorem~\ref{thm:avoid}, with all $w_k$ replaced by $h$ and started at $k_0$, shows that every $z$ with $\lVert\delta_kz\rVert\le2^{-h-3}$ for all $k$ lies in $Y-Y+[-2^{L_{k_0}}-1,\,2^{L_{k_0}}+1]$. This applies to $x_i$ for $i\ge2^h$. A bounded set is totally bounded for $\gamma$, so all these $x_i$ lie in finitely many translates of a sum of $2c+1$ copies of $V_0$. Hence $x_i-x_j\in V$ for some $j<i$, a contradiction.
\end{proof}
The assumption of Theorem~\ref{thm:avoid} implies that of Theorem~\ref{thm:classes} with $c=1$. Indeed, under it the distance from $L_k$ to the nearest square tends to infinity, since otherwise every large $n$ fails already for $p=0$; so the dyadic rationals lie in $A(\delta)$. And for $p\ge p_1$ with $p_1$ large, $m^2-n^2+p\in W_h$ implies $m^2-n^2+p\in W$.

\begin{theorem}\label{thm:covers}
Fix $h$. Call a finite set $E$ \emph{good for $c$} if there is $n$ that serves $E$ at width $h$ and satisfies $p\le n^2+c$ for all $p\in E$. Let $P_1,P_2,\dots$ be finite nonempty sets of positive integers such that $\max P_c<\min P_{c+1}$, any two elements of their union differ by at least $2$, for every $g$ the set $P_c$ is disjoint from $W_g$ when $c$ is large, and for all large $c$ the set $P_c$ is not covered by $c$ sets that are good for $c$. Then $\delta$ is not rigid.
\end{theorem}
\begin{proof}
For $r\ge0$ let $V_r$ consist of the $x$ such that for every $c$ the set $B_c(x,r)=\{p\in P_c:\lVert x2^{-p-1}\rVert\ge4^{-r-1}\}$ is covered by at most $\lfloor c4^{-r}\rfloor$ sets that are good for $c$. These sets are symmetric and decrease, $V_{r+1}+V_{r+1}\subseteq V_r$, and $V_r$ contains the interval $(-4^{-r-1},4^{-r-1})$. So they form a base at $0$ of a group topology $\gamma\subseteq\tau_E$.

\emph{The dilates.} Let $a\in A(\delta)$ and $\theta=4^{-r-2}$. For large $c$ and every $n$ the set $B=\{p\in P_c:\lVert as_n2^{-p-1}\rVert\ge\theta\}$ is good for $c$, with this $n$. Indeed $p\le n^2+c$ for $p\in B$, since otherwise $|a|2^{n^2-p-1}<\theta$. And if $m>n$, $p\in B$ and $q=m^2-n^2+p\in[L_k-h,L_k)$, then $L_k>q>p$, so $k$ is large with $c$; with $e=L_k-q\in[1,h]$ we have $a\delta_ks_m=a2^{n^2-p-e}$, so $\lVert as_n2^{-p-1}\rVert\le2^{e-1}\lVert a\delta_ks_m\rVert<\theta$, which is impossible. Say this holds for $c>c_0$. Since a finite product of circles is compact, there are finitely many $n'$ such that for every $n$ one of them has $\lVert(as_n-as_{n'})2^{-p-1}\rVert<4^{-r-1}$ for all $p\in P_c$, $c\le c_0$. We may take $c_0\ge2\cdot4^r$. For $c>c_0$ the set $B_c(as_n-as_{n'},r)$ is covered by two good sets. So $as_n-as_{n'}\in V_r$, and $aS$ is totally bounded.

\emph{No covering.} Put $x_c=\sum_{p\in P_c}2^p$. For every $\varepsilon>0$ we have $x_c\in U(\varepsilon)$ when $c$ is large. Let $c<c'$ be large and $p\in P_{c'}$. Modulo $1$ the number $x_{c'}2^{-p-1}$ is $\frac12$ plus the contribution of the lower places, which is between $0$ and $\frac16$, and $0\le x_c2^{-p-1}\le\frac16$. So $\lVert(x_{c'}-x_c)2^{-p-1}\rVert\ge\frac13$ and $B_{c'}(x_{c'}-x_c,0)=P_{c'}$. Hence $x_{c'}-x_c\notin V_0$. If $U(\varepsilon)\subseteq F+V_1$ with $F$ finite, two such points lie in the same translate and $x_{c'}-x_c\in V_1-V_1\subseteq V_0$, a contradiction.
\end{proof}
The topology of this proof is that of convergence in a submeasure. Let $\Omega=\bigcup_cP_c$, let $\kappa_c(B)$ be the smallest number of sets good for $c$ that cover $B\subseteq P_c$, with the value $\infty$ if there is no such cover, and put $\varphi(E)=\sup_c\min\bigl(2,\kappa_c(E\cap P_c)/c\bigr)$ for $E\subseteq\Omega$. Then $\varphi$ is a submeasure, since covers can be put together, and $V_r$ consists of the $x$ with $\varphi\bigl(\{p\in\Omega:\lVert x2^{-p-1}\rVert\ge4^{-r-1}\}\bigr)\le4^{-r}$.

\begin{theorem}\label{thm:threshold}
Let $\nu_i\ge2$ be integers, and let $\delta$ be constructed as in the proof of Theorem~\ref{thm:shadow} from those pairs $(i,n)$ only that satisfy $n\not\equiv i\pmod{\nu_i}$. Then $A(\delta)$ has Hausdorff dimension $1$.
\begin{enumerate}
\item[\textup{(a)}] If $\nu_i=N$ for all $i$, then $\delta$ is rigid.
\item[\textup{(b)}] If $\nu_i=2^t$ for $2^t\le i<2^{t+1}$ and $t\ge1$, then $\delta$ is not rigid.
\end{enumerate}
\end{theorem}
\begin{proof}
There are infinitely many such pairs, and the assertions \textup{(a)}, \textup{(b)} and \textup{(c)} of Theorem~\ref{thm:shadow} and their proofs remain valid for them.

\textup{(b)} Apply Theorem~\ref{thm:covers} with $h=1$ and $P_t=\{M_i-1:2^t\le i<2^{t+1}\}$. For every $g$, the proof of Theorem~\ref{thm:shadow} shows that $P_t$ is disjoint from $W_g$ when $t$ is large. Let $E$ be good for $t$, served by $n$, and let $M_i-1\in E$ with $M_i-1\in P_t$. Then $M_i\le n^2+t+1$, so $n>r_i$ when $t$ is large. If the pair $(i,n)$ were used, with index $k$, then $m=m_k>n$ would give $m^2-n^2+M_i-1=L_k-1\in W_1$. So $n\equiv i\pmod{2^t}$. The indices $2^t\le i<2^{t+1}$ are pairwise incongruent, so $E$ contains at most one element of $P_t$. As $P_t$ has $2^t>t$ elements, $t$ good sets do not cover it.

\textup{(a)} For $p\ge0$ let $i(p)$ be the least $i$ with $p\le M_i$, and give $p$ the class of $i(p)$ modulo $N$. We verify the assumption of Theorem~\ref{thm:classes} with $c=N$ and $p_1=M_h+1$; then $p+e=M_i$ with $p\ge p_1$ and $0\le e\le h$ implies $i(p)=i$. Let $P$ be a finite set in the class $j$. Call $n\le X$, $n\equiv j\pmod N$, bad if $m^2-n^2+p=L_k-e$ for some $p\in P$, $m>n$, $k$ and $1\le e\le h$; that is, $n^2+L_k=m^2+p+e$. For large $n$ the case $m<m_k$ is impossible, since it forces $m_k$ to be bounded. If $m=m_k$, then $n^2+M_i=n_k^2+p+e$ with $i=i_k$. If here $M_i=p+e$, then $n=n_k$ and $i(p)=i$, so $n\equiv i\pmod N$, and the pair $(i,n)$ was not used. So $M_i\ne p+e$, and for given $p,e,i$ the number of such $n$ is at most the number of divisors of $|M_i-p-e|$; here $r_i<X^2$. If $m>m_k$, then $2m_k<n^2$, so $2^k<X^2$, and for given $p,e,k$ the number of $n$ is at most the number of divisors of $L_k-p-e>0$. So the number of bad $n\le X$ is $O(X^{\epsilon})$ for every $\epsilon>0$, and the class of $j$ modulo $N$ contains arbitrarily large $n$ that serve $P$.
\end{proof}
In case \textup{(a)} the assumption of Theorem~\ref{thm:avoid} fails: every large $n$ is incongruent to $1$ or to $2$ modulo $N$, and then $M_1-1$ or $M_2-1$ spoils it. So Theorem~\ref{thm:classes} is strictly more general.

\subsection{Coverings by levels}
Theorem~\ref{thm:classes} asks for one number of classes at all widths. This is more than is needed. Throughout, $h_1\le h_2\le\cdots$ are positive integers, and level $i$ allows $2^i$ sets at width $h_i$.

\begin{theorem}\label{thm:levels}
Suppose that every dyadic rational lies in $A(\delta)$, and that for every such sequence $(h_i)$ there are $I$ and $p_1$ with the following property. Every finite set $P$ of integers $p\ge p_1$ that is disjoint from $W_{h_I}$ is a union of sets $Q_{i,j}$, $1\le i\le I$, $1\le j\le2^i$, such that $Q_{i,j}$ is served at width $h_i$ by arbitrarily large $n$. Then $\delta$ is rigid.
\end{theorem}
\begin{proof}
Let $\gamma$, $V$ and the points $x_1,x_2,\dots$ be as in the proof of Theorem~\ref{thm:classes}. Choose symmetric $\gamma$-neighbourhoods $U_0,U_1,\dots$ of $0$ such that the sum of $6$ copies of $U_0$ lies in $V$ and the sum of $2^i+1$ copies of $U_i$ lies in $U_{i-1}$ for $i\ge1$. By induction downwards from $i=I$, a sum that takes $2^i$ members of $U_i$ for each $i=1,\dots,I$ lies in $U_0$. Let $\eta_i$ and $F_i$ be given by Lemma~\ref{lem:uniform} for $U_i$, and choose nondecreasing $h_i$ with $2^{2-h_i}\le\eta_i$. Take $I$ and $p_1$ for this sequence, and let $Y$ be the set of finite sums $\sum_{p\in P}2^p$ with $P$ disjoint from $W_{h_I}$ and $p\ge p_1$.

We may take the $Q_{i,j}$ disjoint. As in the proof of Theorem~\ref{thm:classes}, with $y$ the sum over $Q_{i,j}$ and $n$ large and serving $Q_{i,j}$ at width $h_i$, the number $b=y/s_n$ satisfies the conditions of Lemma~\ref{lem:uniform} for $\eta_i$. So $y\in F_i+U_i$. Adding over all $i$ and $j$ we find a finite set $G$, depending on $I$ and the $F_i$ but not on $P$, with $Y\subseteq G+U_0$. Now apply Step~3 of the proof of Theorem~\ref{thm:avoid} with width $h_I$ as before: for $i\ge2^{h_I}$ the points $x_i$ lie in $Y-Y$ plus a bounded interval, hence in finitely many translates of a sum of three copies of $U_0$. So $x_i-x_j\in V$ for some $j<i$, a contradiction.
\end{proof}
Theorem~\ref{thm:classes} is the case in which one level is enough: take $I$ with $2^I\ge c$.

\begin{theorem}\label{thm:levelcovers}
Let $P_1,P_2,\dots$ be as in Theorem~\ref{thm:covers}, with the last condition replaced by the following: for all large $c$ the set $P_c$ is not a union of sets $Q_{i,j}$, $1\le i\le c$, $1\le j\le2^i$, such that $Q_{i,j}$ is good for $c$ at width $h_i$. Then $\delta$ is not rigid.
\end{theorem}
\begin{proof}
Let $V_r$, $r\ge0$, consist of the $x$ such that for every $c$ the set $B_c(x,r)=\{p\in P_c:\lVert x2^{-p-1}\rVert\ge4^{-r-1}\}$ is a union of sets $Q_{i,j}$, $r<i\le c$, $1\le j\le2^{i-r}$, with $Q_{i,j}$ good for $c$ at width $h_i$. These sets are symmetric and decrease, $V_{r+1}+V_{r+1}\subseteq V_r$, and $V_r$ contains $(-4^{-r-1},4^{-r-1})$. So they form a base at $0$ of a group topology $\gamma\subseteq\tau_E$.

Let $a\in A(\delta)$. As in the proof of Theorem~\ref{thm:covers}, with $h=h_{r+1}$, for large $c$ and every $n$ the set $B_c(as_n,r+1)$ is good for $c$ at width $h_{r+1}$, and there are finitely many $n'$ such that every $n$ has one of them for which $B_c(as_n-as_{n'},r)$ is empty for all small $c$. For large $c$ the set $B_c(as_n-as_{n'},r)$ lies in the union of $B_c(as_n,r+1)$ and $B_c(as_{n'},r+1)$, two sets of level $r+1$. So $as_n-as_{n'}\in V_r$, and $aS$ is totally bounded.

For $x_c=\sum_{p\in P_c}2^p$ and large $c<c'$ we have $B_{c'}(x_{c'}-x_c,0)=P_{c'}$, as before, so $x_{c'}-x_c\notin V_0$. Since $x_c\in U(\varepsilon)$ for large $c$ and $V_1-V_1\subseteq V_0$, no finite $F$ satisfies $U(\varepsilon)\subseteq F+V_1$.
\end{proof}
With all $h_i$ equal this gives Theorem~\ref{thm:covers} again, after passing to a subsequence $P_{t_c}$ with $t_c\ge2^{c+1}-2$; a set that is good for $c$ is good for every larger number. The next example shows that more than one level is really needed.

\begin{theorem}\label{thm:gapexample}
Divide the indices $i\ge1$ into consecutive blocks, the $b$-th of length $N_b$, where $2\le N_b\le b+1$ and every integer $N\ge2$ equals $N_b$ for infinitely many $b$. For $i$ in the $b$-th block let $j(i)\in\{0,\dots,N_b-1\}$ be its place in the block. Construct $\delta$ as in the proof of Theorem~\ref{thm:shadow} from the pairs $(i,n)$ with $n>r_i$ and $n\not\equiv j(i)\pmod{N_b}$, but with $D=n^2-M_i+\rho$, where $\rho\in\{0,\dots,N_b-1\}$ is the residue of $n$ modulo $N_b$. Then $A(\delta)$ has Hausdorff dimension $1$ and $\delta$ is rigid, but the assumption of Theorem~\ref{thm:classes} holds for no $c$.
\end{theorem}
\begin{proof}
Since $D\ge n^2-M_i$, the estimates in the proof of Theorem~\ref{thm:shadow} for the enumeration, for the gaps and for the forced places remain valid. So the dimension is $1$ and all dyadic rationals lie in $A(\delta)$. For a used pair with index $k$ we have $m_k^2-n^2+M_i=L_k+\rho$. Hence $m_k^2-n^2+p\in[L_k-h,L_k)$ exactly when
\[
p\in[M_i-\rho-h,\;M_i-\rho).
\]

\emph{No fixed number of classes.} Given $c$, fix $N>c$ and $h=N$. For every $p_1$ there is a block with $N_b=N$ beyond it; take the places $q_i=M_i-N$, $i$ in that block. They are disjoint from $W_h$, since each $L_k$ is either at least $r_i$ below $M_i$ or more than $r_i/2$ above it. If $n$ is large and $n\not\equiv j(i)\pmod N$, then the pair $(i,n)$ is used and $m_k^2-n^2+q_i=L_k-(N-\rho)\in W_h$. So a set served by arbitrarily large $n$ contains at most one $q_i$, and $c$ such sets do not cover the $N$ places.

\emph{Rigidity.} Given $(h_i)$, put $H=h_1$ and take $I\ge2$ with $2^I\ge H$; put $h'=h_I$. We show that every finite $P$ of large integers, disjoint from $W_{h'}$, is a union of two sets served at width $H$ and of $H$ sets served at width $h'$, by arbitrarily large $n$. Then Theorem~\ref{thm:levels} applies. Call $p$ \emph{close to $i$} if $p\in[M_i-h'-N_b,\,M_i)$; for large $p$ there is at most one such $i$, and only the pair $(i,n)$ can make $p$ bad in the sense of the display, for widths up to $h'$.

Let $L$ be a common multiple of the finitely many $N_b$ that occur for $P$. For $j<H$ let $R_j$ consist of the $p\in P$ close to an $i$ with $N_b\le H$ and $j(i)=j$. If $n\equiv j\pmod L$, then $n\equiv j(i)\pmod{N_b}$, so the pair $(i,n)$ is not used. The other places of $P$ are close to no $i$, or close to an $i$ with $N_b>H$. Put into $Q_2$ those that lie in $[M_i-H,M_i)$ for such an $i$, and into $Q_1$ the rest. For $n\equiv0\pmod L$ the residues $\rho$ vanish, and the places made bad lie in $[M_i-H,M_i)$, so none of them is in $Q_1$. For $n\equiv H\pmod L$ we have $\rho=H$ when $N_b>H$, and the places made bad lie in $[M_i-2H,M_i-H)$, so none of them is in $Q_2$.

It remains to see that each residue class modulo $L$ contains arbitrarily large $n$ for which no other coincidence $m^2-n^2+p=L_k-e$, $m>n$, $p\in P$, $1\le e\le h'$, occurs, where \emph{other} means not with $m=m_k$ and $n=n_k$. This is the count in the proof of Theorem~\ref{thm:threshold}\textup{(a)}. If $m=m_k$, then $n^2-n_k^2=p+e+\rho_k-M_{i_k}$ with $\rho_k<N_b\le i_k+1$; the right side is not $0$ when $n\ne n_k$, and $D_k=n^2-p-e$ gives $r_{i_k}<X^2$, so $i_k=O(\log X)$ for $n\le X$, so there are $O(\log^2X)$ choices of $(i_k,\rho_k)$, which the divisor estimate absorbs. If $m>m_k$, the count is unchanged, and $m<m_k$ is impossible for large $n$. So the number of exceptional $n\le X$ is $O(X^{\epsilon})$.
\end{proof}

So more than one level is needed. This holds in a direct sense as well: for the sequence of Theorem~\ref{thm:gapexample} and $h_i=2^i+1$, no $I$ and $p_1$ are such that every finite set $P$ of integers $p\ge p_1$ disjoint from $W_{h_I}$ is a union of $2^I$ sets served at width $h_I$ by arbitrarily large $n$. Indeed, put $N=2^I+1=h_I$ and take the places $q_i=M_i-N$ of a far block of length $N$, as in the first part of the proof. A set that is served at width $N$ by arbitrarily large $n$ contains at most one of them, and there are $N$ of them for $N-1$ sets.

Theorems~\ref{thm:levels} and~\ref{thm:levelcovers} can be sharpened until they almost meet. Let $K\ge1$ and $h\ge1$. Say that $n$ \emph{$K$-serves} a finite set $Q$ of places \emph{at width $h$} if $p\le n^2+K$ for all $p\in Q$, and
\[
m^2-n^2+p\ne L_k-e\qquad\text{for }p\in Q,\ m\ge1,\ k\ge K,\ 1\le e\le\min(h,n^2-p).
\]
A larger $h$ makes this harder and a larger $K$ makes it easier. For a nondecreasing unbounded sequence $(h_i)$ let $\mathsf C(K)$ be the statement: there are $I$ and $p_1$ such that every finite set $P$ of integers $p\ge p_1$ disjoint from $W_{h_I}$ is a union of sets $Q_{i,j}$, $1\le i\le I$, $1\le j\le2^i$, each of which is $K$-served at width $h_i$ by some $n$.

\begin{theorem}\label{thm:squeeze}
Let $\delta_k=2^{-L_k}$.
\begin{enumerate}
\item[\textup{(a)}] Suppose that every dyadic rational lies in $A(\delta)$ and that there is $K$ such that $\mathsf C(K)$ holds for every $(h_i)$. Then $\delta$ is rigid.
\item[\textup{(b)}] If $\delta$ is rigid, then for every $(h_i)$ there is $K$ such that $\mathsf C(K)$ holds.
\end{enumerate}
\end{theorem}
\begin{proof}
\textup{(a)} Let $\gamma$, $V$ and the points $x_1,x_2,\dots$ be as in the proof of Theorem~\ref{thm:classes}, and choose $U_0,U_1,\dots$ as in the proof of Theorem~\ref{thm:levels}, now with the sum of $2^{i+1}+1$ copies of $U_i$ in $U_{i-1}$. The sequence $\delta'=(\delta_k)_{k\ge K}$ has $A(\delta')=A(\delta)$. Apply Lemma~\ref{lem:uniform} to $\delta'$ and $U_i$, giving $\eta_i$ and $F_i$, and choose nondecreasing unbounded $h_i$ with $2^{2-h_i}\le\eta_i$. Take $I$ and $p_1$ from $\mathsf C(K)$. Let $Q=Q_{i,j}$ be one of the sets, served by $n$, and $y=\sum_{p\in Q}2^p$. Write $y=y'+y''$, where $y'$ takes the places $p\le n^2-h_i$. Then $y''=\beta s_n$, where $\beta$ runs through a finite set of dyadic rationals that depends only on $h_i$ and $K$; since each $\beta S$ is totally bounded, $y''$ lies in a finite set plus $U_i$. Next, $b=y'/s_n$ is a dyadic rational with $0\le b\le2^{1-h_i}$, and for $k\ge K$ and all $m$ we have $\lVert b\delta_ks_m\rVert=\lVert y'2^{m^2-n^2-L_k}\rVert\le2^{-h_i}$, because the numbers $p+m^2-n^2$, for the places $p$ of $y'$, avoid $[L_k-h_i,L_k)$. So $y'=bs_n\in F_i+U_i$. Adding over all $Q_{i,j}$ gives the same conclusion as in the proof of Theorem~\ref{thm:levels}, and we finish as there.

\textup{(b)} Suppose that for some $(h_i)$ there is no such $K$. Taking $K=I=c+1$ and $p_1$ large we find finite sets $P$ of integers $p\ge p_1$, disjoint from $W_{h_{c+1}}$, one for each $c$, that are not unions of sets $Q_{i,j}$, $1\le i\le c+1$, $1\le j\le2^i$, that are $(c+1)$-served at width $h_i$. If both the even and the odd places of $P$ were unions of sets $Q_{i,j}$, $1\le i\le c$, $1\le j\le2^i$, that are $(c+1)$-served at width $h_{i+1}$, then together they would give such a union for $P$, with $2^{i+1}$ sets at the level $i+1$; so one of the two parts, which we call $P_c$, is not a union of such sets. Choosing $p_1$ above $\max P_{c-1}+1$ makes the sets $P_c$ ordered, with any two places of their union at least $2$ apart. Since $(h_i)$ is unbounded, $P_c$ is disjoint from $W_g$ for every $g$ once $c$ is large; this is where unboundedness is used. So we get sets $P_c$ as in Theorem~\ref{thm:covers}, for which $P_c$ is not a union of sets $Q_{i,j}$, $1\le i\le c$, $1\le j\le2^i$, that are $(c+1)$-served at width $h_{i+1}$. Now repeat the proof of Theorem~\ref{thm:levelcovers}, with ``good for $c$ at width $h_i$'' replaced by this property. The only change is in the dilates: for large $c$ the set $B_c(as_n,r+1)$ is $(c+1)$-served at width $h_{r+2}$ by $n$, since if $m^2-n^2+p=L_k-e$ with $k>c$ and $1\le e\le\min(h_{r+2},n^2-p)$, then $\lVert as_n2^{-p-1}\rVert\le2^{e-1}\lVert a\delta_ks_m\rVert$, which is small.
\end{proof}
So for a dyadic sequence for which all dyadic rationals are coefficients, rigidity is implied by ``there is $K$ such that for every $(h_i)$'' and implies ``for every $(h_i)$ there is $K$''. Part~\textup{(a)} contains Theorem~\ref{thm:levels}: its covering sets already avoid $W_{h_i}$, and any sufficiently large serving $n$ of such a set also $1$-serves it, including the cases $m\le n$. Indeed, let $n$ serve $Q$ at width $h$, where $Q$ is finite and $Q\cap W_h=\emptyset$, and let $n$ be so large that $\max Q\le n^2$. For $m>n$ nothing more is needed. For $m<n$ we have $m^2-n^2+p\le\max Q-(2n-1)<L_1-h\le L_k-e$ for all $k$ and $e\le h$ once $n$ is large, and for $m=n$ the equality $p=L_k-e$ would put $p$ into $W_h$. Here it matters that the set avoids the windows. Let $L_1=2$ and $L_k=4^k+4k$ for $k\ge2$. Every $n$ serves $\{1\}$ at width $1$: for $m>n$ the equality $m^2-n^2+1=L_k-1$ is impossible, since $L_1-2=0$ and $L_k-2\equiv2\pmod 4$ for $k\ge2$. But no $n\ge2$ $1$-serves $\{1\}$ at width $1$, because $m=n$, $k=1$, $e=1$ give $m^2-n^2+1=1=L_1-e$.

The word \emph{unbounded} cannot be dropped in part~\textup{(b)}. For $L_k=2k$ the sequence is rigid by Proposition~\ref{prop:bounded}, but with all $h_i=1$ no $\mathsf C(K)$ holds. Here $W_1$ is the set of the odd positive integers. If $n$ $K$-serves $Q$ at width $1$ and $p\in Q$ is even with $p<n^2$, then $m^2-n^2+p=L_k-1$ with $k=(m^2-n^2+p+1)/2$, for every large $m$ of the parity opposite to that of $n$. So an $n$ that serves a set of even places has $Q\subseteq[n^2,n^2+K]$, and even places more than $K$ apart need one set each.

\subsection{The exponent two}
\begin{theorem}\label{thm:density}
Let $\delta_k=2^{-L_k}$, $c_k=\lfloor\sqrt{L_k}\rfloor$ and $D_k=(c_k+1)^2-L_k$. Suppose that $L_k\ge ck^{\alpha}$ with constants $c>0$ and $\alpha>4$, that $L_k-c_k^2\to\infty$ and $D_k\to\infty$, and that there is $B$ such that
\[
\#\{k:D_k\le N^2\}\le BN\qquad\text{for arbitrarily large }N.
\]
Then $\delta$ is rigid.
\end{theorem}
\begin{proof}
The distance from $L_k$ to the nearest square tends to infinity, so all dyadic rationals lie in $A(\delta)$. For an integer $z\ge1$ let $T_z(N)$ be the set of $n\in(N/2,N]$ for which $m^2-n^2=L_k-z$ for some $k$ and some $m>n$. So $n$ serves $P$ at width $h$ unless $n\in T_{p+e}$ with $p\in P$ and $1\le e\le h$.

Take the $N$ of the assumption, and fix $Z$. We count the pairs $(z,n)$ with $z\le Z$ and $n\in T_z(N)$, according to $m$. The case $m\le c_k$ is impossible for large $n$, since then $n^2=m^2-L_k+z\le z$. If $m=c_k+1$, then $n^2=D_k+z$; so $D_k<N^2$, and for large $n$ a given $k$ occurs only once, because there is at most one square in $(D_k,D_k+Z]$. So these pairs number at most $BN$. If $m\ge c_k+2$, then $n^2>m^2-L_k>2c_k$, so $c_k<N^2/2$, $L_k\le N^4$ and $k\le(N^4/c)^{1/\alpha}$; and $n$ is determined by the divisor $m-n$ of $L_k-z>0$. So these pairs number $O(N^{4/\alpha+\epsilon})=o(N)$ for every small $\epsilon>0$. Hence
\[
\sum_{z\le Z}\#T_z(N)\le BN+o(N).
\]

Pass to a sequence of such $N$ along which $\mu(z)=\lim 2\,\#T_z(N)/N$ exists for every $z$. Then $\sum_z\mu(z)\le2B$. Choose $p_1$ with $\sum_{z>p_1}\mu(z)<\frac12$. Let $P$ be a finite set of integers $p\ge p_1$, let $h\ge1$ and $Z=\max P+h$. The $n\in(N/2,N]$ that do not serve $P$ at width $h$ lie in the sets $T_z(N)$ with $p_1<z\le Z$, so for large $N$ of the sequence they are fewer than $(N/2)\cdot\frac34$. Hence $P$ is served at width $h$ by arbitrarily large $n$. This is the assumption of Theorem~\ref{thm:classes} with $c=1$.
\end{proof}
The choice of a subsequence can be avoided. Let $T_z$ be the set of all $n$ with $m^2-n^2=L_k-z$ for some $k$ and some $m>n$, so that $T_z(N)=T_z\cap(N/2,N]$. Suppose only that there is a constant $C$ such that, for every $Z$, there are arbitrarily large $N$ with $\sum_{z\le Z}\#T_z(N)\le CN$. Then there is $p_1$ such that for every finite set $F$ of integers $z>p_1$ there are arbitrarily large $n$ that lie in no $T_z$ with $z\in F$. Otherwise one finds disjoint finite sets $F_1,\dots,F_J$, with $J>2C$, such that every large $n$ lies in some $T_z$ with $z\in F_i$, for each $i$; then the sum is at least $JN/2>CN$.

\begin{corollary}\label{cor:two}
Suppose that $L_k\ge ck^{\alpha}$ with $\alpha>4$ and that $(c_k+1)^2-L_k\ge ck^2$ for all $k$, where $c>0$. Then $\delta$ is rigid if and only if $L_k-c_k^2\to\infty$, and if and only if $A(\delta)$ is uncountable.
\end{corollary}
\begin{proof}
Here $D_k\to\infty$ and $\#\{k:D_k\le N^2\}\le N/\sqrt c$. So $L_k-c_k^2\to\infty$ implies rigidity by Theorem~\ref{thm:density}. The other implications are as in the proof of Theorem~\ref{thm:sparse}.
\end{proof}

\noindent\textbf{An example beyond the earlier criteria.} Let $m_k=2^{k+4}$ and $L_k=m_k^2-(k+1)^2+1$. Then $c_k=m_k-1$, $(c_k+1)^2-L_k=k(k+2)$ and $L_k-c_k^2\to\infty$. So $\delta$ is rigid by Corollary~\ref{cor:two}. Theorem~\ref{thm:sparse} does not apply, because $k(k+2)/k^{2+\eta}\to0$ for every $\eta>0$. Theorem~\ref{thm:avoid} does not apply either: for every large $n$ and $k=n-1$ we have $m_k^2-n^2=L_k-1$, which lies in $[L_k-w_k,L_k)$ as soon as $w_k\ge1$.

\noindent\textbf{The bound is the right one.} Let $g(N)\to\infty$. Then there is a sequence that is not rigid, with $L_k-c_k^2\to\infty$, $D_k\to\infty$, $L_k$ growing exponentially, a set of coefficients of dimension $1$, and $\#\{k:D_k\le N^2\}\le Ng(N)$ for all large $N$. Indeed, the proof of Theorem~\ref{thm:shadow} uses of the numbers $r_i$ only that they increase and that $r_i\ge4^i$. Take $T_i$ with $g(N)\ge2i$ for all $N\ge T_i$, and then $r_i\ge T_i^2$; so at most $g(N)/2$ of the $r_i$ lie below $N^2$ for large $N$, also if $g$ is not monotone. One may then take $m_k=(8r_1+33)2^k-16$, because the pairs with $i=1$ give $D_k\le k^2+2r_1k-r_1$. The number of pairs with $D\le N^2$ is then at most $(N+1)g(N)/2$. For these sequences, whose pairs are enumerated by nondecreasing $D$, and more generally for every nondecreasing enumeration of the numbers $D_k\to\infty$ with $\#\{k:D_k\le N^2\}/N\to\infty$, also $D_k=o(k^2)$: all pairs with $D<D_k$ precede the index $k$, that is $k\ge\#\{k':D_{k'}\le D_k-1\}+1$, and with $N=\lfloor\sqrt{D_k-1}\rfloor$ this gives $k/\sqrt{D_k}\to\infty$. Without the ordering the statement $D_k=o(k^2)$ can fail, even for distances of actual sequences: $D_k=k^4$ for $k$ a power of $2$ and $D_k=k$ otherwise gives $\#\{k:D_k\le N^2\}/N\to\infty$ but $D_k/k^2=k^2$ at the powers of $2$. These numbers are the distances of an actual sequence: choose integers $m_k$ successively with $m_k\ge D_k+k+1$ and $m_k^2-D_k>m_{k-1}^2-D_{k-1}$, and put $L_k=m_k^2-D_k$. Since $1\le D_k\le2m_k-1$ we have $(m_k-1)^2\le L_k<m_k^2$, so $c_k=m_k-1$ and $(c_k+1)^2-L_k=D_k$, and $L_k-c_k^2=2m_k-1-D_k\ge D_k+2k+1\to\infty$; the same choice can impose any prescribed increasing lower bound on $m_k$. What remains true without the ordering is the incompatibility with the assumption of Corollary~\ref{cor:two}: if $D_k\ge ck^2$ for all large $k$, then $\#\{k:D_k\le N^2\}\le N/\sqrt c+O(1)$, so the quotient is bounded.

Without the counting assumption the conclusion of Theorem~\ref{thm:density} is false. In the proof of Theorem~\ref{thm:shadow} one may take $m_k=65\cdot2^k-16$, since the pairs with $i=1$ give $D_k\le k^2+8k-4$. Then $L_k$ is of order $4^k$, the other assumptions of Theorem~\ref{thm:density} hold, and $\delta$ is not rigid; here $\#\{k:D_k\le N^2\}/N\to\infty$, since every single $i$ gives asymptotically $N$ of the pairs. The assumption is not necessary either: for the sequences of Theorem~\ref{thm:threshold} the same quotient tends to infinity, since for every $i$ the number of its pairs with $D\le N^2$ is still $(1-1/\nu_i)N+O_i(1)\ge N/2+O_i(1)$, and those of case \textup{(a)} are rigid. With $r_i=4^i$ the number $\#\{k:D_k\le N^2\}$ is in fact of order $N\log N$, for the sequence of Theorem~\ref{thm:shadow} and for those of Theorem~\ref{thm:threshold}. The bound from above is the count in the proof of Theorem~\ref{thm:shadow}. For the bound from below, each of the $\lfloor\log_4N\rfloor$ numbers $r_i\le N$ gives, with $n=r_i+s$ and $1\le s\le N/3$, at least $\lfloor N/3\rfloor/2-1$ pairs, and for them $D=2r_is+s^2-r_i\le\frac79N^2$. For arbitrary rows $r_i$ the count is exact: a pair $(i,n)$ with $n>r_i$ has $D=n^2-r_i^2-r_i\le x$ if and only if $n\le\sqrt{r_i^2+r_i+x}$, so the number of pairs with $D\le x$ is $\sum_{i\ge1}\max\bigl(0,\lfloor\sqrt{r_i^2+r_i+x}\rfloor-r_i\bigr)$, and only the rows with $r_i<x$ contribute.

\medskip
Theorem~\ref{thm:density} also gives the rigidity statement of Theorem~\ref{thm:sparse}: there $\#\{k:D_k\le N^2\}=o(N)$, and $L_k$ grows at least like $k^{4+2\eta}$.

\medskip
The assumption $(c_k+1)^2-L_k\ge ck^2$ of Corollary~\ref{cor:two} forces $c_k\ge(ck^2-1)/2$, so that $L_k$ grows at least like $k^4$ in any case. At $\alpha=4$ the argument for Theorem~\ref{thm:density} breaks down: it ends with the assumption of Theorem~\ref{thm:classes} for $c=1$, and this can fail.

\begin{theorem}\label{thm:oneclass}
There are a sequence $\delta_k=2^{-L_k}$ and a constant $c>0$ such that, with $c_k=\lfloor\sqrt{L_k}\rfloor$, the following holds.
\begin{enumerate}
\item[\textup{(a)}] $ck^4\le L_k\le k^4/c$ and $(c_k+1)^2-L_k\ge ck^2$ for all $k$, and $L_k-c_k^2\to\infty$.
\item[\textup{(b)}] For every $p_1$ there is a finite set $P$ of integers $p\ge p_1$, disjoint from $W_1$, that no large $n$ serves at width $1$.
\end{enumerate}
\end{theorem}
\begin{proof}
Let $q$ divide $W$. Then
\[
(2h^2+q^2)^2-\Bigl(2qh-\frac Wq\Bigr)^{2}=4h^4+4Wh+q^4-\frac{W^2}{q^2}.
\]
So suppose that $L=4h^4+4Wh+x$ is one of the exponents, and that $n=2qh-W/q$ is positive and $m=2h^2+q^2$ is larger than $n$. Then $m^2-n^2+(z-1)=L-1$ for $z=x+W^2/q^2-q^4$. That is, $n$ does not serve the place $z-1$ at width $1$.

The exponents will be the numbers $4h^4+4W_fh+x_f$ with $h\in H_f$ and $h\ge h_f$, for $f=0,1,2,\dots$, in increasing order, each taken once. Here $W_f,x_f,h_f$ are positive integers and $H_f$ is a periodic set of positive integers. The family $f=0$ has $W_0=x_0=1$ and $h_0=5$, and $H_0$ is the set of all positive integers; then $4h+1\le h^2$ for $h\ge h_0$. The others come in blocks of four.

\emph{The block number $b\ge1$.} Take a prime $M>6\cdot2^b$, and a finite set $S$ of odd primes other than $M$ such that
\[
\prod_{q\in S,\ q\equiv a\ (\mathrm{mod}\ M)}\Bigl(1-\frac1q\Bigr)\le\frac1M\qquad\text{for every }a\not\equiv0\pmod M.
\]
It exists by Dirichlet's theorem, because the reciprocals of the primes in such a class have a divergent sum. (For a finite set of primes $q$ one has $\prod(1-1/q)\le\bigl(1+\sum1/q\bigr)^{-1}$.) Let $U$ be the set of $n$ for which no $q\in S$ satisfies both $q\mid n$ and $qn\equiv-1\pmod M$. It is periodic. The class $n\equiv0\pmod M$ lies in $U$, and in every other class modulo $M$ the proportion of $U$ is at most $1/M$. So $U$ has density at most $2/M$.

Two families, $\mu\in\{0,1\}$, take for $H$ the multiples of $M$, and $W=W_\mu$ with $W_\mu\equiv\mu\pmod2$, $W_\mu\equiv1\pmod M$ and $W_\mu\equiv0\pmod{q^2}$ for $q\in S$. Let $n\notin U$ be large, $n\equiv\mu\pmod2$, and $q$ as in the definition of $U$. Then $h=(n+W_\mu/q)/(2q)$ is an integer divisible by $M$: indeed $q$ divides $W_\mu/q$, the number $n+W_\mu/q$ is even, and $q\,(n+W_\mu/q)=qn+W_\mu\equiv0\pmod M$.

Two more families, $\nu\in\{0,1\}$, take $W=2-\nu$ and for $H$ the set of $h$ with $2h-W\in U$. If $n\in U$ is large and $n\equiv\nu\pmod2$, then $h=(n+W)/2$ belongs to it.

So every large $n$ is of the form $2qh-W/q$ for one of the four families, with $h\in H$ and with $q\in S$ or $q=1$. The block therefore has $2|S|+2$ places $z-1$ such that every large $n$ fails to serve one of them. The period $M\prod_{q\in S}q$ of $U$ is odd, so the $h$ with $2h-W\in U$ have the same density as $U$. Hence the sets $H$ of the four families have densities $1/M$, $1/M$ and at most $2/M$, $2/M$, with sum less than $2^{-b}$.

\emph{The choice of $x_f$ and $h_f$,} family by family. For $f\ge1$ take $x_f$ so large that the places of the family are at least $b$, and so that none of the corresponding numbers $z$ is an exponent from an earlier family. This is possible, since the exponents of finitely many families form a set of density $0$. Then take $h_f\ge f$ so large that $4h_f^4$ exceeds all places chosen so far, that $4W_fh+x_f\le h^2$ for $h\ge h_f$, and that $h_f\ge2^f\pi_f$, where $\pi_f$ is a period of $H_f$. So no number $z$ is an exponent, and all places lie outside $W_1$.

\emph{The properties.} An exponent that comes from $h$ satisfies $4h^4<L\le4h^4+h^2$. So $\lfloor\sqrt L\rfloor=2h^2$, $L-4h^4\ge4h$ and $(2h^2+1)^2-L\ge3h^2$. This gives $L_k-c_k^2\to\infty$. Let $\mathcal N(g)$ be the number of exponents that come from $h\le g$. A family contributes only if $h_f\le g$, and then at most $d_fg+\pi_f\le(d_f+2^{-f})g$ exponents, where $d_f$ is the density of $H_f$. Hence $\mathcal N(g)\le4g$. The family $0$ alone gives $\mathcal N(g)\ge g-h_0$. So if $L_k$ comes from $h$, then $k\le4h$ and $h\le k+h_0+1$. This gives~\textup{(a)}.

For~\textup{(b)} take the places of a block with $b\ge p_1$.
\end{proof}
So the sequence satisfies the assumptions of Theorem~\ref{thm:density} with $\alpha=4$ in place of $\alpha>4$, but not that of Theorem~\ref{thm:classes} with $c=1$. In this sequence each coincidence built into the construction for a given place involves numbers $n$ of one parity only. A modification of the construction defeats every splitting of the places that is eventually periodic, and gives the exact growth.

\begin{theorem}\label{thm:periodic}
Let $\omega(k)>0$ be nondecreasing with $\omega(k)\to\infty$. There is a sequence $\delta_k=2^{-L_k}$ such that, with $c_k=\lfloor\sqrt{L_k}\rfloor$, the following holds.
\begin{enumerate}
\item[\textup{(a)}] $L_k/k^4\to4$ and $\bigl((c_k+1)^2-L_k\bigr)/k^2\to4$, and $k\le L_k-c_k^2\le k\,\omega(k)$ for all large $k$.
\item[\textup{(b)}] For all integers $A\ge1$, $r$, $p_1\ge0$ and $H\ge1$ there is a finite nonempty set $P$ of integers $p\ge p_1$, all congruent to $r$ modulo $A$ and disjoint from $W_H$, that no large $n$ serves at width $1$.
\end{enumerate}
\end{theorem}
\begin{proof}
We change the proof of Theorem~\ref{thm:oneclass}.

\emph{The blocks.} Take pairs $(A_b,r_b)$ with $0\le r_b<A_b$, $b\ge1$, among which every such pair occurs infinitely often. In the block number $b$ take a prime $M>6\cdot2^{b+1}$ that does not divide $A_b$, and let the finite set $S$ consist of odd primes $q\equiv1\pmod{A_b}$ other than $M$, with the same bound $1/M$ for the product over each class $a\not\equiv0\pmod M$. It exists because, by the Chinese remainder theorem and Dirichlet's theorem, the reciprocals of the primes $q$ with $q\equiv a\pmod M$ and $q\equiv1\pmod{A_b}$ have a divergent sum. Define $U$, the four families and their sets $H$ as before. Now the densities of the four sets $H$ add to less than $2^{-b-1}$, so the sum $d$ of the densities $d_f$ over all $f\ge1$ is at most $\frac12$. Every large $n$ is again of the form $2qh-W_f/q$ for a family $f$ of the block and $h\in H_f$. Since $q\equiv1\pmod{A_b}$ we have $W_f/q\equiv W_f\pmod{A_b}$, so if $x_f\equiv r_b+2-W_f^2\pmod{A_b}$, then all places $x_f+(W_f/q)^2-q^4-1$ of the family are congruent to $r_b$.

\emph{The choices.} Let $g(h)=\min\bigl(\sqrt h,\ \tfrac12\omega(\max(1,\lfloor h/2\rfloor))\bigr)$, which is nondecreasing and tends to infinity. For $f=1,2,\dots$ in turn, with $b$ the block of $f$, take $x_f$ in its residue class so large that the places $p$ of the family are at least $b$, that $x_f$ differs from the earlier $x_i$, and that no $p+j$ with $1\le j\le b$ equals a number $4h^4+4W_ih+x_i$ with $h\ge1$ from an earlier family $i$, the family $0$ included. These finitely many conditions exclude a set of $x_f$ of density $0$. Then take $h_f\ge f$ so large that $h_f\ge2^f\pi_f$; that $4W_fh+x_f\le h\,g(h)$ for $h\ge h_f$; that $4h_f^4$ exceeds $p+b'$ for every place $p$ chosen so far, where $b'$ is the block of $p$; and that $4W_fh+x_f\ne4W_ih+x_i$ for $h\ge h_f$ and $i<f$. So the places of the block $b$ lie outside $W_b$, and no exponent arises twice. For the family $0$ take $h_0$ with $4h+1\le h\,g(h)$ for $h\ge h_0$, and keep of the $h\ge h_0$ only those with $\lfloor(1-d)h\rfloor>\lfloor(1-d)(h-1)\rfloor$.

\emph{The properties.} An exponent that comes from $h$ is $L=4h^4+e$ with $4h\le e\le h\,g(h)\le h^2$. So $\lfloor\sqrt L\rfloor=2h^2$. Let $\mathcal N(g_0)$ be the number of exponents that come from $h\le g_0$. The family $0$ contributes $(1-d)g_0+O(1)$. A family $f\ge1$ contributes $d_fg_0+O(\pi_f+h_f)$, at most $(d_f+2^{-f})g_0$, and nothing if $h_f>g_0$. Since $\sum_f(d_f+2^{-f})$ converges, $\mathcal N(g_0)/g_0\to(1-d)+d=1$. If $L_k$ comes from $h$, then $\mathcal N(h-1)<k\le\mathcal N(h)$, so $h/k\to1$. As $g(h)\le\sqrt h$, this gives $L_k/k^4\to4$ and $((2h^2+1)^2-L_k)/k^2\to4$. For large $k$ we have $k/2\le h\le2k$, and $L_k-c_k^2=e$ is at least $4h\ge k$ and at most $h\,g(h)\le\frac12h\,\omega(\lfloor h/2\rfloor)\le k\,\omega(k)$.

For~\textup{(b)} take a block with $(A_b,r_b)$ equal to $(A,r\bmod A)$ and $b\ge\max(p_1,H)$. Its places are at least $p_1$, congruent to $r$ modulo $A$ and outside $W_b\supseteq W_H$, and every large $n$ fails to serve one of them at width $1$.
\end{proof}
Consequently, for this sequence and any width $h$, a splitting into finitely many classes with the property required in Theorem~\ref{thm:classes} has no class that contains all large terms of an infinite arithmetic progression: \textup{(b)} gives in such a class a set that is disjoint from $W_h$ and is not served at width $h$ by large $n$, since a set not served at width $1$ is not served at width $h$. In particular no eventually periodic splitting has the property. We do not know whether a splitting none of whose classes contains such a tail can have it, nor whether such a sequence is rigid.

In the constructions of Theorems~\ref{thm:oneclass} and~\ref{thm:periodic} all places can also be taken at distance at least $2$ from each other, as Theorem~\ref{thm:covers} requires: places of one family differ by more than $2$, and each earlier place excludes only finitely many further values of $x_f$. This does not give the assumption of Theorem~\ref{thm:covers}, in which the serving numbers $n$ have to satisfy $p\le n^2+c$.

For exponents given by one polynomial in $k^2$ of degree $2$ the question can be settled completely.

\begin{lemma}\label{lem:conic}
Let $D,C,H\ge1$ be integers. The equation $x^2=Dy^2+C$ has at most $4C+2$ solutions in positive integers $x,y$ with $H\le y<2H$.
\end{lemma}
\begin{proof}
Different solutions have different $y$. Let $(x,y)$ and $(x',y')$ be solutions with $y<y'<2H$ and $y\ge H$, and put $\Delta=xy'-x'y$. Then $\Delta\,(xy'+x'y)=x^2y'^2-x'^2y^2=C(y'^2-y^2)>0$, so that $\Delta\ge1$. Since $x\ge y$ and $x'\ge y'$, we have $xy'+x'y\ge2yy'$, and therefore $\Delta\le C(y'^2-y^2)/(2yy')<Cy'/(2y)<C$. So $x/y-x'/y'=\Delta/(yy')$ is at least $1/(4H^2)$ and at most $C/H^2$. Thus the numbers $x/y$ of the solutions lie in an interval of length $C/H^2$ and are at least $1/(4H^2)$ apart; so there are at most $4C+1$ of them. In fact the numbers $x/y$ lie between $\sqrt D$ and $\sqrt{D+C/H^2}$, so there are at most $1+2C/\sqrt D$ of them.
\end{proof}

\begin{theorem}\label{thm:quartic}
Let $\alpha\ge1$, $a$ and $b$ be integers, and let $\delta_k=2^{-L_k}$ with $L_k=\alpha^2k^4+ak^2+b$ for all large $k$. Then $\delta$ is rigid if and only if $2\alpha$ does not divide $a$.
\end{theorem}
\begin{proof}
Write $a=2\alpha\beta+\gamma$ with integers $\beta$ and $0\le\gamma<2\alpha$, and put $c_k=\alpha k^2+\beta$ and $e_k=\gamma k^2+b-\beta^2$. Then $L_k=c_k^2+e_k$ for large $k$. If $\gamma=0$, then $L_k+\beta^2-b$ is a square, and the gaps $L_{k+1}-L_k$ are unbounded; so $\delta$ is not rigid by Corollary~\ref{cor:squares}.

Let $\gamma>0$. Then $e_k\to\infty$ and $(c_k+1)^2-L_k=(2\alpha-\gamma)k^2+2\beta+1-b+\beta^2\to\infty$. So $c_k=\lfloor\sqrt{L_k}\rfloor$ for large $k$, and all dyadic rationals lie in $A(\delta)$. Fix an integer $z>b$. We show that the number of $n\in(N/2,N]$ with $m^2-n^2=L_k-z$ for some $k$ and some $m>n$ is $o(N)$.

For the $k<N^{7/8}$ the number $L_k$ is $O(N^{7/2})$, and $n$ is determined by the divisor $m-n$ of $L_k-z>0$. So these $k$ give $N^{7/8+o(1)}$ numbers $n$. Let $k\ge N^{7/8}$ and $N$ be large. If $m\le c_k$, then $n^2=m^2-L_k+z\le z-e_k<0$, which is impossible. So $m=c_k+j$ with $j\ge1$, and
\[
n^2=(2\alpha j-\gamma)k^2+(j+\beta)^2+z-b.
\]
Here $D=2\alpha j-\gamma\ge j$ and $C=(j+\beta)^2+z-b\ge1$. In particular $k<n\le N$. Take $H=2^rN^{7/8}\le N$ with an integer $r\ge0$, and let $H\le k<2H$. Since $jH^2\le Dk^2<n^2\le N^2$, we have $j\le(N/H)^2$. For each such $j$ there are at most $4C+2=O(j^2)$ pairs $(k,n)$ by Lemma~\ref{lem:conic}. The sum over $j\le(N/H)^2$ is $O((N/H)^6)=O(N^{3/4})$, and there are $O(\log N)$ values of $r$. This gives the claim.

Now let $h\ge1$ and let $P$ be a finite set of integers $p>\lvert b\rvert$. If $n$ does not serve $P$ at width $h$, then $m^2-n^2=L_k-(p+e)$ for some $m>n$, $k$, $p\in P$ and $1\le e\le h$. By the claim, this happens for $o(N)$ numbers $n\in(N/2,N]$. So $P$ is served at width $h$ by arbitrarily large $n$, and Theorem~\ref{thm:classes} applies with $c=1$.
\end{proof}
So $2^{-(k^4+k^2)}$ is rigid and $2^{-(k^4+2k^2)}$ is not. For $2\alpha\nmid a$ these sequences satisfy $(c_k+1)^2-L_k\ge ck^2$ with a constant $c>0$ and are rigid, although $L_k$ is only of order $k^4$. The sequences of Theorems~\ref{thm:oneclass} and~\ref{thm:periodic} are not of this form. The case $L_k=k^4+k^2$ and the method of counting in dyadic bands arose in discussion with ChatGPT; the criterion above extends that argument.

For $L_k=k^4+k^2$ and each fixed integer $z>0$ the number of $n$ counted in the proof is even $O(N^{5/6+\epsilon})$ for every $\epsilon>0$, with a constant that depends on $z$ and $\epsilon$. For $k<N^{5/6}$ use the divisor bound. For $H\le k<2H$ with $H\ge N^{5/6}$ write $n^2=(2j-1)k^2+j^2+z$, where $1\le j\le(N/H)^2$; by the bound $1+2C/\sqrt D$ these equations give $O_z\bigl((N/H)^5\bigr)$ numbers $n$, and we add over the dyadic $H$. The restriction to large $z$ cannot be dropped: if $L_k=k^4+k^2+b$ with $b\ge2$ and $z=b-1$, then every $n=k$ has $m=k^2+1>n$ with $m^2-n^2=L_k-z$. Nor does it suffice to treat each $j$ separately, for instance by Pell's equation: this controls only the $k\ge\eta N$ with a fixed $\eta>0$.

Terms of odd degree can be included.

\begin{theorem}\label{thm:quarticgen}
Let $\alpha\ge1$, $\beta$, $\gamma$, $g$, $u$ and $v$ be integers with $0\le g<2\alpha$, and let $\delta_k=2^{-L_k}$ with $L_k=(\alpha k^2+\beta k+\gamma)^2+gk^2+uk+v$ for all large $k$. Then $\delta$ is rigid if and only if $g>0$, or $g=0$ and $u>0$.
\end{theorem}
\begin{proof}
Put $P(k)=\alpha k^2+\beta k+\gamma$ and $e_k=gk^2+uk+v$. If $g=0$ and $u=0$, then $L_k-v$ is a square and Corollary~\ref{cor:squares} applies. Let $g=0$ and $u<0$, put $w=-u$, and let $a\in A(\delta)$. For large $k$ and $n=P(k)$ we have $a\delta_ks_n=a2^{wk-v}$. So there is $K$ with $\lVert a2^{wk-v}\rVert<2^{-w-2}$ for all $k\ge K$. If a real number $x$ satisfies $\lVert x2^{wi}\rVert<2^{-w-2}$ for all $i\ge0$, then the differences $d_i$ between $x2^{wi}$ and the nearest integers satisfy $d_{i+1}=2^wd_i$ and are bounded, so $d_0=0$. Hence $a2^{wK-v}$ is an integer. So $A(\delta)$ is countable, and $\delta$ is not rigid by Corollary~\ref{cor:classify}, since the gaps are unbounded.

Let now $g>0$, or $g=0$ and $u>0$. Then $e_k\to\infty$ and $2P(k)+1-e_k\to\infty$. So $\lfloor\sqrt{L_k}\rfloor=P(k)$ for large $k$, and all dyadic rationals lie in $A(\delta)$. We show that for every large integer $z$ the number of $n\in(N/2,N]$ with $m^2-n^2=L_k-z$ for some $k$ and some $m>n$ is $o(N)$; then Theorem~\ref{thm:classes} applies as in the proof of Theorem~\ref{thm:quartic}.

The $k<N^{19/20}$ give $N^{19/20+o(1)}$ numbers $n$, as before. Let $k\ge N^{19/20}$. If $m\le P(k)$, then $n^2\le z-e_k<0$. So $m=P(k)+j$ with $j\ge1$, and
\[
n^2=Dk^2+(2\beta j-u)k+j^2+2\gamma j+z-v,\qquad D=2\alpha j-g\ge j.
\]
With $X=2Dk+2\beta j-u$ this reads $(2Dn)^2=DX^2+DC$, where $C=4D(j^2+2\gamma j+z-v)-(2\beta j-u)^2$. Since $D\ge j$, we have $C\ge1$ for all $j\ge1$ when $z$ is large; and $C=O(j^3)$. For large $k$ we have $Dk\le X\le3Dk$, so that $n^2\ge X^2/(4D)\ge jk^2/4$. Hence $k\le2n$, and for $H\le k<2H$ we get $j\le4(N/H)^2$ and $X\in[DH,6DH)$. Apply Lemma~\ref{lem:conic} with $x=2Dn$ and $y=X$ on the intervals $[2^iDH,2^{i+1}DH)$, $i=0,1,2$: for each $j$ there are $O(DC)=O(j^4)$ pairs $(k,n)$ with $H\le k<2H$. The sum over $j\le4(N/H)^2$ is $O((N/H)^{10})=O(N^{1/2})$, and $H=2^rN^{19/20}$ takes $O(\log N)$ values.
\end{proof}
A polynomial $\alpha^2k^4+a_3k^3+a_2k^2+a_1k+a_0$ with integer coefficients has the form of Theorem~\ref{thm:quarticgen} when $2\alpha$ divides $a_3$: take $\beta=a_3/(2\alpha)$, then $\gamma$ and $g$ by dividing $a_2-\beta^2$ by $2\alpha$ with remainder, and $u=a_1-2\beta\gamma$, $v=a_0-\gamma^2$. For example, $2^{-(k^4+k)}$ is rigid and $2^{-(k^4-k)}$ is not.

The remaining cubic coefficients are covered by the following, which with Theorem~\ref{thm:quarticgen} decides rigidity for every polynomial of degree $4$ with integer coefficients whose leading coefficient is a positive square.

\begin{corollary}\label{cor:quarticall}
Let $\alpha\ge1$, $a_3$, $a_2$, $a_1$ and $a_0$ be integers such that $2\alpha$ does not divide $a_3$, and let $\delta_k=2^{-L_k}$ with $L_k=\alpha^2k^4+a_3k^3+a_2k^2+a_1k+a_0$ for all large $k$. Then $\delta$ is rigid.
\end{corollary}
\begin{proof}
Put $d=2\alpha$. For $0\le r<d$ the number $L_{d\ell+r}$ is a polynomial in $\ell$ with leading coefficient $\alpha_r^2$, where $\alpha_r=\alpha d^2$, and with coefficient $2\alpha_r\beta_r$ of $\ell^3$, where $\beta_r=4\alpha^2r+a_3$. So it has the form of Theorem~\ref{thm:quarticgen} with some integers $\gamma_r$, $u_r$, $v_r$ and $0\le g_r<2\alpha_r$. Here $g_r>0$: the coefficient of $\ell^2$ is $d^2(6\alpha^2r^2+3a_3r+a_2)=\beta_r^2+2\alpha_r\gamma_r+g_r$, and $d^2$ divides $2\alpha_r\gamma_r$; so $g_r=0$ would imply that $d^2$ divides $\beta_r^2$, hence that $d$ divides $\beta_r$ and $a_3$.

By the proof of Theorem~\ref{thm:quarticgen}, applied to each of the $d$ sequences $\ell\mapsto L_{d\ell+r}$, all dyadic rationals are coefficients of each of them, and for every large integer $z$ the number of $n\in(N/2,N]$ with $m^2-n^2=L_{d\ell+r}-z$ for some $\ell$ and some $m>n$ is $o(N)$. Since there are finitely many $r$, both statements hold for the sequence $(L_k)$ itself; finitely many initial terms add only finitely many $n$. So Theorem~\ref{thm:classes} applies as before.
\end{proof}
For example, $2^{-(k^4+k^3)}$ is rigid.

\subsection{Quartics whose leading coefficient is not a square}
A leading coefficient that is not a square can behave differently.

\begin{proposition}\label{prop:pell}
Let $A$ be a positive integer that is not a square, let $r\ne0$, $s$ and $c$ be integers, and let $\delta_k=2^{-L_k}$ with $L_k=(rk+s)^2(Ak^2+1)+c$ for all large $k$. Then $\delta$ is not rigid.
\end{proposition}
\begin{proof}
Pell's equation $t^2=Ak^2+1$ has infinitely many solutions in positive integers $k$ and $t$. For these $k$ the number $L_k-c=\bigl((rk+s)t\bigr)^2$ is a square, and the gaps $L_{k+1}-L_k$ are unbounded. So Corollary~\ref{cor:squares} applies. Indeed $A(\delta)\subseteq2^c\Z$.
\end{proof}
So $2^{-(Ak^4+k^2)}$ is not rigid. For every polynomial $L_k$ of degree $4$ with integer coefficients and leading coefficient $A$, the assumption $(c_k+1)^2-L_k\ge ck^2$ of Corollary~\ref{cor:two} fails. Indeed $\sqrt{L_k}=q(k)+O(1/k)$ with a polynomial $q$ of degree $2$ whose leading coefficient $\sqrt A$ is irrational. So the fractional parts $f_k$ of $\sqrt{L_k}$ are uniformly distributed by Weyl's theorem~\cite{Weyl}, and $\bigl((c_k+1)^2-L_k\bigr)/k^2=2\sqrt A\,(1-f_k)+O(1/k)$. Likewise $(L_k-c_k^2)/k^2=2\sqrt A\,f_k+O(1/k)$, so that each of the two distances to the squares, divided by $k^2$, is uniformly distributed on $[0,2\sqrt A]$. This does not show that such a sequence is not rigid.

How often such a quartic comes close to a square is decided by Siegel's theorem: a nonsingular affine curve of genus $1$ has only finitely many integral points~\cite[Chapter~IX]{Silverman}.

\begin{proposition}\label{prop:siegel}
Let $P$ be a polynomial of degree $4$ with integer coefficients whose leading coefficient $A>0$ is not a square.
\begin{enumerate}
\item[\textup{(a)}] If $j$ is an integer and $P(k)+j=m^2$ for infinitely many positive integers $k$, then $j=-P(r)$ for a rational $r$ with $P'(r)=0$.
\item[\textup{(b)}] Let $P(k)=Ak^4+Bk^2+C$. The distance from $P(k)$ to the nearest square tends to infinity if and only if $B=0$ or the equation $t^2-Au^2=B$ has no integer solution. If $B\ne0$ and it has one, then $2^{-P(k)}$ is not rigid.
\end{enumerate}
\end{proposition}
\begin{proof}
\textup{(a)} If $P+j$ has no repeated root, then $y^2=P(x)+j$ is a nonsingular affine curve of genus $1$. If it has a repeated irrational root, then $P+j=Ah^2$, where $h$ is the minimal polynomial of the root; so $m^2=Ah(k)^2$ forces $h(k)=0$, as $A$ is not a square. Hence $P+j$ has a repeated rational root $r$.

\textup{(b)} The distance tends to infinity if and only if, for each integer $j$, the number $P(k)+j$ is a square for only finitely many $k$. By \textup{(a)} and $P'(k)=2k(2Ak^2+B)$, only two kinds of $j$ have to be considered. If $r^2=-B/(2A)$ with a rational $r\ne0$, then $P-P(r)=A(x^2-r^2)^2$, which is a square at an integer only where it vanishes. The other is $j=-C$, where $m^2=k^2(Ak^2+B)$, that is, $m=kt$ with $t^2-Ak^2=B$. If $B=0$, no positive $k$ satisfies this. If $B\ne0$ and $t^2-Au^2=B$ has a solution, then multiplying $t+u\sqrt A$ by powers of a solution of Pell's equation gives solutions with arbitrarily large $u>0$. This proves the equivalence. In the last case $P(k)-C$ is a square for infinitely many $k$, and Corollary~\ref{cor:squares} applies.
\end{proof}
In \textup{(a)} the polynomial $(P(x)-P(r))/(x-r)^2$ of degree $2$ moreover has two different roots, since otherwise $P+j$ is $A$ times the square of a rational polynomial. For such a shift $m^2=(k-r)^2Q(k)$ with $Q=(P-P(r))/(x-r)^2$. So for $k\ne r$ the solutions correspond to the rational points $(k,z)$ of the conic $z^2=Q(k)$ with $k$ a positive integer and $(k-r)z$ an integer; if $r$ is a positive integer, there is in addition the solution $k=r$, $m=0$. In \textup{(b)} the equation has no solution for instance when $B$ is not a square modulo some prime divisor of $A$, as for $A=3$ and $B=2$.

So for $L_k=Ak^4$, and in all the other cases of \textup{(b)} with the distance tending to infinity, every dyadic rational is a coefficient; we do not know whether these sequences are rigid.

\subsection{How often $Ak^4$ is close to a square}\label{sec:nearsq}
In this subsection $L_k=Ak^4$, where $A$ is a positive integer that is not a square, $\alpha=\sqrt A$, $c_k=\lfloor\alpha k^2\rfloor$, $D_k=(c_k+1)^2-L_k$, and $Q(N)$ is the number of $k$ with $D_k\le N^2$. Theorem~\ref{thm:density} asks for $Q(N)\le BN$, so one would like to know how $Q(N)$ grows. By Proposition~\ref{prop:siegel} it is finite for every $N$.

What is known, and what is open:
\begin{itemize}
\item the $k\le N^{3/2}/\log N$ contribute $(\sqrt2\,A^{-1/4}+o(1))N$ (Propositions~\ref{prop:bulk} and~\ref{prop:middle});
\item every interval $(K,2K]$ with $K\ge N$ contains only $O(N^2)$ of the remaining $k$, and these come from the squares in $O(N^2)$ linear recurrences (Proposition~\ref{prop:pellseq});
\item in one such recurrence the squares are far apart, but discarding the recurrences that have no late term passing finitely many fixed congruence tests cannot leave only $O(N)$ of them (Proposition~\ref{prop:oneseq});
\item whether $Q(N)=O(N)$ is not known.
\end{itemize}

\begin{proposition}\label{prop:bulk}
For every fixed $R>0$ the number of $k\le RN$ with $D_k\le N^2$ is asymptotically $N\int_0^R\min\bigl(1,1/(2\alpha x^2)\bigr)\,dx$. Hence
\[
\liminf_{N\to\infty}\frac{Q(N)}{N}\ge\sqrt2\,A^{-1/4}.
\]
The asymptotic for $k\le RN$ holds for every polynomial of degree $4$ with integer coefficients and leading coefficient $A$.
\end{proposition}
\begin{proof}
Let $P$ be such a polynomial and $f_k$ the fractional part of $\sqrt{P(k)}$. As after Proposition~\ref{prop:pell}, the $f_k$ are uniformly distributed, and $(\lfloor\sqrt{P(k)}\rfloor+1)^2-P(k)=2\alpha\,(1-f_k)\,k^2+o(k^2)$. Apply the uniform distribution on blocks of length proportional to $N$: for $k$ near $xN$ the proportion of $k$ with this number at most $N^2$ tends to $\min\bigl(1,1/(2\alpha x^2)\bigr)$. The lower bound follows by letting $R\to\infty$, since the integral over $(0,\infty)$ equals $\sqrt2\,A^{-1/4}$.
\end{proof}

\begin{proposition}\label{prop:middle}
For $R\ge1$ and $X\ge RN$ the number of $k$ with $RN<k\le X$ and $D_k\le N^2$ is $O\bigl(N/R+X^{2/3}(\log2X)^{1/3}\bigr)$. Consequently the number of $k\le N^{3/2}/\log N$ with $D_k\le N^2$ is $(\sqrt2\,A^{-1/4}+o(1))N$.
\end{proposition}
\begin{proof}
Put $e(x)=\exp(2\pi ix)$. Since $\lVert q\alpha\rVert\ge1/((2\alpha+1)q)$ for all integers $q\ge1$, squaring and differencing give $\sum_{b<k\le b+M}e(h\alpha k^2)=O\bigl(\sqrt{hM\log2M}\bigr)$ for $h\ge1$, uniformly in $b$. So by the inequality of Erd\H{o}s and Tur\'an~\cite{KN}, the number of $k$ in such a block with the fractional part of $\alpha k^2$ in a given interval of length $\ell$ differs from $\ell M$ by $O\bigl(M^{2/3}(\log2M)^{1/3}\bigr)$. If $K<k\le2K$ and $D_k\le N^2$, then the fractional part of $\alpha k^2$ is at least $1-N^2/(2\alpha K^2)$. So for $K\ge N$ such $k$ number at most $N^2/(2\alpha K)+O\bigl(K^{2/3}(\log2K)^{1/3}\bigr)$. The sum over $K=RN,2RN,4RN,\dots$ up to $X$ gives the first assertion. With $X=N^{3/2}/\log N$ it is $O(N/R)+o(N)$, and the second follows from Proposition~\ref{prop:bulk} by letting $R\to\infty$.
\end{proof}
Let $H(N)$ be the number of $k>N^{3/2}/\log N$ with $D_k\le N^2$. So $Q(N)=O(N)$ if and only if $H(N)=O(N)$, and $Q(N)/N\to\sqrt2\,A^{-1/4}$ if and only if $H(N)=o(N)$.

Two more general forms hold. Put $Q_R(N)=\#\{k\le RN:D_k\le N^2\}$. Then $Q(N)/N\to\sqrt2\,A^{-1/4}$ if and only if
\[
\lim_{R\to\infty}\limsup_{N\to\infty}\frac{Q(N)-Q_R(N)}{N}=0,
\]
because $Q_R(N)/N$ has a limit for each $R$ by Proposition~\ref{prop:bulk}, and these limits tend to $\sqrt2\,A^{-1/4}$. And the cutoff $N^{3/2}/\log N$ can be replaced by any $X_N$ with $X_N/N\to\infty$ and $X_N^2\log(2X_N)=o(N^3)$: then
\[
\#\{k\le X_N:D_k\le N^2\}=\bigl(\sqrt2\,A^{-1/4}+o(1)\bigr)N .
\]
This follows from Propositions~\ref{prop:bulk} and~\ref{prop:middle} on letting first $N$ and then $R$ tend to infinity, since $X_N^{2/3}(\log2X_N)^{1/3}=o(N)$.

For the larger $k$ we use positive integers $t,s$ with $t^2-As^2=1$. Let $S_N$ be the set of pairs of integers $(a,b)$ with $b\ge0$, $a>tb/s$ and $1\le a^2-Ab^2\le N^2$, and for $(a,b)\in S_N$ define $a_j,b_j$ by $a_j+b_j\alpha=(a+b\alpha)(t+s\alpha)^j$, $j\ge0$. Then $b_{j+2}=2t\,b_{j+1}-b_j$ and $a_j^2-Ab_j^2=a^2-Ab^2$.

\begin{proposition}\label{prop:pellseq}
\begin{enumerate}
\item[\textup{(a)}] Every interval $(K,2K]$ with $K\ge N$ contains $O(N^2)$ numbers $k$ with $D_k\le N^2$.
\item[\textup{(b)}] For $K\ge N/\sqrt{2\alpha}$ the $k>K$ with $D_k\le N^2$ correspond one to one to the triples $(a,b,j)$ with $(a,b)\in S_N$, $j\ge0$, $b_j=k^2$ and $k>K$.
\item[\textup{(c)}] The set $S_N$ has $\frac{\log(t+s\alpha)}{2\alpha}N^2+O(N)$ elements, and $a<tN$ and $b<sN$ for $(a,b)\in S_N$. Hence $Q(N)=O(N)$ if and only if the number of squares $b_j=k^2$ with $k>N^{3/2}/\log N$, averaged over $S_N$, is $O(1/N)$.
\end{enumerate}
\end{proposition}
\begin{proof}
\textup{(a)} For two such $k<k'$ we have $\lVert\alpha(k'^2-k^2)\rVert\le N^2/(2\alpha K^2)$. Since $k'^2-k^2\le4K(k'-k)$, the lower bound for $\lVert q\alpha\rVert$ gives $k'-k\ge\alpha K/(2(2\alpha+1)N^2)$.

\textup{(b)} Let $m^2-Ab^2=d\ge1$ with integers $m>0$, $b\ge0$. There is exactly one $j\ge0$ with $\sqrt d\le(m+b\alpha)(t+s\alpha)^{-j}<(t+s\alpha)\sqrt d$, and the pairs $(a,b')$ with $\sqrt d\le a+b'\alpha<(t+s\alpha)\sqrt d$ and norm $d$ are those with $b'\ge0$ and $a>tb'/s$. So every such solution is $(a_j,b_j)$ for exactly one $(a,b)\in S_N$ and one $j$, if $d\le N^2$. A $k$ with $D_k\le N^2$ gives the solution $(c_k+1,k^2)$. Conversely, if $b_j=k^2$ with $k>K$, then $0<a_j-\alpha k^2=d/(a_j+\alpha k^2)<N^2/(2\alpha k^2)<1$, so that $a_j=c_k+1$ and $D_k=d$.

\textup{(c)} Write $a=\sqrt d\cosh\theta$ and $b\alpha=\sqrt d\sinh\theta$. Then $S_N$ consists of the integer points of the region $0<d\le N^2$, $0\le\theta<\log(t+s\alpha)$, up to points near its boundary. The region has area $\frac{\log(t+s\alpha)}{2\alpha}N^2$ and boundary length $O(N)$, and in it $a<tN$ and $b<sN$. The last assertion follows from \textup{(b)} and Proposition~\ref{prop:middle}.
\end{proof}

\begin{proposition}\label{prop:oneseq}
\begin{enumerate}
\item[\textup{(a)}] There is $c>0$ such that for large $N$ at least $cN^{3/2}$ pairs of $S_N$ have a square $b$. For any finitely many moduli the sequence $(b_j)$ of such a pair has arbitrarily late terms that are squares modulo all of them, but only finitely many of its terms are squares.
\item[\textup{(b)}] Let $(a,b)\in S_N$ and $d=a^2-Ab^2$, and let $b_i=k^2$ and $b_j=l^2$ with $0<k<l$ and $j-i$ even. Then $l>2\alpha k^2/\sqrt d$ and $j-i>2\log(2\alpha k/N)/\log(t+s\alpha)$.
\item[\textup{(c)}] For $(a,b)\in S_N$ and $Y\ge X>N/(2\alpha)$ the number of squares $b_j=k^2$ with $X<k\le Y$ in the sequence is at most
\[
2\Bigl\lfloor1+\log_2\frac{\log(2\alpha Y/N)}{\log(2\alpha X/N)}\Bigr\rfloor.
\]
\end{enumerate}
\end{proposition}
\begin{proof}
\textup{(a)} For $b=r^2\le sN/(2t)$ the admissible $a$ fill an interval of length at least $N/2$. The matrix with rows $(t,As)$ and $(s,t)$ has finite order modulo every integer, so $b_j$ is congruent to $b$ for arbitrarily large $j$. A square $b_j=k^2$ makes $Ak^4+d$ a square, which happens only finitely often by Proposition~\ref{prop:siegel}.

\textup{(b)} Put $\lambda=(t+s\alpha)^{(j-i)/2}=u+v\alpha$ and $m=a_i$, so that $m^2-Ak^4=d$. Then $l^2=(2u^2-1)k^2+2uvm>\lambda^2k^2$, hence $l>\lambda k$, and $E=l^2+k^2-2ukl=(l-\lambda k)(l-k/\lambda)$ is a positive integer with $E(E+4ukl)=4u^2v^2d$. Hence $d>kl/(uv^2)>4Akl/\lambda^3>4Ak^2/\lambda^2$, that is, $\lambda>2\alpha k/\sqrt d$, and so $l>\lambda k>2\alpha k^2/\sqrt d$. Since $d\le N^2$, also $\lambda>2\alpha k/N$.

\textup{(c)} By \textup{(b)} the numbers $2\alpha k/N$ for the squares with indices of one parity satisfy: each is larger than the square of the preceding one. The first of those with $X<k$ exceeds $2\alpha X/N>1$, so the $r$-th has logarithm at least $2^{r-1}\log(2\alpha X/N)$. This is at most $\log(2\alpha Y/N)$.
\end{proof}
So for every fixed $\theta>3/2$ each sequence has only boundedly many squares $k^2$ with $N^{3/2}/\log N<k\le N^\theta$, and there are $O(N^2)$ such $k$ altogether. This does not bound the number of sequences that have one. By \textup{(a)} of Proposition~\ref{prop:oneseq}, tests modulo finitely many fixed numbers cannot give such a bound merely by discarding the sequences that have no arbitrarily late term passing them. The moduli may depend on $N$. Sieves with moduli that grow with the index, and weighted sieves, are not excluded. A single modulus can remove some of the recurrences: for $A=2$, $t=17$, $s=12$ and $(a,b)=(3,2)$ the matrix with rows $(t,As)$ and $(s,t)$ is the identity modulo $4$, so that $b_j\equiv2$ modulo $4$ and no $b_j$ is a square.

The pairs in Proposition~\ref{prop:oneseq}\textup{(a)} can be counted asymptotically. The number of $(a,b)\in S_N$ for which $b$ is a positive square is $v N^{3/2}+O(N)$, where
\[
v=\int_0^{\sqrt s}f(x)\,dx>0,\qquad f(x)=\sqrt{1+Ax^4}-\frac ts\,x^2 .
\]
Indeed for $b=r^2$ the admissible $a$ are the integers with $tr^2/s<a\le\sqrt{N^2+Ar^4}$, and this interval has positive length exactly when $r^2<sN$. So the number is the sum of $Nf(r/\sqrt N)+O(1)$ over these $r$, and $f$ decreases from $1$ to $0$ on $[0,\sqrt s]$.

Tests that are prescribed in advance do not help either, even if the moduli grow. Let $(a,r^2)\in S_N$ with $r\ge1$, and let $M_1,M_2,\dots$ be positive integers. There are $j_i\ge i$ with $b_{j_i}\equiv r^2$ modulo $M_i$, and for large $i$ the number $b_{j_i}$ is not a square: take for $j_i$ a large multiple of the order of the matrix modulo $M_i$, and recall that only finitely many terms of the sequence are squares. The order does not depend on the pair, so finitely many moduli are passed at one common index by all such pairs. This does not give a number that is not a square and passes all moduli at one index, because a positive integer that is a square modulo every integer is a square.

\begin{example}\label{ex:sparse}
The limiting distribution of the numbers $D_k/k^2$ does not decide whether $Q(N)=O(N)$. For $j\ge2$ and $2^{j^4}\le k<2^{j^4}+j^3$ replace $Ak^4$ by $(\lfloor\alpha k^2\rfloor+1)^2-j^2$. The new exponents still increase for large $k$ and are $Ak^4+O(k^2)$, both distances to the squares still tend to infinity, and the distribution of the numbers $D_k/k^2$ is unchanged, since the changed $k$ have density $0$. But now all these $k$ with $j\le N$ are counted, so that $Q(N)\ge\sum_{j=2}^{N}j^3$.
\end{example}

The statements of this subsection up to here were aimed at the pairs with $m=c_k+1$. The proof of Theorem~\ref{thm:density} also has to count the pairs with $m\ge c_k+2$, and there it uses a growth faster than $k^4$. For $L_k=Ak^4$ these pairs can be reduced as follows. Fix an integer $z\ge1$ and consider the triples of positive integers $(n,k,m)$ with
\[
N/2<n\le N,\qquad m>n,\qquad m\ge c_k+2,\qquad m^2-n^2=Ak^4-z.
\]
Here $m^2-Ak^4=n^2-z$ lies between $1$ and $N^2$ for large $N$. So there are exactly one pair $(a,b)\in S_N$ and one $j\ge0$ with $m=a_j$ and $k^2=b_j$, as in the proof of Proposition~\ref{prop:pellseq}\textup{(b)}.

\begin{proposition}\label{prop:higher}
Let $N$ be large.
\begin{enumerate}
\item[\textup{(a)}] In these triples $a\ge n$ and $j=O(\log N)$. For $1\le H\le tN$ the number of triples with $a-n\le H$ is
\[
O\bigl((\sqrt{NH}+H)\log(2H)\log(2N)+\sqrt N\bigr).
\]
In particular there are $O(N\log^2N)$ triples altogether.
\item[\textup{(b)}] There are $O(\sqrt N)$ triples with $a=n$.
\item[\textup{(c)}] For every $\eta>0$ the number of triples with $a-n\le N/(\log N)^{4+\eta}$ is $O\bigl(N/(\log N)^{\eta/2}\bigr)$, hence $o(N)$.
\end{enumerate}
The constants depend on $A$, $z$, $t$, $s$ and, in \textup{(c)}, on $\eta$.
\end{proposition}
\begin{proof}
Put $d=n^2-z$, so that $a^2-Ab^2=d$ and $N^2/8<d<N^2$. By Proposition~\ref{prop:pellseq}\textup{(c)} we have $a<tN$ and $b<sN$. Since $m\ge c_k+2$,
\[
d\ge(c_k+2)^2-Ak^4>2c_k+3>2\alpha k^2.
\]
So $k^2<N^2/(2\alpha)$ and $m+\alpha k^2\le2\alpha k^2+\sqrt d<2N^2$. As $m+\alpha k^2=(a+b\alpha)(t+s\alpha)^j\ge\sqrt d\,(t+s\alpha)^j$, this gives $(t+s\alpha)^j<8N$. So each pair $(a,b)$ occurs in $O(\log N)$ triples, because $(a,b)$ and $j$ determine $m$, $k$ and $n^2=a^2-Ab^2+z$.

We have $a^2\ge d>(n-1)^2$, so $a\ge n$. Put $q=a-n$. Then
\[
Ab^2-z=q(2n+q).
\]
Let first $1\le q\le H$. Then $b=O(\sqrt{qN})$ and $Ab^2\equiv z$ modulo $q$. The number of residues $b$ modulo $q$ with this property is $O(\tau(q))$, where $\tau(q)$ is the number of divisors: $x=Ab$ satisfies $x^2\equiv Az$ modulo $Aq$, and for a fixed $D\ne0$ the congruence $x^2\equiv D$ modulo $r$ has $O(2^{\omega(r)})$ solutions, where $\omega(r)$ is the number of primes dividing $r$. Since $q$ and $b$ determine $n$, there are $O\bigl(\tau(q)(\sqrt{N/q}+1)\bigr)$ pairs $(a,b)$ with the given $q$. Now $\sum_{q\le H}\tau(q)=O(H\log(2H))$ and $\sum_{q\le H}\tau(q)q^{-1/2}=O(\sqrt H\log(2H))$. So there are $O\bigl((\sqrt{NH}+H)\log(2H)\bigr)$ such pairs.

Now let $q=0$. Then $Ab^2=z$, so $b$ is one fixed positive integer $b_0$, if there is one. Write $(t+s\alpha)^j=u_j+v_j\alpha$ with integers $u_j$, $v_j$. Then $m+\alpha k^2=(n+b_0\alpha)(u_j+v_j\alpha)$, so that $k^2=v_jn+u_jb_0$. For $j=0$ this gives $m=n$, which is excluded. Let $j\ge1$. Then $u_j$ and $v_j$ have no common divisor and $k^2\equiv u_jb_0$ modulo $v_j$. This congruence has $O(2^{\omega(v_j)})=O(v_j^{1/4})$ solutions modulo $v_j$, with a constant that depends only on $b_0$. Moreover $k=O(\sqrt{v_jN})$, because $u_j/v_j\le t/s$. So there are $O\bigl(v_j^{1/4}(\sqrt{N/v_j}+1)\bigr)$ numbers $k$ for this $j$, and each of them determines $n$. The numbers $v_j$ grow geometrically and $v_j=O(N)$, so the sum over $j$ is $O(\sqrt N)$. This is \textup{(b)}.

The two counts give \textup{(a)}, with $H=tN$ for all the triples, and $H=N/(\log N)^{4+\eta}$ gives \textup{(c)}.
\end{proof}
By Proposition~\ref{prop:siegel}\textup{(b)} the distance from $Ak^4$ to the nearest square tends to infinity. So the proof of Theorem~\ref{thm:density} would show that $2^{-Ak^4}$ is rigid, if there were $\eta>0$, $B$ and arbitrarily large $N$ with $Q(N)\le BN$ such that, along these $N$ and for each $z$, the triples with $a-n>N/(\log N)^{4+\eta}$ were $o(N)$. Neither of the two is known.

What these arguments do not give:
\begin{itemize}
\item They do not show that $Q(N)=O(N)$, and even this would not by itself prove rigidity. Theorem~\ref{thm:density} assumes a growth faster than $k^4$, which it uses for the pairs with $m\ge c_k+2$, and here $L_k$ has order $k^4$. Proposition~\ref{prop:higher} treats only a part of these pairs.
\item The uniform distribution concerns intervals of fixed length, whereas a bounded distance to a square corresponds to length of order $k^{-2}$.
\item Roth's theorem does not show that the distance tends to infinity: a bounded distance gives approximations $m/k^2$ of $\sqrt A$ with error of order $(k^2)^{-2}$, only at the exponent $2$.
\item Pell's equation alone does not settle it, because the restriction to squares $b_j=k^2$ cannot be dropped.
\item A bounded number of far squares in every sequence would give only $O(N^2)$ of them, and none of the bounds above controls where the last one is.
\end{itemize}

\subsection{The finest topology for a countable group of coefficients}\label{sec:countfinest}
Every countable set of coefficients can be served \two{Theorem~4.6}. For a countable additive subgroup $A$ of $\R$ the finest serving topology can be written down, and it serves nothing beyond $A$. The compact sets used for this, and two facts about them, are in~\cite{PVGfull}; there the family of these sets is noted to be countable and cofinal \full{Remark~12.14}.

Let $K$ be the compact group of all homomorphisms from $\R$ to $\T$, let $e(x)\in K$ be $t\mapsto xt$ modulo $1$, put $(D_ag)(t)=g(at)$ for $g\in K$, and let $K_S$ be the closure of $e(S)$ in $K$. Let $A=\{\alpha_1,\alpha_2,\dots\}$, repetitions allowed, and
\[
C_n=e([-n,n])+n\bigl(D_{\alpha_1}K_S+\dots+D_{\alpha_n}K_S\bigr),
\]
where $nX$ is the sum of $n$ copies of $X$. The sets $C_n$ are compact, symmetric and increasing, and $C_n+C_n\subseteq C_{2n}$. Let $G_A$ be their union, with the topology in which a set is open if it meets every $C_n$ in a relatively open set, and let $\gamma_A$ be the topology that $e$ induces on $\R$ from $G_A$.
\begin{theorem}\label{thm:countfinest}
Let $A$ be a countable additive subgroup of $\R$.
\begin{enumerate}
\item[\textup{(a)}] $\gamma_A$ is a group topology with $\tau_B\subsetneq\gamma_A\subseteq\tau_E$, and it serves $A$.
\item[\textup{(b)}] $\gamma_A$ is the finest group topology that serves $A$.
\item[\textup{(c)}] The set $aS$ is totally bounded for $\gamma_A$ if and only if $a\in A$. So $A$ is the set $H_{\gamma_A}$.
\item[\textup{(d)}] If $A'\supsetneq A$ is another countable subgroup, then $\gamma_{A'}$ is strictly coarser than $\gamma_A$.
\end{enumerate}
\end{theorem}
\begin{proof}
\emph{$G_A$ is a topological group.} It is a subgroup of $K$, its topology is finer than that of $K$, and $g\mapsto-g$ is continuous. For addition it suffices that a set $O\subseteq G_A\times G_A$ which meets every $C_n\times C_n$ in an open set is open. Let $(x,y)\in O$ with $x,y\in C_N$. Take compact neighbourhoods $P_N$ of $x$ and $Q_N$ of $y$ in $C_N$ with $P_N\times Q_N\subseteq O$, and then, by the compactness of $P_n\times Q_n$, compact neighbourhoods $P_{n+1}$ of $P_n$ and $Q_{n+1}$ of $Q_n$ in $C_{n+1}$ with $P_{n+1}\times Q_{n+1}\subseteq O$; the compact set $P_n$ lies in the relative interior of $P_{n+1}$, and likewise for $Q_n$. The union of the interiors of the $P_n$ in $C_n$ is open in $G_A$: on a fixed $C_m$ the interiors of the $P_n$ with $n<m$ are contained in the interior of $P_m$, and those with $n\ge m$ have open traces. The same holds for the $Q_n$, and their product is a neighbourhood of $(x,y)$ in $O$.

Hence $\gamma_A$ is a group topology. It contains $\tau_B$, and it is contained in $\tau_E$ because $e$ is continuous from $[-n,n]$ into $C_n$.

\emph{The real points.} Put $J_n=[-n,n]+n(\alpha_1S+\dots+\alpha_nS)$. Then $e^{-1}(C_n)=J_n$ \full{Proposition~12.11}. Since $e(J_n)$ is dense in $C_n$ and $C_n$ has the topology of $K$, the topologies $\gamma_A$ and $\tau_B$ agree on $J_n$. Every member of the ideal with coefficients in $A$ lies in some $J_n$.

\emph{Nothing beyond $A$.} Let $r\notin A$ and $E=\{r(s_n-s_l):l<n\}$. Then $E\cap J_m$ is finite for every $m$ \full{Lemma~12.12}. Hence $e(E)$ meets every $C_m$ in a finite set, so it is closed in $G_A$, and $\R\setminus E$ is a $\gamma_A$-neighbourhood of $0$. But $0$ lies in the $\tau_B$-closure of $E$: given a symmetric Bohr neighbourhood $W$ of $0$, take a smaller one $U$ with $U-U\subseteq W$; finitely many translates of $U$ cover the compact completion of $(\R,\tau_B)$, so two of the points $rs_n$ lie in one translate, and their difference, with the larger index first, is in $W$. So $\gamma_A\ne\tau_B$, which completes \textup{(a)}, and $\gamma_A$ does not induce the Bohr topology on $[-1,1]+rS+(-r)S$, which contains $E\cup\{0\}$. This and the Bohr traces on the $J_n$ give \textup{(c)} by \two{Theorem~7.1}.

\textup{(b)} Let $\gamma$ serve $A$. It induces the Bohr topology on every member of the ideal with coefficients in $A$, in particular on every $J_n$ and on $J_{2n}$ \two{Theorem~7.1}. Since $J_n-J_n\subseteq J_{2n}$, a $\gamma$-neighbourhood of $0$ contains the trace on $J_{2n}$ of a Bohr neighbourhood, and the inclusion of $J_n$ into the completion of $(\R,\gamma)$ is uniformly continuous for the uniformity of $C_n$. So it extends to a continuous map on $C_n$. These maps fit together to a continuous map from $G_A$ into the completion which is the identity on $\R$. Hence $\gamma\subseteq\gamma_A$.

\textup{(d)} The topology $\gamma_{A'}$ serves $A$, so $\gamma_{A'}\subseteq\gamma_A$ by \textup{(b)}, and the two differ by \textup{(c)}.

The proof of \textup{(d)} gives more. For countable subgroups $A$ and $B$ we have $\gamma_B\subseteq\gamma_A$ if and only if $A\subseteq B$. If $A\subseteq B$, then $\gamma_B$ serves $B$ and hence $A$, so $\gamma_B\subseteq\gamma_A$ by \textup{(b)}. Conversely, if $\gamma_B\subseteq\gamma_A$ and $a\in A$, then $aS$ is $\gamma_A$-totally bounded by \textup{(c)}, hence totally bounded for the coarser topology $\gamma_B$, so $a\in B$ by \textup{(c)}. So $A\mapsto\gamma_A$ reverses and reflects inclusion.
\end{proof}
So every countable subgroup of $\R$ occurs as the set $H_\gamma$, and no countable set that can be served is maximal. For all real coefficients the coherent topology of the corresponding union of compact sets is not a group topology \two{Corollary~5.6}.

\section{Further observations and arithmetic examples}\label{sec:arith}
\subsection{The lacunary ideal and Kazhdan sets}
Recall that a subset $Q$ of a topological group is a \emph{Kazhdan set} if there is $\varepsilon>0$ such that every continuous unitary representation of the group with a unit vector that each $x\in Q$ moves by less than $\varepsilon$ has a non-zero invariant vector~\cite{BHV}. Let $Q=[-m,m]+a_1S+\dots+a_rS$ with real $a_1,\dots,a_r$. Then $Q$ is not a Kazhdan subset of $\R$, and so no member of $\mathcal I_S$ is. Indeed, there are $\delta_k\ne0$ with $\delta_k\to0$ and $a_1,\dots,a_r\in A(\delta)$ \two{Corollary~4.3, Theorem~4.6}. Then $\sup_{x\in Q}\lVert\delta_kx\rVert\to0$, as in the proof of \two{Proposition~4.2}, while the characters $x\mapsto\delta_kx$ modulo $1$ are not trivial. As one-dimensional representations they move $1$ arbitrarily little on $Q$ and have no non-zero invariant vector.

\subsection{Topologies on \texorpdfstring{$\mathbb Q$}{Q} from prime powers with square exponents}
In this section $\Pi$ is a finite nonempty set of primes; the letter $S$ keeps its meaning. For $p\in\Pi$ and $k\in\Z$ put $P_p(k)=\sup_{n\ge1}\lVert k/p^{n^2}\rVert$, and let $P_\Pi=\max_{p\in\Pi}P_p$, which gives a group topology on $\Z$. For $q\in\mathbb Q$ and an integer $d\ge1$ put $P_{p,d}(q)=\sup_{n\ge0}\lVert q/(dp^{n^2})\rVert$ and $P_{\Pi,d}=\max_{p\in\Pi}P_{p,d}$. Let $\gamma_\Pi$ be the topology on $(\mathbb Q,+)$ with base at $0$ the sets $\{q:P_{\Pi,d}(q)<e\}$, $d\ge1$, $e>0$.

\begin{theorem}\label{thm:primechar}
Suppose that every continuous character of $(\Z,P_\Pi)$ is $k\mapsto\theta k$ modulo $1$ with a rational $\theta$. Then $\gamma_\Pi$ is a Hausdorff, metrizable, locally quasi-convex group topology on $\mathbb Q$, coarser than the usual one, multiplication by every rational is continuous, and the continuous characters of $\gamma_\Pi$ are the maps $q\mapsto rq$ modulo $1$ with $r\in\mathbb Q$.
\end{theorem}
\begin{proof}
The sets form a base of a group topology, because $P_{\Pi,d}$ is subadditive and $P_{\Pi,d}\le(D/d)P_{\Pi,D}$ when $d$ divides $D$. For $q\ne0$ and large $n$ the number $q/p^{n^2}$ is not an integer, so the topology is Hausdorff, and countably many sets suffice. It is coarser than the usual topology since $P_{\Pi,d}(q)\le|q|/d$. For integers $a$ and $b\ge1$ we have $P_{\Pi,d}(aq/b)\le|a|\,P_{\Pi,bd}(q)$. The set $\{P_{\Pi,d}\le1/(4j)\}$ consists of the $q$ with $\lVert iq/(dp^{n^2})\rVert\le\frac14$ for $1\le i\le j$, $n\ge0$ and $p\in\Pi$; so it is quasi-convex.

The term $n=0$ shows that $q\mapsto aq/d$ modulo $1$ is continuous. Conversely, let $\chi$ be a continuous character. It is continuous for the usual topology, so $\chi(q)=cq$ modulo $1$ with a real $c$. Take $d$ and $e$ with $\lVert cq\rVert\le\frac14$ whenever $P_{\Pi,d}(q)<e$. For $q=dk$ with $k\in\Z$ the term $n=0$ vanishes, so $P_{\Pi,d}(dk)=P_\Pi(k)$. Hence the character $k\mapsto cdk$ of $\Z$ maps a neighbourhood of $0$ for $P_\Pi$ into $[-\frac14,\frac14]$ modulo $1$. A character with this property is continuous, as one sees by taking preimages under the multiplications by $1,\dots,j$. So $cd$ is rational.
\end{proof}

The assumption holds when $\Pi$ has one element, since the continuous characters of $(\Z,P_p)$ have parameters in $\Z[1/p]$ \cite[Theorem~4.4]{ABM}. It holds when $\Pi$ has two elements: diagonal density is then known, and the continuous characters of $(\Z,P_\Pi)$ are the sums of those of the $(\Z,P_p)$ \cite{PSM}. More generally it holds whenever diagonal density holds for $\Pi$, that is, whenever $\Z$ is dense in the product of the completions of the $(\Z,P_p)$.

\begin{corollary}\label{cor:primejoin}
For distinct primes $p$ and $q$ the topology generated by $\gamma_{\{p\}}$ and $\gamma_{\{q\}}$ has the same continuous characters as each of them.
\end{corollary}
\begin{proof}
It is $\gamma_{\{p,q\}}$. Apply Theorem~\ref{thm:primechar} to $\{p,q\}$, $\{p\}$ and $\{q\}$.
\end{proof}

\subsection{Transfer to the real line}
Let $f\colon\R\to\mathbb Q$ be a nonzero $\mathbb Q$-linear map; such maps come from a Hamel basis. The transfer below is the method of the author's earlier work on Hamel-based vector group topologies, compare~\cite{YHamel}, and no novelty is claimed for it. Let $\Theta$ be the coarsest group topology on $\R$ that is finer than $\tau_E$ and makes all maps $x\mapsto f(ax)$, $a\in\R$, continuous into $(\mathbb Q,\gamma_\Pi)$.

\begin{theorem}\label{thm:primeline}
$\Theta$ is a Hausdorff group topology on $\R$ in which multiplication by every real number is continuous. It is not discrete and is strictly finer than $\tau_E$. Under the assumption of Theorem~\ref{thm:primechar} its continuous characters are the maps $x\mapsto cx+f(ax)$ modulo $1$ with $c,a\in\R$.
\end{theorem}
\begin{proof}
Multiplication by $b$ turns $x\mapsto f(ax)$ into $x\mapsto f(abx)$, so it is continuous. Since $f(a/n)=f(a)/n$, the sequence $1/n$ converges to $0$; so $\Theta$ is not discrete. The character $x\mapsto f(x)/2$ modulo $1$ is $\Theta$-continuous. If it were $x\mapsto cx$ modulo $1$, then $g(x)=f(x)/2-cx$ would be an additive map with integer values; as $g(x)=ng(x/n)$ is divisible by every $n$, we would get $g=0$ and $f(x)=2cx$, which is not always rational.

Let $\chi$ be a continuous character. There are $a_1,\dots,a_s$, $d$, $e$ and $\eta>0$ with $\lVert\chi(x)\rVert\le\frac18$ whenever $|x|<\eta$ and $P_{\Pi,d}(f(a_jx))<e$ for all $j$. We may take the $a_j$ linearly independent over $\mathbb Q$, changing $d$ and $e$. Then $x\mapsto(f(a_1x),\dots,f(a_sx))$ maps $\R$ onto $\mathbb Q^s$: otherwise some rational $r_j$, not all $0$, would give $f\bigl((\sum_jr_ja_j)x\bigr)=0$ for all $x$. Its kernel $N$ has countable index, so it is dense. On $N$ the character $\chi$ is continuous for $\tau_E$, so $\chi(x)=cx$ modulo $1$ for $x\in N$. Hence $\chi(x)-cx=\varphi(f(a_1x),\dots,f(a_sx))$ with a homomorphism $\varphi\colon\mathbb Q^s\to\T$. The fibres of the map are cosets of $N$, so every $v\in\mathbb Q^s$ with $P_{\Pi,d}(v_j)<e$ is the image of an $x$ with $|x|<\eta$ and $\lVert cx\rVert\le\frac18$. So $\lVert\varphi(v)\rVert\le\frac14$ for these $v$, and $\varphi$ is continuous for the product topology of $\gamma_\Pi$. By Theorem~\ref{thm:primechar}, $\varphi(v)=\sum_jr_jv_j$ modulo $1$ with rational $r_j$. So $\chi(x)=cx+f(ax)$ with $a=\sum_jr_ja_j$. The converse is clear.
\end{proof}

For distinct primes $p$ and $q$, and the same map $f$, the topology generated by the topologies $\Theta$ for $\Pi=\{p\}$ and for $\Pi=\{q\}$ is the topology $\Theta$ for $\Pi=\{p,q\}$, since $\gamma_{\{p,q\}}$ is generated by $\gamma_{\{p\}}$ and $\gamma_{\{q\}}$. So by Theorem~\ref{thm:primeline} it has the same continuous characters as each of the two.

\subsection{Parity cylinders}
Let $f$ be as above, take $u$ with $f(u)=1$, and let $\mathbb Z_{(2)}$ be the rationals with odd denominator. Let $\rho$ be the coarsest group topology on $\R$ that is finer than $\tau_E$ and makes all maps $x\mapsto f(ax)$ continuous into $\mathbb Q$ with the $2$-adic topology. Put $D=\{x:f(x)\in\mathbb Z_{(2)}\}$, and for $x\in D$ let $C(x)=x/2$ if $f(x)\in2\mathbb Z_{(2)}$ and $C(x)=(3x+u)/2$ otherwise.

\begin{proposition}\label{prop:parity}
$\rho$ is a Hausdorff group topology in which multiplication by every real number is continuous; it is not discrete and is strictly finer than $\tau_E$. The set $D$ is an open and closed subgroup, $C$ is a continuous map of $D$ into $D$, and $C(nu)=T(n)u$ for $n\in\Z$, where $T(n)=n/2$ for even $n$ and $T(n)=(3n+1)/2$ for odd $n$. For every $j$ and every word of length $j$ in the letters even and odd, the points of $D$ whose first $j$ iterates have these parities form an open and closed set.
\end{proposition}
\begin{proof}
The first assertion about multiplication is proved as in Theorem~\ref{thm:primeline}. For $x_n=2^n3^{-n^2}$ we have $x_n\to0$ in $\R$ and $f(ax_n)=x_nf(a)\to0$ $2$-adically, so $\rho$ is not discrete. And $u2^{-n}\to0$ in $\R$, while $f(u2^{-n})=2^{-n}$ does not tend to $0$ $2$-adically. The set $\mathbb Z_{(2)}$ is open and closed in $\mathbb Q$, which gives the claim on $D$. We have $f(C(x))=T(f(x))$, with $T$ extended to $\mathbb Z_{(2)}$; so $C(D)\subseteq D$. On each of the two open and closed pieces of $D$ the map $C$ is affine, hence continuous. The last assertion follows.
\end{proof}
Nothing is claimed here about the behaviour of the iterates; that the parity word determines one residue class of $f(x)$ modulo $2^j$ is classical~\cite{BL}.

\subsection{A PVG from small integers}
Choose positive integers $t_1<t_2<\cdots$ with $P_\Pi(t_n)<2^{-n}$ and $t_n/(1+t_1+\dots+t_{n-1})\to\infty$. This is possible: every set $\{k:P_\Pi(k)<\varepsilon\}$ contains positive integers \cite{PSM}, and they are large when $\varepsilon$ is small, since $P_\Pi(k)>0$ for $k\ne0$. Put $A=\{0\}\cup\{\pm t_n:n\ge1\}$, let $\mathcal I_A$ consist of the subsets of the sets $[-m,m]+a_1A+\dots+a_kA$, and let $F\to x$ in $\xi_A$ if $F$ converges to $x$ in $\tau_B$ and has a member in $\mathcal I_A$.

\begin{theorem}\label{thm:primepvg}
\begin{enumerate}
\item[\textup{(a)}] $\xi_A$ is a Hausdorff PVG, strictly coarser than the Euclidean convergence and strictly finer than the convergence of $\tau_B$, and it is not pretopological.
\item[\textup{(b)}] There is a proper filter on $\Z$ that converges to $0$ in $\xi_A$ and in every $(\Z,P_p)$, $p\in\Pi$, and contains the complement of every bounded interval.
\end{enumerate}
\end{theorem}
\begin{proof}
We use one estimate. Let $a_1,\dots,a_k$ be real and consider the sums $\sum_ia_i\epsilon_it_{r_i}$ with $\epsilon_i\in\{-1,0,1\}$. Collecting equal indices gives coefficients from a finite set. So there are $c>0$ and $R$ such that, if the largest index with a nonzero coefficient is $r\ge R$, then the sum has absolute value at least $ct_r$.

Hence $a_1A+\dots+a_kA$ has $O(\log^kX)$ points in $[-X,X]$, and the members of $\mathcal I_A$ have outer Lebesgue density $0$; in particular $\R\notin\mathcal I_A$. The ideal $\mathcal I_A$ contains the bounded sets and is closed under finite unions, sums and dilations. Therefore $\xi_A$ is a PVG \full{Proposition~6.2}, and it is Hausdorff and coarser than the Euclidean convergence. No Bohr neighbourhood of $0$ has density $0$, so the Bohr neighbourhood filter of $0$ does not converge in $\xi_A$.

For~\textup{(b)} put $E_N=\{t_m-t_n:m,n\ge N,\ m\ne n\}$. By compactness of a finite-dimensional torus, $E_N$ meets every Bohr neighbourhood of $0$ in arbitrarily large numbers. So the sets $E_N$, the Bohr neighbourhoods of $0$ and the complements of bounded intervals generate a proper filter $G$ on $\R$. As $E_1\subseteq\Z$ belongs to $G$, the sets of $G$ meet $\Z$ in a proper filter on $\Z$, and $G$ is generated by it. The filter $G$ converges to $0$ in $\xi_A$ because $E_1\subseteq A-A$, and in $(\Z,P_p)$ because $P_p(t_m-t_n)\le2^{1-N}$ on $E_N$. This also shows that $\xi_A$ is not the Euclidean convergence.

It remains to see that $\xi_A$ is not pretopological. Suppose that the intersection of all filters that converge to $0$ contains $I\subseteq[-M,M]+a_1A+\dots+a_kA$. Take $a$ outside the rational span of $a_1,\dots,a_k$. Then $aG$ converges to $0$, so $I$ meets $aE_N$ for every $N$. But in $a(t_m-t_n)-\sum_ia_i\epsilon_it_{r_i}$ with $m\ne n$ the coefficients at the indices $m$ and $n$ do not vanish. By the estimate, applied to $a,-a,a_1,\dots,a_k$, its absolute value exceeds $M$ when $N$ is large, a contradiction.
\end{proof}
The mechanism of part~\textup{(a)} is that of the lacunary PVGs \full{Theorems~6.4 and~7.4}; what is added is the choice of the numbers $t_n$ and the filter of part~\textup{(b)}.

\subsection{Examples and shorter proofs for statements of the earlier articles}\label{sec:fullremarks}
\emph{Cyclic subgroups.} Here is another proof of the first assertion of \full{Proposition~17.4}. Let $\gamma\subseteq\tau_E$ be a group topology, $a\ne0$, and let every $\gamma$-neighbourhood of $0$ contain the intersection of $a\Z$ with a $\tau_B$-neighbourhood of $0$. Since $\tau_B$ is precompact, $a\Z$ is totally bounded for $\gamma$. So is $[0,|a|]$, since $\gamma\subseteq\tau_E$. Hence $\R=a\Z+[0,|a|]$ is totally bounded, that is, $\gamma$ is precompact. A precompact group topology is the weakest one for its continuous characters~\cite{ComfortRoss}, and these are $\tau_E$-continuous; so $\gamma\subseteq\tau_B$.

\emph{The two Bohr topologies.} In \full{Lemma~15.3} the restriction to the pieces cannot be dropped. Let $b_1,b_2$ belong to a Hamel basis and let $\varphi(x)$ be the coefficient of $b_1$ in $x$, modulo $1$. For rationals $q_n\to-b_1/(2b_2)$ the numbers $x_n=\frac12b_1+q_nb_2$ tend to $0$, so also in $\tau_B$, but $\varphi(x_n)=\frac12$.

\emph{Why the assignment has to be coherent.} In \full{Remark~15.9} it is not enough that each set $B_{J,n}$ is symmetric. For $t\in[0,1)$ put $p(t+\Z)=\min(t,2(1-t))$; this is a subadditive function on $\T$. Let $A_n=\{x:p(x+\Z)<2^{-n}\}$, and let $B_{J,n}=\R$ if $J\subseteq A_n$ and $B_{J,n}=\{x:\lVert x\rVert<2^{-n}/3\}$ otherwise. All these sets are symmetric, and the cells of level $n$ together make up $A_n$. Hence $\Phi_B(-\frac1{10})\ge p(-\frac1{10})=\frac15$, while $\Phi_B(\frac1{10})\le\frac18$.

\emph{Diffuse measures.} The part of Wiener's theorem used in \full{Proposition~17.6} has a short proof: for a finite measure $\nu$ without atoms
\[
\frac1{2Y}\int_{-Y}^{Y}\lvert\widehat\nu(u)\rvert^2\,du=\iint\frac{\sin Y(t-s)}{Y(t-s)}\,d\nu(t)\,d\nu(s)\longrightarrow0
\]
by dominated convergence, since the diagonal has measure $0$. The two assertions of \full{Remark~17.13} on diffuse measures can be seen as follows. If $\nu$ is the sum of the standard Gaussian measure and the middle-thirds Cantor measure $\sigma$, then $\lvert\widehat\sigma(x)\rvert=\prod_{j\ge1}\lvert\cos(x/3^j)\rvert$. At $x=2\pi3^n$ the first $n$ factors are $1$ and the product of the others is $\lvert\widehat\sigma(2\pi)\rvert\ne0$, so $\widehat\nu$ does not tend to $0$ at infinity; yet the topology is Euclidean, because $\rho_\nu$ (defined in Section~\ref{sec:measure}) is at least the function of the Gaussian measure alone. And for a diffuse $\nu\ne0$ the function $\rho_\nu$ is positive away from $0$, so it has a positive minimum on every set $\{c\le|x|\le d\}$ with $c>0$. Hence the topology is strictly coarser than the Euclidean one exactly when there are $x_n$ with $|x_n|\to\infty$ and $\rho_\nu(x_n)\to0$.

\emph{A value to be chosen.} In strategy~(2) of \full{Remark~15.9} the even function $f$ must also be given a value at $0$, since $B_{J_0,n}$ with $J_0=[-1,1]$ uses $f(0)$; any value in $(0,1/8)$ will do, for example $f(0)=1/16$. Only the values of $f$ on $(0,\infty)$ are used in the rest of the argument.

\emph{A difference that need not be closed.} In the argument that a $\tau_B$-open set $U$ is open in the topological modification of a PVG $\xi_{\tau_B,\mathcal I}$ (used in \full{Proposition~12.6}) it is not true that $J\setminus U$ is $\tau_B$-closed for $J\in\mathcal I$. For $J=\{1/n:n\ge2\}$ and $U=\R\setminus[0,1]$ the set $U$ is $\tau_B$-open, because $[0,1]$ is Euclidean compact, hence $\tau_B$-compact and $\tau_B$-closed, and $J\setminus U=J$ does not contain $0$, which lies in its $\tau_B$-closure. What the argument needs is the inclusion $\operatorname{cl}_{\tau_B}(J\setminus U)\subseteq\R\setminus U$, and that holds because $J\setminus U$ lies in the $\tau_B$-closed set $\R\setminus U$.

\emph{A shortcut that is not available.} The ideal of the sets of uniform density zero, used in the comparison with~\cite{FKLT} in \two{Remark~6.6}, is not a P-ideal; this is recorded in~\cite{BFMS}. Indeed, the sets $A_n=\bigcup_{j\ge1}\{4^j,4^j+1,\dots,4^j+n-1\}$ have uniform density zero, but a set that contains all but finitely many elements of each $A_n$ contains blocks of consecutive integers of every length. So a statement that assumes a P-ideal cannot be applied to this ideal.

\emph{Three general facts.} Let $(\beta,\mathcal I)$ be admissible. A set is compact for $\xi_{\beta,\mathcal I}$ if and only if it is $\beta$-compact and belongs to $\mathcal I$: if a set $C$ that is compact for $\xi_{\beta,\mathcal I}$ were not in $\mathcal I$, there would be an ultrafilter on $C$ without a member in $\mathcal I$. Hence for $\beta=\tau_B$ and an ideal that contains the bounded sets the compact sets are the Euclidean compact ones, by the theorem of Glicksberg, as in \full{Proposition~9.4}. If $\beta\subseteq\tau_E$ and $\mathcal I$ consists of the bounded sets, then $\xi_{\beta,\mathcal I}$ is the Euclidean convergence, because $\beta$ and $\tau_E$ agree on compact intervals. And for a PVG on $\R$ that lies between the Euclidean and the Bohr convergence, the continuous characters are the maps $x\mapsto bx$ modulo $1$: they are Euclidean continuous, and each of these is Bohr continuous.

\subsection{Remarks and references for the second article}\label{sec:twoRemarks}
The following remarks complete \cite{PVGtwo}; its numbering is used. Write $\Phi_N$, $\Phi$, $\gamma_{\mathrm{av}}$ and $\Lambda$ as there; so $\Phi(x)=\sup_N\Phi_N(x)$ with $\Phi_N(x)=\frac1N\sum_{p=1}^N\lVert2^{-p}x\rVert$.

\emph{The topology $\gamma_{\mathrm{av}}$ lies strictly between $\tau_B$ and $\tau_E$.} By \two{Lemma~6.1} it is a group topology with $\tau_B\ne\gamma_{\mathrm{av}}\subseteq\tau_E$. If it were equal to $\tau_E$, it would be locally quasi-convex, since $\tau_E$ is, and \two{Corollary~6.5(b)} would give $\gamma_{\mathrm{av}}\subseteq\tau_B$. So $\tau_B\subsetneq\gamma_{\mathrm{av}}\subsetneq\tau_E$.

\emph{The group $\Lambda$.} The condition $\sup_n\Phi_N(as_n)\to0$ is
\[
\Lambda=\bigcap_{r\ge1}\bigcup_{M\ge1}\bigcap_{N\ge M}\bigcap_{n\ge1}\{a\in\R:\Phi_N(as_n)\le1/r\},
\]
and each set $\{a:\Phi_N(as_n)\le1/r\}$ is closed, since $\Phi_N$ is continuous. So $\Lambda$ is an $F_{\sigma\delta}$ set; it is not claimed here to be an $F_\sigma$ set. It has the cardinality of the continuum. Indeed, by \two{Lemma~6.3}, $a_e=\sum_{j\ge1}e_j2^{-4^j}\in\Lambda$ for every $e\in\{0,1\}^{\mathbb N}$, and if $e,e'$ first differ at $j$, then $\lvert a_e-a_{e'}\rvert\ge2^{-4^j}-\sum_{l>j}2^{-4^l}>2^{-4^j}-2\cdot2^{-4^{j+1}}>0$, so the numbers $a_e$ are distinct. The proof of \two{Lemma~6.3} uses the quantity $h_E(N)$, the largest number of elements of $E$ among $N$ consecutive integers, because for $p\le N$ the indices that occur are $n^2-p+r$, which lie in a window of $N$ consecutive integers that moves with $n$. The window is used for $p\le\min(N,n^2)$; the terms with $p>n^2$ add up to at most $1$ in the sum $\sum_p\lVert2^{-p}as_n\rVert$. A density measured from $0$ does not bound these counts.

\emph{Hattori's second theorem.} Let $(t_n)$ be a real sequence with $\lvert t_n\rvert\to\infty$ and $B=\{y\in\R:\lVert yt_n\rVert\to0\}$. Since $B=\bigcap_{k\ge1}\bigcup_{N\ge1}\bigcap_{n\ge N}\{y:\lVert yt_n\rVert\le1/k\}$, the set $B$ is an $F_{\sigma\delta}$ set, hence measurable. If it had positive measure, then $E=B\cap[-M,M]$ would have finite positive measure for some $M$, and dominated convergence would give $\int_Ee^{2\pi it_ny}\,dy\to\lvert E\rvert>0$, while the Riemann--Lebesgue lemma applied to the indicator function of $E$ gives $0$. So $B$ is a null set. It is enough that $(t_n)$ is unbounded, since $B$ only gets larger on passing to a subsequence. This is the null set used in the paragraph after \two{Corollary~5.2}. Three further points. First, if a group topology $\gamma$ on $\R$ preserves the limits of the sequences that converge in the usual sense, then $\gamma\subseteq\tau_E$, whether or not $\gamma$ is metrizable: if a $\gamma$-open set $U\ni x$ contained no interval around $x$, there would be $x_n\notin U$ with $x_n\to x$, a contradiction. So in the situation of Hattori's theorem~\cite{Hattori} the assumption $\gamma\subseteq\tau_E$ of \two{Corollary~5.2} holds. Second, Hausdorff cannot be omitted in that corollary, because the indiscrete topology satisfies every other assumption; but it can be replaced by the assumption that $\gamma$ is not indiscrete. For $\gamma$ is precompact by \two{Corollary~5.2}, hence determined by its continuous characters~\cite{ComfortRoss}, so a precompact $\gamma$ with only the trivial continuous character is indiscrete, and any other has a continuous character $x\mapsto cx+\Z$ with $c\ne0$, which leads to the contradiction as in the paragraph after \two{Corollary~5.2}. Third, the non-Hausdorff form of the correspondence between precompact topologies and groups of characters, and the null sets of coefficients for which a real sequence tends to $0$ modulo $1$, are in~\cite{Weber} (Corollaries~2.18 and~2.19, Theorem~3.1).

\emph{The Hattori consequence: three further remarks.} First, the consequence has a direct proof by Baire category, which uses neither \two{Corollary~5.2} nor Fourier analysis. Let $\gamma$ be a Hausdorff group topology on $\R$ with $\gamma\subseteq\tau_E$, let $(t_n)$ be unbounded, and suppose that $at_n\to0$ in $\gamma$ for every $a$. Take a symmetric open neighbourhood $W$ of $0$ with $1\notin4W$, and put $V=\operatorname{cl}_\gamma W$; then $V$ is a $\gamma$-closed neighbourhood of $0$ with $V-V\subseteq4W$, so $1\notin V-V$. Since $\gamma\subseteq\tau_E$ the set $V$ is Euclidean closed, so for every $m$ the set $A_m=\{a\in[0,1]:at_n\in V\text{ for all }n>m\}$ is closed. These sets cover $[0,1]$, so by the theorem of Baire one of them contains an interval $I$ of length $\ell>0$. Take $n>m$ with $\lvert t_n\rvert\ell>1$; then $1=t_n(a-b)=at_n-bt_n$ for some $a,b\in I$, so $1\in V-V$, a contradiction. This proof does not use joint continuity of scalar multiplication. Second, the example of Hattori's Theorem~1 is precompact: its basic neighbourhoods are periodic, with periods $2^n$, and contain an interval around $0$; finitely many translates of the interval cover a fundamental interval of the period, and by periodicity finitely many translates of the neighbourhood cover $\R$. Third, for a precompact abelian group topology that is not Hausdorff, let $N$ be the closure of $\{0\}$. Every open set is a union of cosets of $N$, so the topology is the initial topology of the quotient map onto the Hausdorff precompact group $H/N$, whose continuous characters separate points; so the topology is the initial topology of the pullbacks of these characters.

\emph{Further references.} Erd\H{o}s and Volkmann~\cite{EV} constructed nested additive groups $G(\alpha)$, $0<\alpha<1$, of Hausdorff dimension $\alpha$, which are null; their union over a sequence $\alpha\to1$ is a null subgroup of $\R$ of dimension $1$. So the mere existence of such a group is not new. The construction of~\cite{EV} is not used here to establish the trace property of the groups $A(\delta)$. The nested-arcs construction behind \two{Lemma~4.5} is close to Proposition~3.5 of Eisner and Grivaux~\cite{EG}, and real lacunary sequences with prescribed phase targets are treated in~\cite{Weber} (Proposition~2.13). The sparse-digit method of the proof of \two{Theorem~6.4} is close to that of Das and Ghosh~\cite{DG}, who prove that the subgroup characterized by an arithmetic sequence with respect to an ideal of their class is not an Arbault set; their class $\mathcal H$ is that of the dense P-ideals, so it does not contain the ideal of sets of uniform density zero (see above), and their theorem cannot be applied to it as it stands. That $\tau_B$ is the locally quasi-convex modification of a nonprecompact group topology (\two{Corollary~6.5(b)}) is of a kind known before: Proposition~2.5 of~\cite{DGT} gives such examples for countable groups, and Theorem~4.16 and Corollary~4.17 of~\cite{dlBM} give an explicit one for the Graev topology of a divisibility sequence with bounded ratios. For compatible locally quasi-convex topologies see~\cite{ADMP,AD}, and for the finest group topology that makes a sequence ideal-convergent see~\cite{ADG}.

\emph{The averaged topology as a pullback.} The topology generated by the sets $\{\Phi<\eta\}$ is the pullback along $x\mapsto(2^{-p}x+\Z)_{p\ge1}$ of the translation invariant metric $d_C(u,v)=\sup_N\frac1N\sum_{p\le N}\lVert u_p-v_p\rVert$ on $\T^{\mathbb N}$, since $\Phi(x)=d_C\bigl(0,(2^{-p}x)_p\bigr)$; $\gamma_{\mathrm{av}}$ is its supremum with $\tau_B$. This explains the Ces\`aro structure. It is not claimed that $\gamma_{\mathrm{av}}$ is a known $L_0$ group. The set function $\nu(E)=\sup_N\lvert E\cap[1,N]\rvert/N$ that the averages suggest has $\nu(\{1\})=1$, so it is not diffuse, and the theorem of Sabok on abelian $L_0$ groups of diffuse submeasures~\cite{Sabok} cannot be used as it stands.

\section{Other sequences in place of $2^{n^2}$}\label{sec:other}
The lacunary ideal is built from the numbers $2^{n^2}$. In this section we replace them.
\begin{itemize}
\item For every sequence whose ratios tend to infinity the basic results of~\cite{PVGfull} remain true.
\item For the sequences $p^{n^2}$ with different bases $p$ the ideals can be compared completely.
\item Sequences whose quotient tends to $1$ can give continuum many PVGs that are not comparable, with the same bounds for any two of them.
\item For the geometric sequences $q^n$, whose ratios do not tend to infinity, we get PVGs with the same main properties, also that the topological modification is not a group topology, although the independence theorem fails.
\end{itemize}

\subsection{Notation}
For a sequence $s=(s_n)$ of positive numbers put $S_s=\{0\}\cup\{\pm s_n\}$. A \emph{piece} is a set $[-m,m]+a_1S_s+\dots+a_kS_s$ with real $a_i$, and $\mathcal I_s$ consists of the subsets of the pieces. The ideal $\mathcal I_s$ does not change if finitely many terms are changed, if every term is moved by a bounded amount, or if the sequence is multiplied by a constant different from $0$. If $(\tau_B,\mathcal I_s)$ is admissible \full{Definition~6.1}, let $\xi_s$ be the corresponding PVG: a filter converges to $x$ for $\xi_s$ if it converges to $x$ in $\tau_B$ and has a member in $\mathcal I_s$. Let $\tau_s$ be its topological modification. By \full{Proposition~6.6} a set $U$ belongs to $\tau_s$ if and only if $\operatorname{cl}_{\tau_B}(I\setminus U)$ does not meet $U$ for any $I\in\mathcal I_s$.

Let $K$ be the compact group of all homomorphisms from $\R$ to $\T$, let $e(x)\in K$ be the homomorphism $t\mapsto xt$ modulo $1$, and put $(D_cg)(t)=g(ct)$ for $g\in K$. Then $\tau_B$ is the topology that $e$ induces on $\R$, and $D_ce(x)=e(cx)$. For an ultrafilter $Z$ on $\N$ let $L_s(Z)$ be the limit of $e(s_n)$ along $Z$.

For a free ultrafilter $W$ on $\N$ the \emph{square} of $W$ consists of the sets $X$ of pairs $(l,n)$ for which the set of the $l$ with $\{n:(l,n)\in X\}\in W$ belongs to $W$. It contains the set of the pairs with $l<n$, and the limits along it are iterated limits. So the numbers $s_n-s_l$, taken along the square of $W$, converge to $0$ in $\tau_B$.

\subsection{Sequences whose ratios tend to infinity}
The full article remarks that its results do not depend on the choice $s_n=2^{n^2}$, without writing out the proofs \full{Remark~12.9}. Here are the points that have to be changed, and a set that separates $\tau_s$ from $\tau_B$ for all such sequences.

\noindent\textbf{The cluster bound for other sequences.} Let $s_n>0$ and $s_{n+1}/s_n\to\infty$, let $M_i\to\infty$ and put $P_i=\{M_ih:1\le h\le i\}$. Suppose that there is $q$ such that for every $C\ge1$ and all large $i$ the interval $[M_i/C,\,CiM_i]$ contains at most $q$ terms of the sequence. Then for every $I\in\mathcal I_s$ the numbers $\#(I\cap P_i)$ are bounded. Indeed, as in the proof of Theorem~\ref{thm:superlac} below, we may let $s_1\ge1$ and $s_{n+1}\ge4s_n$, and every point of $I$ is $z=t+\sum_{n\in E}c_ns_n$ with $|t|\le m$, $|E|\le k$ and coefficients $c_n$ from a finite set $F$ of numbers different from $0$, where $m$, $k$ and $F$ depend only on $I$; if $F$ is empty, the points of $I$ are bounded and $I\cap P_i=\emptyset$ for large $i$. Let $c_0$ and $c_1$ be the smallest and the largest modulus in $F$, take $C\ge\max\{1,4/c_0,4kc_1\}$, and let $i$ be large and $z\in I\cap P_i$. No $n\in E$ has $s_n>CiM_i$, since otherwise the largest index $N$ of $E$ is large and $|z|\ge c_0s_N/2-m>iM_i$, by the estimate used in that proof. The terms with $s_n<M_i/C$ add up to at most $kc_1M_i/C\le M_i/4$ in modulus. So $|z-w|<M_i/2$, where $w$ is the sum of the $c_ns_n$ with $n\in E$ and $s_n\in[M_i/C,CiM_i]$. There are at most $q$ such indices to choose from, so $w$ takes at most $(\#F+1)^q$ values; and different points of $P_i$ differ by at least $M_i$. Hence $\#(I\cap P_i)\le(\#F+1)^q$ for large $i$; the constant depends on $I$.

For $s_n=2^{n^2}$ and $M_i=2^{4i^2}$ one may take $q=1$, and the statement is \full{Theorem~8.11} with another constant. Some condition of this kind is needed: the growth of the quotients is not enough. Keep $M_i=2^{4i^2}$. For $t\ge2$ put $i=t^t$, and let $s_n$ run in increasing order through the numbers $M_it^{j}$, $0\le j\le t$, $t\ge2$. Inside the block with index $t$ the quotient of consecutive terms is $t$, and from this block to the next it is at least $M_{i'}/(iM_i)\ge2^{8i+4}/i$, where $i'=(t+1)^{t+1}>i$; so $s_{n+1}/s_n\to\infty$. Since $t^j\le t^t=i$, the set $S_s$, which belongs to $\mathcal I_s$, contains $t+1$ points of $P_i$ for $i=t^t$. A slower example of the same kind: for $i\ge2$ put $r_i=\lceil\log(i+1)\rceil\ge2$ and $q_i=\lfloor\log i/\log r_i\rfloor$, and let $s_n$ run in increasing order through the numbers $M_ir_i^j$, $0\le j\le q_i$, $i\ge2$, with $M_i=2^{4i^2}$. Inside a block the quotient of consecutive terms is $r_i\to\infty$, and from the block of $i$ to the next it is at least $M_{i+1}/(iM_i)\ge2^{8i+4}/i$, since $r_i^{q_i}\le i$. So $s_{n+1}/s_n\to\infty$. The numbers $M_ir_i^j$ are $M_ih$ with $h=r_i^j\le i$, so $S_s$ contains $q_i+1$ points of $P_i$, and $q_i\to\infty$.

\begin{theorem}\label{thm:superlac}
Let $s_n>0$ and $s_{n+1}/s_n\to\infty$.
\begin{enumerate}
\item[\textup{(a)}] $(\tau_B,\mathcal I_s)$ is admissible, and $\xi_s$ is a Hausdorff PVG that is coarser than the Euclidean convergence, different from it and not pretopological.
\item[\textup{(b)}] $\xi_s$ is not Fr\'echet--Urysohn, and its convergent sequences are those that converge in the Euclidean sense.
\item[\textup{(c)}] $\tau_s$ is strictly finer than $\tau_B$ and strictly coarser than $\tau_E$.
\item[\textup{(d)}] $\tau_s$ is not a group topology.
\end{enumerate}
\end{theorem}
\begin{proof}
Finitely many terms do not change $\mathcal I_s$, because $0\in S_s$ and a finite set is absorbed by the interval. So let $s_1\ge1$ and $s_{n+1}\ge4s_n$. The elements of $a_1S_s+\dots+a_kS_s$ are sums $\sum_{n\in P}c_ns_n$ with $|P|\le k$ and coefficients $c_n$ from a finite set of numbers different from $0$; let $c_0$ and $c_1$ be the smallest and the largest modulus in it. If the largest index $N$ of $P$ is large, the modulus of the sum is at least $c_0s_N/2$, as in \full{Lemma~7.1}. Since $s_N\ge4^{N-1}$, there are $O((\log r)^k)$ such sums in $[-r,r]$. Hence $\R\notin\mathcal I_s$, and the other axioms hold as in \full{Lemma~7.2}.

Let $T$ be the set of the numbers $\pm s_n\pm s_l$ with $l<n$, and let $A\in\mathcal I_s$. There is $c\in[1,2]$ such that $ct\in A$ for only finitely many $t\in T$. Indeed, as in \full{Lemma~7.3}, for $t$ with largest index $n$ the set of the $c$ with $ct\in A$ has measure $O((\log s_n)^k/s_n)$, there are at most $4n$ such $t$, and $\sum n(\log s_n)^k/s_n$ is finite.

Now \textup{(a)} follows as in \full{Theorem~7.4}; the numbers $s_n-s_l$, $l<n$, are pairwise different. Part \textup{(b)} is \full{Theorem~8.3 and Corollary~8.4}, which hold for every admissible pair with the Bohr topology and an ideal that contains $(-1,1)$.

\textup{(c)} Put $r_j=s_{j+1}/s_j$, let $\omega_j$ be the integer part of $r_j^{1/4}$, and let $C$ be the union of the blocks $\{h\omega_js_j:1\le h\le\omega_j\}$. Since $\omega_j\to\infty$, we have $0\in\operatorname{cl}_{\tau_B}(C)$ and $0\notin C$ \full{Proposition~8.8}. Let $z$ lie in block $j$ and in a piece, $z=t+\sigma$ with $|t|\le m$, and let $N$ be the largest index in $\sigma$. We have $\omega_js_j\le z\le\omega_j^2s_j$. For large $j$ this excludes $N\le j$, because then $z\le m+kc_1s_j<\omega_js_j$, and it excludes $N>j$, because then $z\ge c_0s_{j+1}/2-m>r_j^{1/2}s_j\ge\omega_j^2s_j$. So $C$ meets every member of $\mathcal I_s$ in a finite set. Hence $\R\setminus C$ belongs to $\tau_s$ and not to $\tau_B$. Finally $(S_s-S_s)\setminus(-1,1)$ belongs to $\mathcal I_s$ and has $0$ in its $\tau_B$-closure, so $(-1,1)$ does not belong to $\tau_s$.

\textup{(d)} Put $c_i=3^i$ and take $M_i\ge i+2$ with $s_{j+1}\ge8c_i^3s_j$ for $j\ge M_i$. With these $M_i$ the proofs of \full{Lemma~14.1 and Theorem~14.2} apply to $s$: they use inequalities between the terms that hold by this choice, and the independence of the limits $L_s(Z)$, which is \full{Theorem~10.5}.
\end{proof}

Moreover \emph{$\tau_s$ is neither a Baire space nor first countable at $0$}. Every nonempty $\tau_s$-open set is unbounded, because a neighbourhood of $0$ contains the differences $s_m-s_n$ in some Bohr neighbourhood of $0$; so the intervals $[-n,n]$ are closed with empty interior. For the second statement let $U_1,U_2,\dots$ be $\tau_s$-open neighbourhoods of $0$, keep $s_1\ge1$, and take $N_k$ with $s_{j+1}\ge k^3s_j$ for $j\ge N_k$. Since $U_k$ contains the points of a sum of $k$ copies of $S_s-S_s$ that lie in some Bohr neighbourhood of $0$, there is $x_k=\sum_{t\le k}(s_{m_t}-s_{n_t})\in U_k$ with $N_k<n_1<m_1<\dots<n_k<m_k$. A piece $[-m,m]+b_1S_s+\dots+b_rS_s$ contains only finitely many $x_k$. Indeed, for $k>r$ the difference between $x_k$ and a point of $b_1S_s+\dots+b_rS_s$ is a sum $\sum_je_js_j$ with at most $2k+r$ coefficients $e_j\ne0$, from a fixed bounded set away from $0$, and its largest index $T$ with $e_T\ne0$ exceeds $N_k$; then $|\sum_je_js_j|\ge s_{T-1}(\delta k^3-C(2k+r))$ with constants $\delta>0$ and $C$. So $\{x_k\}$ is $\tau_s$-closed, and $\R\setminus\{x_k\}$ is a neighbourhood of $0$ that contains no $U_k$.

\subsection{The bases of the sequences $p^{n^2}$}
For a real $p>1$ the sequence $p^{n^2}$, $n\ge1$, satisfies the assumption of Theorem~\ref{thm:superlac}. Write $\mathcal I_{(p)}$ and $\xi_{(p)}$ for its ideal and its PVG; so $\xi_{(2)}$ is the lacunary PVG.
\begin{theorem}\label{thm:bases}
For real $p,q>1$ the following are equivalent.
\begin{enumerate}
\item[\textup{(a)}] Every filter that converges to a point for $\xi_{(p)}$ converges to it for $\xi_{(q)}$.
\item[\textup{(b)}] $\mathcal I_{(p)}\subseteq\mathcal I_{(q)}$.
\item[\textup{(c)}] $p=q^{j^2}$ for a positive integer $j$.
\end{enumerate}
Hence the PVGs $\xi_{(p)}$, $p>1$, are pairwise different, and for instance $\xi_{(2)}$ and $\xi_{(3)}$ are not comparable.
\end{theorem}
\begin{proof}
If $p=q^{j^2}$, then $p^{n^2}=q^{(jn)^2}$; this gives \textup{(b)}, and \textup{(b)} gives \textup{(a)}. Assume that \textup{(c)} fails. Then $\theta=\sqrt{\log p/\log q}$ is not an integer. So there are $\eta>0$ and infinitely many $n$ with $\lVert n\theta\rVert\ge\eta$, because $\lVert\theta\rVert\le\lVert(n+1)\theta\rVert+\lVert n\theta\rVert$. Let $W$ be a free ultrafilter that contains the set of these $n$, and let $U$ be the image of the square of $W$ under $(l,n)\mapsto p^{n^2}-p^{l^2}$. Then $U$ converges to $0$ for $\xi_{(p)}$. Suppose that $U$ converges to $0$ for $\xi_{(q)}$. Then it has a member in a piece of $\mathcal I_{(q)}$, and so there are $l$ and infinitely many $n$ with $\lVert n\theta\rVert\ge\eta$ and
\[
p^{n^2}-p^{l^2}=t_n+\sum_{h\in P_n}c_{n,h}q^{h^2},
\]
where $|t_n|\le m$, the sets $P_n$ have at most $k$ elements and the coefficients come from a finite set. The left side tends to infinity. Let $\beta$ be the largest index in $P_n$; passing to a subsequence, its coefficient is a constant $c$. The other terms are $o(q^{\beta^2})$, so $p^{n^2}=cq^{\beta^2}(1+o(1))$. Hence $c>0$ and
\[
(n\theta-\beta)(n\theta+\beta)\to\frac{\log c}{\log q}.
\]
Since $n\theta+\beta\to\infty$, this gives $\lVert n\theta\rVert\to0$, a contradiction.
\end{proof}

For multiplicatively independent integers $p,q$ the sequences $p^{n^2}$ and $q^{n^2}$ are never jointly lacunary in the sense of \full{Theorem~10.7}. Indeed, $\theta=\sqrt{\log p/\log q}$ is irrational, so by Dirichlet's theorem $\lvert n\theta-m\rvert<1/n$ for infinitely many pairs $(n,m)$, and for these the numbers $n^2\log p-m^2\log q$ remain bounded. So the theorem on joins \full{Theorem~12.5} does not apply to $\xi_{(p)}$ and $\xi_{(q)}$, and we do not know their join.

Not comparable does not mean that the common refinement is Euclidean. \emph{For every $q>1$ there is a dense $G_\delta$ set of numbers $p>1$ for which some filter converges to $0$ for $\xi_{(p)}$ and for $\xi_{(q)}$ but not in the Euclidean sense.} Indeed, for every $N$ the set of the $p>1$ with $|p^{n^2}-q^{m^2}|<1$ for some $n,m\ge N$ is open, and it is dense: for an interval $(a,b)$ and large $n$ the numbers $p^{n^2}$, $a<p<b$, fill an interval which is long enough to contain some $q^{m^2}$ with $m\ge N$. Let $p$ lie in all these sets. Then there are $n_k$ and $m_k$, increasing, with $|p^{n_k^2}-q^{m_k^2}|<1$. So the set of the differences $p^{n_k^2}-p^{n_l^2}$, $l<k$, belongs to $\mathcal I_{(p)}$ and to $\mathcal I_{(q)}$, and these differences, which tend to infinity in size, converge to $0$ in $\tau_B$ along the square of a free ultrafilter. By Theorem~\ref{thm:bases} the two PVGs are comparable only for countably many $p$. We do not know whether the same happens for $p=2$ and $q=3$.

Whether the finest PVG that is coarser than two PVGs of this kind is given by the sum of their ideals can be tested in the compact group $K$. For ideals $\mathcal I,\mathcal J$ let $\mathcal I+\mathcal J$ consist of the subsets of the sets $A+B$ with $A\in\mathcal I$ and $B\in\mathcal J$.
\begin{theorem}\label{thm:sumideal}
Let $(\tau_B,\mathcal I)$ and $(\tau_B,\mathcal J)$ be admissible \full{Definition~6.1}, and let $\eta$ be the convergence in which a filter converges to $x$ if it converges to $x$ in $\tau_B$ and has a member in $\mathcal I+\mathcal J$. Then $\eta$ is the finest PVG that is coarser than the PVGs $\xi_1$ of $(\tau_B,\mathcal I)$ and $\xi_2$ of $(\tau_B,\mathcal J)$ if and only if the following holds: for all $A\in\mathcal I$ and $B\in\mathcal J$, every point of $\operatorname{cl}_Ke(A)\cap\operatorname{cl}_Ke(B)$ lies in $\operatorname{cl}_Ke(C)$ for some $C\in\mathcal I\cap\mathcal J$.
\end{theorem}
\begin{proof}
Say that an ultrafilter $U$ \emph{splits at $x$} if $U$ is finer than $x+F_1+F_2$, where the filter $F_i$ converges to $0$ for $\xi_i$. Let $\sigma$ be the convergence in which a filter converges to $x$ if every ultrafilter finer than it splits at $x$. An ultrafilter finer than $F+G$ is finer than $V+W$ for some ultrafilters $V$ finer than $F$ and $W$ finer than $G$, so addition is continuous for $\sigma$; the other axioms are clear. Thus $\sigma$ is a PVG, it is coarser than $\xi_1$ and $\xi_2$, and by the continuity of addition every PVG with this property is coarser than $\sigma$. So $\sigma$ is the finest one. Since $\mathcal I$ and $\mathcal J$ are contained in $\mathcal I+\mathcal J$, the PVG $\eta$ is coarser than both. Hence $\eta=\sigma$ if and only if every ultrafilter that converges to $0$ for $\eta$ splits at $0$.

\emph{The condition is sufficient.} Let $U$ converge to $0$ for $\eta$. It has a member inside some $A+B$. Take an ultrafilter $H$ on $A\times B$ that addition sends to $U$, and let $V,V'$ be its two projections. Let $z$ be the limit of $e$ along $V$ in $K$. Since $e\to0$ along $U$, along $V'$ it tends to $-z$. So $z\in\operatorname{cl}_Ke(A)\cap\operatorname{cl}_Ke(-B)$, and $-B\in\mathcal J$. By assumption there are $C\in\mathcal I\cap\mathcal J$ and an ultrafilter $W$ on $C$ along which $e\to z$. Let $F_1$ consist of the sets $M$ such that $\{w:a-w\in M\}\in W$ for all $a$ in a member of $V$, and let $F_2$ be defined in the same way with $b+w$ and $V'$. Then $F_1$ has the member $A-C\in\mathcal I$, and the limit of $e$ along $F_1$ is the iterated limit of $e(a)-e(w)$, which is $z-z=0$. So $F_1$ converges to $0$ for $\xi_1$. In the same way $F_2$ has the member $B+C\in\mathcal J$ and converges to $0$ for $\xi_2$. Let $M_1\in F_1$ and $M_2\in F_2$. For the pairs $(a,b)$ in some member of $H$ there is a $w$ with $a-w\in M_1$ and $b+w\in M_2$, because two members of $W$ meet; hence $a+b\in M_1+M_2$. So $M_1+M_2\in U$, and $U$ splits at $0$.

\emph{The condition is necessary.} Let $z\in\operatorname{cl}_Ke(A)\cap\operatorname{cl}_Ke(-B)$, which covers all cases because $-B\in\mathcal J$. Take ultrafilters $V$ on $A$ and $V'$ on $B$ along which $e$ tends to $z$ and to $-z$, and let $U$ be the image of $V\otimes V'$ under addition. The limit of $e$ along $U$ is $\lim_a\bigl(e(a)-z\bigr)=0$, and $A+B\in U$. So $U$ converges to $0$ for $\eta$, hence it splits at $0$, with filters $F_1,F_2$ having members $A'\in\mathcal I$ and $B'\in\mathcal J$. Since $M_1+M_2\in U$ for $M_i\in F_i$, there is an ultrafilter on the quadruples $(a,b,x,y)$ with $a+b=x+y$ whose image in $(a,b)$ is $V\otimes V'$ and whose images in $x$ and in $y$ are finer than $F_1$ and $F_2$. Along it $e(x)\to0$ and $e(a)\to z$, so $w=a-x$ has $e(w)\to z$. But $w=a-x=y-b$ lies in
\[
C=(A-A')\cap(B'-B)\in\mathcal I\cap\mathcal J .
\]
Hence $z\in\operatorname{cl}_Ke(C)$.
\end{proof}
If every member of $\mathcal I\cap\mathcal J$ is bounded, the sets $\operatorname{cl}_Ke(C)$ lie in $e(\R)$, and the condition says that $\operatorname{cl}_Ke(A)\cap\operatorname{cl}_Ke(B)$ is contained in $e(\R)$. The theorem on joins \full{Theorem~12.5} and Theorem~\ref{thm:diamond}\textup{(b)} give pairs for which the condition holds. So the first part of Question~\ref{q:geom} asks whether the condition holds for $\mathcal I_{(p)}$ and $\mathcal I_{(q)}$. In general the condition can fail.
\begin{proposition}\label{prop:nojoin}
There are admissible $(\tau_B,\mathcal I)$ and $(\tau_B,\mathcal J)$ such that $\mathcal I\cap\mathcal J$ consists of the finite sets and the PVG of $\mathcal I+\mathcal J$ over $\tau_B$ is not the finest PVG that is coarser than the PVGs of $(\tau_B,\mathcal I)$ and $(\tau_B,\mathcal J)$.
\end{proposition}
\begin{proof}
Choose $\alpha_n\in(6^n,6^n+1/n)$ and $\beta_n\in(\alpha_n,\alpha_n+1/n)$, $n\ge1$, so that all the numbers $\alpha_n,\beta_n$ together are algebraically independent over $\mathbb Q$; at each step only countably many numbers are excluded. Put $A=\{\alpha_n:n\ge1\}$ and $B=\{\beta_n:n\ge1\}$. Let $\mathcal I$ consist of the subsets of the sets $E+a_1A_0+\dots+a_kA_0$, where $E$ is finite, the $a_i$ are real and $A_0=A\cup\{0\}$, and let $\mathcal J$ be formed in the same way from $B$. These sets are countable, so both pairs are admissible. Their pieces contain no interval.

\emph{The common sets are finite.} Suppose that $\mathcal I\cap\mathcal J$ has an infinite member. Then there are pairwise different numbers
\[
x_h=f_h+\sum_{n\in P_h}c_{h,n}\alpha_n=g_h+\sum_{n\in Q_h}d_{h,n}\beta_n,\qquad h=1,2,\dots,
\]
with $f_h,g_h$ and the nonzero coefficients from finite sets and with $P_h,Q_h$ of bounded size. Passing to a subsequence we may assume that $f_h,g_h$, the sizes and the coefficients, listed by increasing index, are constant, that each index in this list is constant or tends to infinity, and that the indices which are not constant are different for different $h$. Writing only these, we get
\[
\sum_{i\le r}c_i\alpha_{m(h,i)}-\sum_{j\le s}d_j\beta_{l(h,j)}=\kappa
\]
with a constant $\kappa$, and $r\ge1$ because the $x_h$ are different. Take $r+s+1$ values of $h$. The square matrix with the rows
\[
\bigl(\alpha_{m(h,1)},\dots,\alpha_{m(h,r)},\beta_{l(h,1)},\dots,\beta_{l(h,s)},1\bigr)
\]
sends the nonzero vector $(c_1,\dots,c_r,-d_1,\dots,-d_s,-\kappa)$ to $0$. But its determinant is a polynomial with integer coefficients in pairwise different numbers among the $\alpha_n,\beta_n$, and it is not the zero polynomial, because the product of the diagonal entries occurs in it only once. So it is not $0$, a contradiction.

\emph{The condition fails.} Let $z$ be the limit of $e(\alpha_n)$ along a free ultrafilter. Since $\beta_n-\alpha_n\to0$, it is also the limit of $e(\beta_n)$; so $z\in\operatorname{cl}_Ke(A)\cap\operatorname{cl}_Ke(B)$. For a finite $C$ we have $\operatorname{cl}_Ke(C)=e(C)$. So it suffices that $z\notin e(\R)$. If $z=e(x)$, then $x$ lies in the $\tau_B$-closure of $\{\alpha_n:n\ge N\}$ for every $N$. This set is $\tau_B$-closed, because $\alpha_{n+1}\ge5\alpha_n$ \full{Proposition~8.7}. So $x=\alpha_n$ for some $n\ge N$, for every $N$, which is impossible. Now apply Theorem~\ref{thm:sumideal}.
\end{proof}
The two PVGs of this proof are not coarser than the Euclidean convergence. The condition can also fail for two PVGs of sequences, which are coarser than it.
\begin{theorem}\label{thm:graphs}
There are increasing sequences $a=(a_n)$ and $b=(b_n)$ of positive integers, with $a_{n+1}/a_n\to\infty$ and $b_n/a_n\to1$, such that $\mathcal I_a\cap\mathcal I_b$ consists of the bounded sets and the PVG of $\mathcal I_a+\mathcal I_b$ over $\tau_B$ is not the finest PVG that is coarser than $\xi_a$ and $\xi_b$.
\end{theorem}
So the coarsest PVG that is finer than $\xi_a$ and $\xi_b$ is the Euclidean convergence, but the finest PVG that is coarser than both is not given by the sum of the ideals. (A filter that converges to $0$ for both PVGs converges in $\tau_B$ and has members in $\mathcal I_a$ and in $\mathcal I_b$, hence a member in $\mathcal I_a\cap\mathcal I_b$, which is bounded; on a bounded set $\tau_B$ and the Euclidean topology agree, so the filter converges to $0$ in the Euclidean sense.)
\begin{proof}
For every $h\ge3$ take a finite graph $G_h$ that has no cycle of length at most $h$ and whose chromatic number is larger than $h$ \cite{Erdos}, the graphs having no common vertices. Arrange all vertices and edges in one list: the vertices of $G_3$, then its edges, then the vertices of $G_4$, then its edges, and so on, and give the $i$th object of the list the number $2^{i^2}$. Write $s_v$ for the number of a vertex $v$ and $a_e$ for that of an edge $e$. Let $e$ join $v$ and $w$ with $s_v<s_w$ and put $b_e=a_e+s_w-s_v$. Taking the edges in the order of the list we get the sequences $a$ and $b$. If $a_e=2^{i^2}$ then $0<s_w-s_v<2^{(i-1)^2}$, so $b_e/a_e\to1$; and $a_{n+1}\ge8a_n$ with $a_{n+1}/a_n\to\infty$. So Theorem~\ref{thm:superlac} applies to $a$ and to $b$.

\emph{The common sets are bounded.} Let $x$ lie in a piece of $\mathcal I_a$ and in a piece of $\mathcal I_b$. Then
\[
x=t+\sum_ec_ea_e=t'+\sum_ef_eb_e,
\]
where $\lvert t\rvert,\lvert t'\rvert\le m$, at most $k$ numbers $c_e$ and at most $k$ numbers $f_e$ are not $0$, the coefficients come from a finite set, and $m,k$ and this set depend only on the two pieces. Hence
\[
\sum_e(c_e-f_e)a_e-\sum_ef_e(s_w-s_v)=t'-t .
\]
The left side is a combination of at most $4k$ different numbers $2^{i^2}$ with coefficients from a finite set, and the right side is bounded. A large largest term dominates the others, so there is $T$ such that the coefficient of $2^{i^2}$ is $0$ for all $i>T$, for all such $x$. Now let $h>k$ be so large that all vertices and edges of $G_h$ come after the place $T$. Then $c_e=f_e$ for the edges $e$ of $G_h$, and at every vertex $v$ of $G_h$ the sum of the $\pm f_e$ over the edges $e$ at $v$ is $0$, the sign saying which end of $e$ is $v$. The edges of $G_h$ with $f_e\ne0$ are at most $k<h$, so they contain no cycle. If there were such edges, some vertex would lie on only one of them, and the sum there would be $\pm f_e\ne0$. So $c_e=f_e=0$ on $G_h$. Thus only the edges of finitely many of the graphs occur, and $x$ is bounded.

\emph{The condition fails.} Let $\lambda_1,\dots,\lambda_r$ be real and $\varepsilon>0$. Cut $\T^r$ into $N$ boxes of diameter less than $\varepsilon$ and colour each vertex $v$ with the box that contains $(\lambda_1s_v,\dots,\lambda_rs_v)$. If $h\ge N$, some edge $e$ of $G_h$ has both ends of one colour, so that $\lVert\lambda_j(b_e-a_e)\rVert<\varepsilon$ for all $j$. Hence there is a free ultrafilter on the edges along which $e(b_e-a_e)\to0$. Let $z$ be the limit of $e(a_e)$ along it; then also $e(b_e)\to z$. So $z$ lies in $\operatorname{cl}_Ke(\{a_n\})\cap\operatorname{cl}_Ke(\{b_n\})$. As in the proof of Proposition~\ref{prop:nojoin}, $z\notin e(\R)$, because $a_{n+1}\ge5a_n$. Since every $C\in\mathcal I_a\cap\mathcal I_b$ is bounded, $\operatorname{cl}_Ke(C)\subseteq e(\R)$, and Theorem~\ref{thm:sumideal} applies.
\end{proof}
We do not know whether the finest PVG that is coarser than $\xi_{(p)}$ and $\xi_{(q)}$ is given by $\mathcal I_{(p)}+\mathcal I_{(q)}$.

\subsection{Geometric sequences}
Let $q>1$, let $G_q=\{0\}\cup\{\pm q^n:n\ge0\}$, and let $\mathcal G_q$ consist of the subsets of the pieces $[-m,m]+a_1G_q+\dots+a_kG_q$.
\begin{theorem}\label{thm:geom}
\begin{enumerate}
\item[\textup{(a)}] For $\Sigma=a_1G_q+\dots+a_kG_q$ the number of elements of $\Sigma$ in $[-r,r]$ is $O((\log r)^k)$.
\item[\textup{(b)}] $(\tau_B,\mathcal G_q)$ is admissible. The PVG $\varrho_q$ that it defines is Hausdorff, coarser than the Euclidean convergence, different from it, not pretopological and not Fr\'echet--Urysohn, and its convergent sequences are those that converge in the Euclidean sense.
\item[\textup{(c)}] $\mathcal G_q=\mathcal G_{q^r}$ for every positive integer $r$.
\end{enumerate}
\end{theorem}
\begin{proof}
\textup{(a)} For real numbers $b_1,\dots,b_j\ne0$ let $C(b)$ be the set of the sums $\sum b_iq^{x_i}$ with integers $x_i\ge0$ whose minimum is $0$. We show by induction on $j$ that $C(b)$ has $O((1+\log^+R)^{j-1})$ elements in $[-R,R]$. This is clear for $j=1$. Let $j\ge2$, let $\mu\in(0,1]$ be smaller than all nonzero moduli of elements of $C(b')$ for the proper subfamilies $b'$, which exists by induction, and put $\Lambda=\log_q((R+\sum|b_i|)/\mu)+1$. Order the exponents. If no two neighbours differ by more than $\Lambda$, there are $O((\Lambda+1)^{j-1})$ possibilities. Otherwise there is a gap $g>\Lambda$; let $x$ be the exponent below it. The terms above the gap add up to $q^{x+g}c$ with $c\in C(b')$, and those below have modulus at most $q^x\sum|b_i|$. If $c\ne0$, the whole sum has modulus at least $q^x(q^g\mu-\sum|b_i|)>R$. So $c=0$, and the sum is the sum of the terms below the gap, an element of $C(b'')$ for a smaller family $b''$.

A nonzero element of $\Sigma$ has the form $q^wc$ with an integer $w\ge0$ and $c\in C(b)$, where $b$ consists of some of the numbers $\pm a_i$. If it lies in $[-r,r]$, then $|c|\le r$ and $w=O(\log r)$.

\textup{(b)} By \textup{(a)} we have $\R\notin\mathcal G_q$, and the other axioms hold as in \full{Lemma~7.2}. Let $T$ consist of the numbers $\pm q^n\pm q^l$ with $0\le l<n$; those with largest exponent $n$ have modulus at least $(1-1/q)q^n$. For $A\in\mathcal G_q$ the set of the $c\in[1,2]$ with $ct\in A$, for such a $t$, has measure $O(n^kq^{-n})$, and there are at most $4n$ such $t$. So there is $c$ with $ct\in A$ for only finitely many $t\in T$. The rest is as in the proof of Theorem~\ref{thm:superlac}\textup{(a), (b)}; the numbers $q^n-q^l$ take infinitely many values.

\textup{(c)} We have $G_{q^r}\subseteq G_q$ and $G_q\subseteq G_{q^r}+qG_{q^r}+\dots+q^{r-1}G_{q^r}$.
\end{proof}

Since $S\subseteq G_2$, every filter that converges for the lacunary PVG converges to the same point for $\varrho_2$. A sequence $y$ with $y_n-cq^n$ bounded, where $c\ne0$, has the ideal $\mathcal G_q$. So, for example, the Fibonacci numbers define $\varrho_q$ for the golden ratio $q$, and so does every real sequence that satisfies an integer linear recurrence with a simple dominant real root $q>1$ having a nonzero coefficient $c$ in the solution (positive $c$ if the sequence is to be positive), provided that all other roots have modulus at most $1$ and the roots of modulus $1$ are simple. Indeed the terms of the roots of modulus below $1$ are bounded even with multiplicity, and so are those of the simple roots of modulus $1$. A repeated dominant root must be excluded: $y_n=n2^n$ satisfies $y_{n+2}=4y_{n+1}-4y_n$, but $y_n-c2^n=(n-c)2^n$ is unbounded for every $c$. Even the ideal is different: the set $\{n2^n:n\ge1\}$ does not belong to $\mathcal G_2$. Indeed, let $J=[-m,m]+\Sigma$ be a piece of $\mathcal G_2$. By the second paragraph of the proof of Theorem~\ref{thm:geombases} below, applied with $q=2$, the limits modulo $1$ of $\log_2\lvert\sigma\rvert$, for $\sigma\in\Sigma$ with $\lvert\sigma\rvert\to\infty$, lie in a countable set, and hence so do those of $\log_2\lvert x\rvert$ for $x\in J$ with $\lvert x\rvert\to\infty$. But for $n=\lfloor2^{j+s}\rfloor$, with $s\in[0,1)$ and $j\to\infty$, we have $\log_2(n2^n)=n+\log_2n$, and $\log_2n\to s$ modulo $1$. So every $s$ is such a limit, and $J$ does not contain all the numbers $n2^n$.

\begin{theorem}\label{thm:geombases}
For $p,q>1$ the following are equivalent.
\begin{enumerate}
\item[\textup{(a)}] Every filter that converges to a point for $\varrho_p$ converges to it for $\varrho_q$.
\item[\textup{(b)}] $\mathcal G_p\subseteq\mathcal G_q$.
\item[\textup{(c)}] $\log p/\log q$ is rational.
\end{enumerate}
So $\varrho_p=\varrho_q$ if $\log p/\log q$ is rational, and otherwise neither of the two is finer than the other.
\end{theorem}
\begin{proof}
If $\log p/\log q=u/v$ with positive integers $u,v$, put $r=q^{1/v}$. Then $q=r^v$ and $p=r^u$, so $\mathcal G_p=\mathcal G_r=\mathcal G_q$ by Theorem~\ref{thm:geom}\textup{(c)}. This gives \textup{(b)}, and \textup{(b)} gives \textup{(a)}.

Let $\theta=\log p/\log q$ be irrational, and let $J=[-m,m]+\Sigma$ with $\Sigma=a_1G_q+\dots+a_kG_q$. Let $M$ be the set of the residues modulo $1$ of the numbers $\log_q|c|$, where $c\ne0$ is a sum of terms $\pm a_iq^{-g_i}$, each $a_i$ used at most once, with integers $g_i\ge0$. The set $M$ is countable. If $\sigma_\nu\in\Sigma$, $|\sigma_\nu|\to\infty$ and $\log_q|\sigma_\nu|\to z$ modulo $1$, then $z\in M$. Indeed, pass to a subsequence on which the same $a_i$ and signs are used and every difference of two exponents is constant or tends to $\pm\infty$. Take the terms whose exponents are within bounded distance of the largest one; their sum is $q^{x_\nu}c$ with a fixed $c$. If $c=0$, delete them and repeat. Otherwise $\sigma_\nu=q^{x_\nu}(c+o(1))$ with integers $x_\nu$, so $z$ is the residue of $\log_q|c|$.

Now take $z\notin M$, a free ultrafilter $W$ on $\N$ with $n\theta\to z$ modulo $1$ along $W$, and the image $U$ of the square of $W$ under $(l,n)\mapsto p^n-p^l$. It converges to $0$ in $\tau_B$ and contains $D=\{p^n-p^l:l<n\}$. It does not contain $J$: otherwise there would be $l$ and a set of $n$ in $W$ with $p^n-p^l=t_n+\sigma_n$, $|t_n|\le m$, $\sigma_n\in\Sigma$, and then $\log_q\sigma_n-n\theta\to0$ along $W$, so that $z\in M$. Hence $0$ lies in the $\tau_B$-closure of $D\setminus J$. Here $J$ was any piece of $\mathcal G_q$, and $\mathcal G_q$ is closed under finite unions. So there is an ultrafilter that converges to $0$ in $\tau_B$, contains $D\in\mathcal G_p$ and has no member in $\mathcal G_q$.
\end{proof}

Two geometric PVGs that are not comparable still have much in common.
\emph{For all $q_1,q_2,\dots>1$ there is a filter that converges to $0$ for every $\varrho_{q_i}$ and does not converge to $0$ in the Euclidean sense.} Hence the coarsest PVG that is finer than two geometric PVGs is never the Euclidean convergence, in contrast with Theorem~\ref{thm:diamond}\textup{(a)}.

Indeed, put $p=q_1$. We choose integers $n_1<n_2<\cdots$, with $n_1$ large, and integers $m_{ik}$ for $k\ge i$ such that for each $i$ the intervals of the $b$ with $|p^{n_k}-bq_i^{m_{ik}}|\le1$ are nested. After step $k$ take a large $h$ for which the numbers $h\log p/\log q_i$, $i\le k$, are very close to integers (Dirichlet's theorem), put $n_{k+1}=n_k+h$ and add these integers to the $m_{ik}$. Then the centres $p^{n_{k+1}}q_i^{-m_{i,k+1}}$ move very little, while the intervals become much shorter. For $i=k+1$ choose $m_{i,k+1}$ so that the centre lies in $[1,q_i)$. A common point $b_i>0$ of the intervals satisfies $|p^{n_k}-b_iq_i^{m_{ik}}|\le1$ for all $k\ge i$. Therefore the set $A=\{p^{n_k}-p^{n_l}:l<k\}$ belongs to every $\mathcal G_{q_i}$. Along the square of a free ultrafilter these differences tend to $0$ in $\tau_B$, and their size tends to infinity. So the $\tau_B$-neighbourhoods of $0$ and $A$ generate such a filter.

The independence theorem for the limits of lacunary sequences \full{Theorem~10.5} fails for $q^n$. For an integer $d$ let $Z+d$ be the image of the free ultrafilter $Z$ under $n\mapsto n+d$, and write $L_q(Z)$ for the limit of $e(q^n)$ along $Z$. Then $L_q(Z+d)=D_{q^d}L_q(Z)$. These are the only relations.
\begin{theorem}\label{thm:ims}
Let $q>1$, let $Z_1,\dots,Z_N$ be free ultrafilters on $\N$ with $Z_i\ne Z_j+d$ for all $i\ne j$ and all integers $d$, and let $\gamma_1,\dots,\gamma_N$ be real numbers, not all $0$. For every $\eta>0$ there is $t\in(0,\eta)$ with
\[
\Bigl\lVert\sum_{i=1}^NL_q(Z_i)(\gamma_it)\Bigr\rVert\ge\frac18 .
\]
In particular $\sum_iD_{\gamma_i}L_q(Z_i)$ does not belong to $e(\R)$.
\end{theorem}
\begin{proof}
We may assume that all $\gamma_i\ne0$. Put $\varepsilon=1/(16N)$, $\theta_1=1/2$ and $\theta_i=0$ for $i\ge2$, and take an integer $r$ with $q^r\ge(1+2\varepsilon)\max_{i,j}|\gamma_i/\gamma_j|/(2\varepsilon)$. There are sets $A_i\in Z_i$ such that two different elements of $A_1\cup\dots\cup A_N$ differ by more than $r$. Indeed, take first each $A_i$ inside one residue class modulo $r+1$. For $i\ne j$ and $|d|\le r$ the ultrafilters $Z_i+d$ and $Z_j$ are different, so there is a member of $Z_i$ and a member of $Z_j$ such that no element of the second is an element of the first plus $d$; intersect these finitely many members. We may also assume that all elements $k$ of the sets satisfy $q^k\min_i|\gamma_i|>(1+2\varepsilon)/\eta$.

Let $k_1<k_2<\cdots$ be the elements of the union, and $k_\nu\in A_{i(\nu)}$. The condition $\lVert\gamma_{i(\nu)}tq^{k_\nu}-\theta_{i(\nu)}\rVert\le\varepsilon$ describes a periodic system of intervals of length $2\varepsilon P_\nu$ with period $P_\nu=1/(|\gamma_{i(\nu)}|q^{k_\nu})$. The interval $(0,\eta)$ contains a whole interval of the first system, since $P_1(1+2\varepsilon)<\eta$. And $P_{\nu+1}(1+2\varepsilon)\le2\varepsilon P_\nu$ by the choice of $r$, so every interval of the system number $\nu$ contains a whole interval of the system number $\nu+1$. Take $t$ in the intersection of such a nested sequence. Then $\lVert\gamma_itq^k-\theta_i\rVert\le\varepsilon$ for all $k\in A_i$. In particular $t\ne0$, and $L_q(Z_i)(\gamma_it)$ is within $\varepsilon$ of $\theta_i$. So the sum is within $N\varepsilon=1/16$ of $1/2$.
\end{proof}

By the relation before the theorem, in a sum $\sum_jD_{\gamma_j}L_q(Z_j)$ the terms whose ultrafilters are shifts of one another can be collected into one. By Theorem~\ref{thm:ims} such a sum lies in $e(\R)$ only if all the collected coefficients vanish.

As a first use we find closed sets. Here $\mathbb Q(q)$ is the field generated by $q$.
\begin{proposition}\label{prop:geomclosed}
Let $c\notin\mathbb Q(q)$, $i\ge2$ and $M\ge1$. The set $E$ of the numbers $q^{n-k}-q^{m-l}+c(q^n-q^m)$ with $M\le n<m$, $1\le k,l\le i$ and $k\ne l$ is $\tau_B$-closed.
\end{proposition}
\begin{proof}
Let an ultrafilter on the set of the indices $(n,m,k,l)$ be given along which these numbers converge in $K$ to a point of $e(\R)$; we have to show that it is principal. We may take $k,l$ constant. Suppose it is not principal, and let $Z_1$, $Z_2$ be its images under $n$ and $m$; then $Z_2$ is free. If $Z_1$ is principal, the limit differs from a point of $e(\R)$ by $-D_{c+q^{-l}}L_q(Z_2)$, which is not in $e(\R)$ by Theorem~\ref{thm:ims}, since $c+q^{-l}\ne0$. If $Z_1$ is free, the limit is $D_{c+q^{-k}}L_q(Z_1)-D_{c+q^{-l}}L_q(Z_2)$. By Theorem~\ref{thm:ims} it is not in $e(\R)$ if $Z_2\ne Z_1+d$ for all $d$. If $Z_2=Z_1+d$, it equals $D_\gamma L_q(Z_1)$ with $\gamma=c+q^{-k}-q^d(c+q^{-l})$, and $\gamma\ne0$: for $d=0$ because $k\ne l$, and for $d\ne0$ because $c\notin\mathbb Q(q)$.
\end{proof}

For the non-group theorem we need elements that no piece can imitate for all $i$. We build them from many powers of $q$ that are far apart.
\begin{theorem}\label{thm:geomgroup}
For every $q>1$ the topological modification of $\varrho_q$ is not a group topology. Consequently it is strictly finer than $\tau_B$. It is also strictly coarser than $\tau_E$.
\end{theorem}
\begin{proof}
\emph{Sums of separated powers.} Let $B$ be a finite set of real numbers different from $0$ and let $J=[-m_0,m_0]+a_1G_q+\dots+a_rG_q$. Call $z=\sum_{j\le N}b_jq^{p_j}$, with $b_j\in B$ and integers $p_1>p_2>\dots>p_N\ge0$, a sum of length $N$ and gap $g$ if $p_j-p_{j+1}\ge g$ for all $j$. We claim that $J$ contains no such $z$ if $N$ and $g$ are large. Otherwise there are $z_\nu=t_\nu+\sigma_\nu$ whose lengths and gaps tend to infinity, with $|t_\nu|\le m_0$ and each $\sigma_\nu$ a sum of at most $r$ terms $\pm a_hq^{w}$, and we derive a contradiction by induction on $r$. For every such sum $z=q^{p_1}(b_1+\epsilon)$ with $|\epsilon|\le\max_{b\in B}|b|/(q^g-1)$, whatever its length is. So $z_\nu=q^{p_1}(b_1+o(1))$, where $p_1$ and $b_1$ depend on $\nu$, and $p_1\to\infty$. For $r=0$ this contradicts $|z_\nu|\le m_0$. Let $r\ge1$ and pass to a subsequence on which $b_1$, the dilates and the signs are constant and each difference of two exponents in $\sigma_\nu$ is constant or tends to $\pm\infty$. Take the terms whose exponents stay near the largest one; their sum is $q^{x_\nu}d$ with a fixed $d$. If $d=0$, delete them and use induction. Otherwise $\sigma_\nu=q^{x_\nu}(d+o(1))$, so that $q^{x_\nu-p_1}\to b_1/d$. This limit is positive, since $b_1\ne0$. Hence the integer $x_\nu-p_1$ is eventually constant, and then $q^{x_\nu}d=b_1q^{p_1}$ exactly. Removing this from both sides leaves a sum of length one less and at most $r-1$ terms in $\sigma_\nu$, and induction applies.

\emph{The sets.} Fix $c>0$ outside $\mathbb Q(q)$ and take an integer $g_0\ge1$ with $q^{g_0}>1+\max(1,c)/c$. For $i\ge2$ put $g=i+g_0$ and
\[
c_i=c\,\bigl(q^{g}+q^{2g}+\dots+q^{ig}\bigr),
\]
and let $E_i$ be the set of the numbers $q^{n-k}-q^{m-l}+c_i(q^n-q^m)$ with $n\ge i$, $m\ge n+(i+2)g$, $1\le k,l\le i$ and $k\ne l$. Written out, such a number is a sum of $2i+2$ powers of $q$ with coefficients $\pm1$, $\pm c$ and gap $g$; the exponents are, in decreasing order,
\[
m+ig,\ \dots,\ m+g,\ m-l,\ n+ig,\ \dots,\ n+g,\ n-k .
\]
So $0\notin E_i$, because the leading term dominates, and by the claim every piece meets only finitely many of the sets $E_i$. Moreover $E_i$ is $\tau_B$-closed: since $c_i\notin\mathbb Q(q)$, the proof of Proposition~\ref{prop:geomclosed} shows that an ultrafilter on the indices along which these numbers converge to a point of $e(\R)$ is principal.

\emph{Conclusion.} Let $C=\bigcup_{i\ge2}E_i$ and $U=\R\setminus C$. Then $0\in U$, and for $J\in\mathcal G_q$ the set $J\cap C$ lies in finitely many $E_i$; so $U$ is open in the modification. Suppose that this is a group topology, and take an open $V$ with $0\in V$ and $V+V\subseteq U$. For every $J\in\mathcal G_q$ there is an open set $Y_J\subseteq K$ with $0\in Y_J$ such that every $x\in J$ with $e(x)\in Y_J$ lies in $V$. Take a free ultrafilter $W$ and put $L=L_q(W)$. In the compact group $K$ two of the points $D_{q^{-k}}L$, $k\ge1$, differ by an element of $Y_J$ for $J=G_q-G_q$; so there are $k\ne l$ with $D_{q^{-k}}L-D_{q^{-l}}L\in Y_J$. Take $i\ge\max(k,l,2)$ and $J'=c_iG_q-c_iG_q$. Along the square of $W$, with pairs $(n,m)$, the points $e(q^{n-k}-q^{m-l})$ tend to $D_{q^{-k}}L-D_{q^{-l}}L$ and the points $e\bigl(c_i(q^n-q^m)\bigr)$ tend to $0$. So there are such $n$ and $m$, with $m\ge n+(i+2)g$, for which $u=q^{n-k}-q^{m-l}$ and $w=c_i(q^n-q^m)$ lie in $V$. Then $u+w\in E_i\subseteq C$, although $u+w\in V+V\subseteq U$.

Finally $(G_q-G_q)\setminus(-1,1)$ has $0$ in its $\tau_B$-closure, so $(-1,1)$ is not open in the modification.
\end{proof}
The point of this choice of $c_i$ is that a piece has only a fixed number of dilates, while the elements of $E_i$ consist of more and more separated powers.

The claim on separated powers gives more about this topology.
\begin{itemize}
\item \emph{Every nonempty open set is unbounded.} If $U$ is open and $x\in U$, then $U-x$ contains the points of $G_q-G_q$ in some Bohr neighbourhood of $0$, among them arbitrarily large numbers $q^m-q^n$.
\item \emph{The space is not a Baire space, hence not locally compact.} The intervals $[-n,n]$ are closed and have empty interior.
\item \emph{It is not first countable at $0$.} Let $U_1,U_2,\dots$ be open neighbourhoods of $0$ and put $c'_k=q^k+q^{2k}+\dots+q^{k^2}$. Along the square of a free ultrafilter the numbers $c'_k(q^m-q^n)$, with pairs $(n,m)$, tend to $0$ in $\tau_B$. So there is $x_k=c'_k(q^m-q^n)\in U_k$ with $m\ge n+k^2+k$ and $x_k>k$. Such a number is a sum of $2k$ powers of $q$ with coefficients $\pm1$ and gap $k$. Hence every piece contains only finitely many of the $x_k$, the set of the $x_k$ is closed, and its complement is a neighbourhood of $0$ that contains none of the sets $U_k$.
\end{itemize}

The sets used in Theorem~\ref{thm:superlac}\textup{(c)} cannot work for $q^n$, whatever the blocks are.
\begin{proposition}\label{prop:geomblocks}
Let $q>1$, $M_i>0$, let the integers $H_i$ tend to infinity, and let $m>0$. There is a real $a$ such that $[-m,m]+aG_q$ meets infinitely many of the blocks $\{M_ih:1\le h\le H_i\}$.
\end{proposition}
\begin{proof}
If $M_i\le m$ for infinitely many $i$, take $a=0$. So let $M_i>m$ for large $i$; then $M_iH_i/q\to\infty$. The numbers $M_ih$ with $H_i/q<h\le H_i$ run through an interval of ratio about $q$ with relative steps that tend to $0$. So every subinterval of $[1,q]$ of positive length contains in its interior, for all large $i$, a number $x$ with $M_ih=q^\nu x$ for such an $h$ and an integer $\nu\ge0$. Starting from $[1,q]$, we can therefore choose nested closed intervals $I_1\supseteq I_2\supseteq\cdots$ of positive length and different blocks $i_1<i_2<\cdots$ such that every $a\in I_j$ satisfies $|aq^{\nu_j}-M_{i_j}h_j|\le m$. A point $a$ of all these intervals has the property.
\end{proof}

\subsection{Asymptotically equal sequences}
Sequences whose quotient tends to $1$ can define quite different PVGs. For $\theta\ge0$ put
\[
t^\theta_n=2^{n^2}+\theta\,2^{n^2-n},\qquad n\ge1 .
\]
So $t^\theta_n/2^{n^2}\to1$, and $\theta=0$ gives the lacunary sequence. Let $\mathcal I_\theta$ and $\xi_\theta$ be the ideal and the PVG of $t^\theta$ (Theorem~\ref{thm:superlac}). Let $w$ be the increasing enumeration of the numbers $2^{n^2}$ and $2^{n^2-n}$; its ratios also tend to infinity, so it defines a PVG $\xi_w$.
\begin{theorem}\label{thm:diamond}
Let $\theta,\theta'\ge0$ be different.
\begin{enumerate}
\item[\textup{(a)}] The coarsest PVG that is finer than $\xi_\theta$ and $\xi_{\theta'}$ is the Euclidean convergence. In particular the PVGs $\xi_\theta$, $\theta\ge0$, are pairwise not comparable.
\item[\textup{(b)}] The finest PVG that is coarser than $\xi_\theta$ and $\xi_{\theta'}$ is $\xi_w$. So it is the same for all pairs.
\end{enumerate}
\end{theorem}
\begin{proof}
Put $s_n=2^{n^2}$ and $u_n=2^{n^2-n}$, so that $t^\theta_n=s_n+\theta u_n$. The terms of $s$ and $u$ together have quotients that tend to infinity: $s_n/u_n=u_{n+1}/s_n=2^n$.

\textup{(a)} A filter converges for both if it converges in $\tau_B$ and has a member in $\mathcal I_\theta$ and one in $\mathcal I_{\theta'}$, hence one in $\mathcal I_\theta\cap\mathcal I_{\theta'}$. So it suffices that every $A\in\mathcal I_\theta\cap\mathcal I_{\theta'}$ is bounded. Suppose not. There are unboundedly many $x\in A$ with $x=e+\sigma=e'+\sigma'$, where $e,e'$ are bounded and $\sigma$, $\sigma'$ are sums of boundedly many terms of $t^\theta$ and of $t^{\theta'}$, with coefficients from finite sets. Let $n$ and $n'$ be the largest indices, and $c$, $c'$ their coefficients, constant on a subsequence. Then $\sigma=cs_n(1+o(1))$ and $\sigma'=c's_{n'}(1+o(1))$, so for large $x$ we have $n=n'$, and then $c=c'$. Hence
\[
\sigma-\sigma'=c(\theta-\theta')u_n+O(s_{n-1}).
\]
This is unbounded, because $s_{n-1}/u_n\to0$, while $\sigma-\sigma'=e'-e$ is bounded. So $A$ is bounded. The PVG of the bounded sets and $\tau_B$ is the Euclidean convergence. If $\xi_\theta$ were finer than $\xi_{\theta'}$, the PVG of \textup{(a)} would be $\xi_\theta$, which is not the Euclidean convergence.

\textup{(b)} We have $t^\theta_n=s_n+\theta u_n$, and conversely
\[
u_n=\frac{t^\theta_n-t^{\theta'}_n}{\theta-\theta'},\qquad s_n=\frac{\theta t^{\theta'}_n-\theta't^\theta_n}{\theta-\theta'} .
\]
Hence $\mathcal I_w=\mathcal I_\theta+\mathcal I_{\theta'}$, and $\xi_w$ is coarser than both. Let $G$ be the finest PVG that is coarser than both, and let the ultrafilter $U$ converge to $0$ for $\xi_w$; it suffices to show that it converges to $0$ for $G$. As in the proof of \full{Theorem~12.5}, $U$ has a member in $[-m,m]+\Sigma+\Sigma'$, where $\Sigma$ and $\Sigma'$ are finite sums of dilates of $S_{t^\theta}$ and of $S_{t^{\theta'}}$, and there are ultrafilters $H_0$ on $[-m,m]$, $H$ on $\Sigma$ and $H'$ on $\Sigma'$ such that $U$ is finer than $H_0+H+H'$. Let $H_0\to y_0$. Writing the elements of $\Sigma$ with boundedly many terms and finitely many coefficients, we find free ultrafilters $W_1,\dots,W_r$ on $\N$, pairwise different, real numbers $\gamma_l$, $\gamma'_l$ and real $x,x'$ with
\[
L(H)=e(x)+\sum_lD_{\gamma_l}L_{t^\theta}(W_l),\qquad L(H')=e(x')+\sum_lD_{\gamma'_l}L_{t^{\theta'}}(W_l),
\]
where $L$ is the limit in $K$. Since $L_{t^\theta}(W)=L_s(W)+D_\theta L_u(W)$ and $L(H)+L(H')=-e(y_0)$, the element
\[
\sum_l\Bigl(D_{\gamma_l+\gamma'_l}L_s(W_l)+D_{\theta\gamma_l+\theta'\gamma'_l}L_u(W_l)\Bigr)
\]
belongs to $e(\R)$. The sequences $s$ and $u$ are jointly lacunary, so all these coefficients vanish \full{Theorem~10.7}: $\gamma_l+\gamma'_l=0$ and $\theta\gamma_l+\theta'\gamma'_l=0$. Since $\theta\ne\theta'$, this gives $\gamma_l=\gamma'_l=0$. Hence $L(H)=e(x)$ and $L(H')=e(x')$, so that $H\to x$ for $\xi_\theta$ and $H'\to x'$ for $\xi_{\theta'}$. Therefore $H_0+H+H'$, and with it $U$, converges to $y_0+x+x'$ for $G$, and $y_0+x+x'=0$ because $e(y_0+x+x')=L(U)=0$.
\end{proof}
So continuum many pairwise not comparable PVGs lie between the Euclidean convergence and $\xi_w$, and any two of them have these two as their coarsest common refinement and their finest common coarsening.

\subsection{Limits of partial sums}
The partial sums of a lacunary sequence are a test case for the compactness questions: the full article calls them harmless, because the two sequences of limits are connected by differences \full{Remark~10.13}. All relations between them can be listed.

Let $|y_{i+1}|/|y_i|\to\infty$ and $z_k=y_1+\dots+y_{k-1}$. Write $L_y(Z)$ and $L_z(Z)$ for the limits in $K$ of $e(y_k)$ and $e(z_k)$ along a free ultrafilter $Z$ on $\N$, and let $M$ be the set of all finite sums $\sum D_cL_y(Z)$.
\begin{proposition}\label{prop:partialsums}
Let $Z_1,\dots,Z_n$ be free ultrafilters and $\gamma_1,\dots,\gamma_n$ real. Then $\sum_jD_{\gamma_j}L_z(Z_j)$ belongs to $M+e(\R)$ if and only if, for every $l$, the numbers $\gamma_j$ for which $Z_j$ is a shift of $Z_l$ add up to $0$. In particular, for ultrafilters that are not shifts of one another this holds only if all $\gamma_j=0$.
\end{proposition}
\begin{proof}
Since $z_{k+1}=z_k+y_k$, we have $L_z(Z+1)=L_z(Z)+L_y(Z)$. So $L_z(Z+d)-L_z(Z)$ lies in $M$ for every integer $d$, which gives one direction. For the other let the sum be equal to $\sum_mD_{\delta_m}L_y(V_m)+e(x)$. Then
\[
\sum_jD_{\gamma_j}L_z(Z_j)-\sum_mD_{\delta_m}\bigl(L_z(V_m+1)-L_z(V_m)\bigr)=e(x).
\]
The quotients $z_{k+1}/z_k$ tend to infinity in modulus. So by the independence theorem \full{Theorem~10.5}, applied to $z$, the total coefficient of every ultrafilter on the left is $0$. Add these coefficients over the shifts of $Z_l$: the two terms with $V_m$ and $V_m+1$ cancel, and what remains is the sum of the $\gamma_j$ in question.
\end{proof}
So modulo $M+e(\R)$ the limits of the partial sums are linearly independent, one for each class of ultrafilters up to shifts, whatever the real coefficients are.

\section{More on the measure topology}\label{sec:measure}
The full article constructs from a measure on a Cantor set a group topology below the Euclidean one whose only continuous character is the trivial one \full{Theorem~11.6}. The construction can be sharpened, and there is a simple obstruction behind it.

For a finite positive Borel measure $\nu$ on $\R$ put
\[
\rho_\nu(t)=\int\min\bigl(1,\lvert e^{2\pi itx}-1\rvert\bigr)\,d\nu(x),
\]
and let $\beta_\nu$ be the group topology in which the sets $\{t:\rho_\nu(ct)<\delta\text{ for }c\in F\}$, with finite $F\subseteq\R$ and $\delta>0$, form a base at $0$. Every dilation is continuous for it.

\begin{theorem}\label{thm:measure}
There are a perfect compact set $P\subseteq(1,2)$ whose points are algebraically independent over $\mathbb Q$, and an atomless probability measure $\nu$ on $P$, with the following property. For every finite $F\subseteq\R$, every $\delta>0$ and every real $a$ there are arbitrarily large $t\in a+\Z$ with $\rho_\nu(ct)<\delta$ for all $c\in F$. Consequently $\beta_\nu$ is Hausdorff and coarser than $\tau_E$, the set $\Z$ is $\beta_\nu$-dense, and $\beta_\nu$ has no continuous character except the trivial one.
\end{theorem}
\begin{proof}
\emph{One finite step.} Let $x_1,\dots,x_N$ be algebraically independent over $\mathbb Q$, let $c_1,\dots,c_m$ and $a$ be real, and let $\varepsilon>0$. By the proof of \full{Lemma~11.4} we can delete at most $m$ of the $x_j$ so that the others are algebraically independent over $\mathbb Q(c_1,\dots,c_m)$. Then an integer combination of the numbers $c_ix_j$, over the kept $j$, is an integer only if it is $0$. So by Kronecker's theorem the closure of the orbit of the vector $(c_ix_j)$ in the torus contains $-a$ times this vector. Hence there are arbitrarily large integers $h$ with $\lVert(h+a)c_ix_j\rVert<\varepsilon$ for all $i$ and all kept $j$.

\emph{Uniformity.} The inequalities are strict, so the same $h$ and the same kept $j$ serve a neighbourhood of $(c_1,\dots,c_m,a)$. By compactness, for a given cutoff finitely many $h$ above it serve all $(c_1,\dots,c_m,a)$ in $[-m,m]^m\times[0,1]$. Hence there is $r>0$ such that the inequalities, with $2\varepsilon$, still hold when every $x_j$ is moved by at most $r$.

\emph{Construction.} Start in $(1,2)$. In step $s$ choose two points in each of the intervals of the previous step, all $2^s$ points algebraically independent. Apply the above with $m=s$, $\varepsilon=2^{-s}$ and cutoff $s$, and take around the points disjoint closed intervals inside the previous ones, of length at most $2^{-s}$ and so short that the inequalities persist, and that the first $s$ nonzero rational polynomials, in a fixed enumeration of all of them in all numbers of variables, have no zeros with arguments in different intervals. Let $P$ be the limit set and let $\nu$ give mass $2^{-s}$ to the part of $P$ in each interval of step $s$. Distinct points of $P$ lie in different intervals from some step on, so they are algebraically independent.

\emph{The property.} It suffices to take $a\in[0,1]$. For large $s$ the set $F$ is among the choices of $(c_1,\dots,c_s)$ in $[-s,s]^s$. The witness $t=h+a>s$ has $\lVert tcx\rVert<2^{1-s}$ for all $c\in F$ and all $x$ in all but at most $s$ of the $2^s$ intervals. Hence $\rho_\nu(ct)\le4\pi2^{-s}+s2^{-s}$.

\emph{Consequences.} We have $\rho_\nu(t)\le2\pi\lvert t\rvert\int\lvert x\rvert\,d\nu$, and $\rho_\nu(t)=0$ with $t\ne0$ would put $\nu$ on the countable set $t^{-1}\Z$. The set $\Z$ is dense because every coset $a+\Z$ meets every neighbourhood of $0$. A continuous character of $\beta_\nu$ is Euclidean continuous, so it is $t\mapsto bt$ modulo $1$. For $b=1$ it is not continuous, because $t$ can be taken in $\frac12+\Z$. If it were continuous for some $b\ne0$, composition with a dilation would make it continuous for $b=1$.
\end{proof}
Phases on $P$ together with $2P$ cannot be prescribed freely, since the phase at $2x$ is the square of the phase at $x$; the theorem asks only for what is compatible with this.

\begin{proposition}\label{prop:overlap}
Let $\nu_c$ be the image of the finite positive measure $\nu$ under $x\mapsto cx$. Let $c,c_1,\dots,c_m,a$ be real, and let $\lambda\ne0$ be a positive measure with $\lambda\le\nu_c$ and $\lambda\le\mu$, where $\mu$ is the image of $\sum_i\nu_{c_i}$ under $x\mapsto x+a$. Then the character $t\mapsto at$ modulo $1$ is $\beta_\nu$-continuous.
\end{proposition}
\begin{proof}
Let $0<\varepsilon<\frac14$ and $B=\{x:\lVert tx\rVert\ge\varepsilon\}$. If $\rho_\nu(ct)$ and all $\rho_\nu(c_it)$ are small enough, then $\nu_c(B)$ and all $\nu_{c_i}(B)$ are small, so that $\lambda(B)$ and $\lambda(B+a)$ are less than half of $\lambda(\R)$. So there is $x$ outside both sets, and $\lVert ta\rVert\le\lVert tx\rVert+\lVert t(x-a)\rVert<2\varepsilon$.
\end{proof}
So for the measure of Theorem~\ref{thm:measure} and $a\ne0$ the two measures $\nu_c$ and $\mu$ are mutually singular. In the proposition it is enough that some nonzero measure is absolutely continuous with respect to both $\nu_c$ and $\mu$, because then these two have a common nonzero part. Such an overlap has to come from different dilates or from parts of the measures: if a finite measure $\ne0$ has compact support $C$ and $a\ne0$, then its translate by $a$ is not absolutely continuous with respect to it, since $C+a$ is not contained in $C$.

\section{Formal verification}\label{sec:lean}
{\sloppy The following has been checked in Lean~4 with Mathlib, without \texttt{sorry} and with only the axioms \texttt{propext}, \texttt{Classical.choice} and \texttt{Quot.sound}, in \url{https://github.com/irinayar/MyPseudotopology-Lean}. Indices there start at $0$. The files \texttt{PVGThreeRigid.lean}, \texttt{PVGThreeDescribe.lean} and \texttt{PVGThreeDyadic.lean} are in commit \texttt{da963b5}; \texttt{PVGThreeServing.lean}, \texttt{PVGThreeBounded.lean}, \texttt{PVGThreeSquares.lean} and \texttt{PVGThreeGeneral.lean} in commit \texttt{ed93460}; \texttt{PVGThreeCountable.lean} in commit \texttt{7b20a52}; \texttt{PVGThreeSufficient.lean} and \texttt{PVGThreeClassify.lean} in commit \texttt{6502928}; \texttt{PVGThreeUpperGap.lean} in commit \texttt{7decc77}; \texttt{PVGThreeDimension.lean} and \texttt{PVGThreeShadow.lean} in commit \texttt{d2d9053}; \texttt{PVGThreeBaire.lean}, \texttt{PVGThreeCover.lean} and \texttt{PVGThreeThreshold.lean} in commit \texttt{6fec930}. Commit \texttt{fab8e35} adds files for the second assertion of Theorem~\ref{thm:dominated}, for Theorems~\ref{thm:threshold} to~\ref{thm:squeeze} and for the remarks named below.\par}
\begin{itemize}
\item Theorem~\ref{thm:descrigid}: \texttt{rig\_of\_finest\_of\_infinite\_nonzero}.
\item Theorem~\ref{thm:rigiddesc}: \textup{(a)} \texttt{finest\_lqc}; \textup{(b)} \texttt{gamAll\_le}, \texttt{finest\_of\_rig}; \textup{(c)} \texttt{allserving\_of\_rig}. Corollary~\ref{cor:equivalence}: \texttt{rig\_iff}.
\item Proposition~\ref{prop:bounded}: \texttt{rig\_of\_bounded}, \texttt{gam\_eq\_euclid\_of\_bounded}, \texttt{A\_eq\_singleton\_zero\_of\_bounded}.
\item Lemma~\ref{lem:tune}: \texttt{tune}. Theorem~\ref{thm:countablecoef}: \texttt{not\_rig\_of\_countable}. Corollary~\ref{cor:classify}: \texttt{rig\_iff\_bounded\_of\_countable}. Corollary~\ref{cor:squares}: \texttt{not\_rig\_of\_square\_shift}.
\item {\sloppy Theorem~\ref{thm:avoid}: \texttt{rig\_of\_avoids\_seq}. Corollary~\ref{cor:far}: \texttt{rig\_of\_far\_windows}. These two formal statements assume $L_1\ge2$.\par}
\item {\sloppy Theorem~\ref{thm:sparse}: \texttt{rig\_iff\_of\_upper\_gap} and \texttt{rig\_iff\_uncountable\_of\_upper\_gap}, for $L_1\ge2$. There the assumption is written as $k^{2s+1}\le C\,((c_k+1)^2-L_k)^s$ with integers $s\ge1$ and $C$; the two forms are equivalent, by taking $s\ge1/\eta$ in one direction and $\eta=1/s$ in the other. The bound for the number of divisors is proved in \texttt{PVGThreeClassify.lean}. Corollary~\ref{cor:examples}\textup{(a)}: \texttt{rig\_four\_pow} proves rigidity.\par}
\item {\sloppy Theorem~\ref{thm:dominated}: \texttt{not\_rig\_of\_dominated}; the assertion about $\gamma_\delta$ is \texttt{not\_finest\_lqc\_of\_dominated}, and \texttt{strict\_lqc\_refinement\_of\_dominated} for increasing $L_k$. Theorem~\ref{thm:shadow}: \texttt{exists\_not\_rig\_dimH}, where \textup{(b)} is stated as $k+1\le(\lfloor\log_2D_k\rfloor+1)(\lfloor\sqrt{D_k}\rfloor+2)$ with $D_k=(c_k+1)^2-L_k$ and indices from $0$; this implies \textup{(b)}, because logarithms are eventually smaller than every positive power. The bound $D_k=o(k^2)$ in the remarks after the theorem is \texttt{Shadow.tendsto\_D\_div\_index\_sq}.\par}
\item {\sloppy Lemma~\ref{lem:uniform}: \texttt{unif}. Theorem~\ref{thm:classes}: \texttt{rig\_of\_classes}. Theorem~\ref{thm:covers}: \texttt{not\_rig\_of\_covers}. Theorem~\ref{thm:threshold}: \texttt{Construction.theorem\_4\_19}, for every enumeration of the pairs and every choice of the $m_k$ as in its statement. The remarks that the assumption of Theorem~\ref{thm:avoid} implies that of Theorem~\ref{thm:classes}, and that it fails in case~\textup{(a)} of Theorem~\ref{thm:threshold}: \texttt{one\_class\_hypotheses\_of\_window\_avoidance} and \texttt{Construction.not\_window\_avoidance\_const}.\par}
\item {\sloppy Theorem~\ref{thm:levels}: \texttt{rig\_of\_levels}. Theorem~\ref{thm:levelcovers}: \texttt{theorem\_4\_21}. Theorem~\ref{thm:gapexample}: \texttt{LevelExample.BlockLayout.theorem\_4\_22}. Theorem~\ref{thm:squeeze}: \texttt{squeeze\_sufficient} and \texttt{squeeze\_necessary}; there $n$ and $K$ are shifted by one.\par}
\item {\sloppy Theorem~\ref{thm:density}: \texttt{rig\_of\_density}; Corollary~\ref{cor:two}: \texttt{rig\_iff\_of\_square\_gap}, in the file \texttt{PVGThreeDensity.lean}, commit \texttt{fa48d8d}. There the assumption $L_k\ge ck^{\alpha}$ is written as $(k+1)^{4s+1}\le CL_k^{s}$ with integers $s\ge1$ and $C$, and the choice of a subsequence in the proof is replaced by the counting argument stated after the theorem, \texttt{finite\_incidence}. For the sequence of the example after Corollary~\ref{cor:two}, \texttt{rig\_exL} proves rigidity.\par}
\item {\sloppy Lemma~\ref{lem:conic}: \texttt{card\_conic\_le}; Theorem~\ref{thm:quartic}: \texttt{rig\_iff\_quartic}, in the file \texttt{PVGThreeQuartic.lean}, commit \texttt{cb89a2b}. The formal proof takes $N=t^8$. The two sequences named after the theorem: \texttt{rig\_quartic\_one} and \texttt{not\_rig\_quartic\_two}.\par}
\item {\sloppy Theorem~\ref{thm:quarticgen}: \texttt{rig\_iff\_quartic\_general}, in the file \texttt{PVGThreeQuarticGeneral.lean}, commit \texttt{d8402d5}. The formal proof takes $N=t^{16}$. The sequence $k^4+k$: \texttt{rig\_quartic\_linear}.\par}
\item {\sloppy Proposition~\ref{prop:pell}: \texttt{not\_rig\_pell}, in the file \texttt{PVGThreePell.lean}, commit \texttt{54f25bd}.\par}
\item {\sloppy The proposition on the cluster bound in Section~\ref{sec:other}, for sequences with $s_0\ge1$ and $s_{n+1}\ge4s_n$, as in its proof: \texttt{cluster\_bound\_piece}, in the file \texttt{PVGThreeClusterBound.lean}, commit \texttt{398a13d}. The windows are stated by a finite set of at most $q$ indices, the points of a piece by \texttt{piece\_subset}. For $2^{n^2}$ with $q=1$: \texttt{cluster\_bound\_two\_pow\_sq}. The example after it, stated as: for every $B$ there is $N$ with $Bx\le y$ for $x<y$ in the set of the numbers $M_it^j$ with $x\ge N$, which is equivalent to $s_{n+1}/s_n\to\infty$ for the increasing enumeration (the equivalence is not formalized): \texttt{Xset\_superlacunary} and \texttt{cluster\_example}, in \texttt{PVGThreeClusterExample.lean}, commit \texttt{398a13d}. The example with the windows after Theorem~\ref{thm:squeeze}: \texttt{lex\_oldServes} and \texttt{lex\_not\_kServes}, in \texttt{PVGThreeWindowExample.lean}, commit \texttt{398a13d}, with the indices of the text.\par}
\item {\sloppy Theorem~\ref{thm:geom}\textup{(c)}: \texttt{ideal\_pow\_iff} and \texttt{ideal\_pow\_iff\_gt}, in the file \texttt{PVGThreeGeometricIdeal.lean}, commit \texttt{9d33ceb} (only comments were corrected in commit \texttt{14af1d5}). The ideal is defined by \texttt{InIdeal q A}, that $A$ lies in a piece $[-m,m]+a_1G_q+\dots+a_kG_q$; the first statement is $A\in\mathcal G_q$ if and only if $A\in\mathcal G_{q^r}$ for every $r\ge1$ and every real $q$, the second is the equality of the two families for $q>1$. \texttt{Icc\_inIdeal} shows that every bounded interval is in the family. Parts \textup{(a)} and \textup{(b)} of the theorem are not formalized.\par}
\item {\sloppy Theorem~\ref{thm:geombases}, the implication from \textup{(c)} to \textup{(b)}: \texttt{ideal\_eq\_of\_rational\_ratio} and \texttt{ideal\_family\_eq\_of\_rational\_ratio}, in the file \texttt{PVGThreeGeometricBases.lean}, commit \texttt{c1cc763}. If $v\log p=u\log q$ with positive integers $u,v$, then $\mathcal G_p$ and $\mathcal G_q$ coincide; the proof puts $r=\exp(\log q/v)$ and uses the previous item twice. The equality of the two PVGs, the implication from \textup{(a)} to \textup{(c)} and the converse are not formalized.\par}
\item Not formalized: the paragraphs after Question~\ref{q:depth}, the other remarks after Corollary~\ref{cor:two}, Theorems~\ref{thm:oneclass} and~\ref{thm:periodic}, Corollary~\ref{cor:quarticall}, the remark on the square distances after Proposition~\ref{prop:pell}, Proposition~\ref{prop:siegel}, Section~\ref{sec:countfinest}, Section~\ref{sec:nearsq}, Section~\ref{sec:fullremarks}, Section~\ref{sec:other} except the cluster bound and its example, Theorem~\ref{thm:geom}\textup{(c)} and the implication in Theorem~\ref{thm:geombases} named above, Section~\ref{sec:measure}, the further remarks added to Section~\ref{sec:rigid} on the counting assumption, on the bound $1+2C/\sqrt D$, on $k^4+k^2$ and on the two distributions, the general form of Lemma~\ref{lem:uniform}, the closed subgroup before it and the submeasure after Theorem~\ref{thm:covers}, the total boundedness lemma before Definition~\ref{def:rigid}, the groups $2\Z$ and $\frac12\Z$ after Corollary~\ref{cor:examples}, the separation of the places in Theorems~\ref{thm:oneclass} and~\ref{thm:periodic}, all of Section~\ref{sec:arith}, the consequences for $\zeta$ in Section~\ref{sec:recalled}, the paragraphs on finitely many terms, on a constant factor and on one level, and the remarks after Theorems~\ref{thm:levels}, \ref{thm:levelcovers} and~\ref{thm:squeeze} except the example with the windows.
\end{itemize}
The theorem of Kalton and Roberts is an assumption of \texttt{finest\_of\_rig}, \texttt{rig\_iff} and \texttt{allserving\_of\_rig}; it is not formalized. All files whose names begin with \texttt{PVGThree}, 44 of them in commit \texttt{fab8e35}, were built together with Lean~4.35.0; no build of the whole repository was run. The files of commits \texttt{fa48d8d}, \texttt{cb89a2b}, \texttt{d8402d5} and \texttt{54f25bd} were built later, with the files that they import; the three files of commit \texttt{398a13d} and the file of commit \texttt{9d33ceb} import Mathlib only; the file of commit \texttt{c1cc763} imports that of commit \texttt{9d33ceb}.

\section{Open questions}\label{sec:open}
Questions with a number in brackets are stated as open in~\cite{PVGtwo}, Question~\ref{q:rigidity} here in a sharper form; Questions~\ref{q:general} and~\ref{q:geom} are new.

\subsection{Group topologies between the Bohr and the Euclidean topology}
\begin{question}[{\two{Question~9.7}}]\label{q:served}
Which sets $A\subseteq\R$ can be served? Is there a description that does not quantify over topologies?
\end{question}
\begin{question}[{\two{Question~9.7}}]\label{q:maximal}
Is there a set that can be served and is maximal with this property? It would be a vector space over $\mathbb Q$ \two{Corollary~7.13(c)}, and by Theorem~\ref{thm:countfinest} it would be uncountable.
\end{question}
\begin{question}[{\two{Question~9.7}}]\label{q:rigidity}
Which sequences $\delta_k\to0$ with infinitely many nonzero terms are rigid? For $\delta_k=2^{-L_k}$ with countable $A(\delta)$ see Corollary~\ref{cor:classify}. What remains for these sequences is to decide which of those with unbounded gaps $L_{k+1}-L_k$ and uncountable $A(\delta)$ are rigid. Theorems~\ref{thm:avoid} and~\ref{thm:sparse} show that many of them are, and Theorem~\ref{thm:shadow} that not all are. Theorem~\ref{thm:squeeze} places rigidity between two conditions that differ only in the order of the quantifiers over $K$ and $(h_i)$. Is rigidity equivalent to one of them, for dyadic sequences for which all dyadic rationals are coefficients? Corollary~\ref{cor:two} treats the exponent $2$ when $L_k\ge ck^{\alpha}$ with $\alpha>4$. Is this growth assumption needed, for instance when $(c_k+1)^2-L_k\ge ck^2$ and $L_k$ is of order $k^4$? By Theorems~\ref{thm:oneclass} and~\ref{thm:periodic} the one-class assumption of Theorem~\ref{thm:classes}, and even every eventually periodic splitting, can then fail, but we do not know whether rigidity can. For polynomials of degree $4$ with integer coefficients and a square leading coefficient the question is settled by Theorem~\ref{thm:quarticgen} and Corollary~\ref{cor:quarticall}. Among the polynomials whose leading coefficient is not a square, some give sequences that are not rigid (Propositions~\ref{prop:pell} and~\ref{prop:siegel}). In general the question is open; we do not know the answer for $2^{-2k^4}$ (see Section~\ref{sec:nearsq}). By Corollary~\ref{cor:equivalence} this is also the question of when the finest topology that serves $A(\delta)$ is generated by the parity topologies. We also do not know whether the sequences of Theorem~\ref{thm:threshold}\textup{(b)}, which are not rigid, satisfy the assumption of Theorem~\ref{thm:dominated} for some integers $M_i$. We believe that they do not, but we have no proof.
\end{question}
\begin{question}\label{q:general}
Let $\delta_k\to0$ be arbitrary, with infinitely many nonzero terms. If $\delta$ is rigid, is the finest topology that serves $A(\delta)$ generated by the parity topologies $\gamma_{\delta,\theta}$? The converse holds by Theorem~\ref{thm:descrigid}.
\end{question}

\subsection{The topological modification and related structures}
\begin{question}[{\two{Question~9.1}}]\label{q:modification}
Is there a more explicit description of the topological modification of $\xi$, for example of its neighbourhoods of $0$, that does not quantify over all members of the ideal?
\end{question}
\begin{question}[{\two{Question~9.2}}]\label{q:hejcman}
How do the PVG structures on the real line compare with the classification of vector group topologies on the real line due to Hejcman?
\end{question}
\begin{question}[{\two{Question~9.3}}]\label{q:recur}
Does the topology $\beta$ of \full{Theorem~11.6}, constructed without the properties $(Q_n)$, have the recurrence property of \full{Theorem~11.8}?
\end{question}
\subsection{Compact PVGs and limits of lacunary sequences}
Here $K$ is the Bohr compactification of $\R$ and $e\colon\R\to K$ the canonical map, $D_c$ is as in Section~\ref{sec:other}, and $L_y(U)$ is the limit of $e(y_n)$ along an ultrafilter $U$ on $\N$. With the scalar multiplication $(c,g)\mapsto D_cg$ the group $K$ is a real vector space, in which $e(\R)$ is a one-dimensional subspace; spans in $K$ are taken for this multiplication. A subspace $G$ of $K$ is called \emph{admissible} if $G\cap e(\R)=\{0\}$ \full{Section~9}; this is not the admissibility of a pair $(\tau_B,\mathcal I)$. A real sequence $y$ is \emph{lacunary} if $y_1\ne0$ and $\lvert y_{k+1}\rvert\ge4\lvert y_k\rvert$ for all $k$. For an infinite set $C\subseteq\N$ let $C^*$ be the set of the free ultrafilters on $\N$ that contain $C$, and put $\Delta_y(C)=\{L_y(U)-L_y(V):U,V\in C^*\}$; and in the same way $B^*$ for an infinite set $B\subseteq\N$.
\begin{question}[{\two{Question~9.4}}]\label{q:compactFU}
Is there a real linear map $\pi\colon K\to\R$ with $\pi(e(x))=x$ such that the compact Hausdorff PVG $(\R,\eta_{\ker\pi})$ of \full{Corollary~9.12} is Fr\'echet--Urysohn? Is it sequentially compact for some such $\pi$? See \full{Remark~18.8}.
\end{question}
\begin{question}[{\two{Question~9.5}}]\label{q:R}
Let $y$ and $\rho$ be sequences as in \full{Remark~18.9}, with $\rho$ dominated by $y$ at every depth in the sense used there. Is there an infinite $C\subseteq\N$ such that the real span of the limits $L_y(U)$, $U$ free, and of the differences $L_\rho(U)-L_\rho(V)$, $U,V\in C^*$, meets $e(\R)$ only in $0$?
\end{question}
\begin{question}[{\two{Question~9.6}}]\label{q:depth}
Can the span in \full{Proposition~10.12} fail to be admissible for every $B'$ when $y'$ is a block sum $\sum_{s\le t}c_{t,s}y_s$ such that $y$ is not a finite combination of shifts of $y'$ with constant coefficients? Here $B'$, $y$ and $y'$ are as there. See \full{Remark~10.13}.
\end{question}
\noindent\textbf{What we can say about Questions~\ref{q:R} and~\ref{q:depth}.} The following has been checked by hand and read once by a second reader. Points~(1) and~(2) and the estimate in point~(3) are proved; what is missing is stated in each point.

\noindent\emph{(1) One sequence imposes nothing.} Let $|y_{s+1}|/|y_s|\to\infty$. By \full{Theorem~10.5} every nonzero finite real combination of limits $L_y(U)$ along distinct free ultrafilters lies outside $e(\R)$. So $e(1)$ and the $L_y(U)$ are linearly independent, and the values of $\pi$ on the $L_y(U)$ can be prescribed (extend by a Hamel basis, with $\pi(e(a))=a$). The difficulty is the coherence of different sequences; for countably many sequences with merged scales see \full{Proposition~10.8}. Some restriction of the sets $B_y$ is needed. Suppose $\pi\circ L_y$ were constant on all free ultrafilters for every $y$. Let $z_n=1$ for even $n$ and $z_n=0$ for odd $n$, let $U$ and $V$ be free ultrafilters containing the even and the odd numbers, and put $y'=y+z$; this is again superlacunary after finitely many terms. Then $L_{y'}(U)-L_{y'}(V)=L_y(U)-L_y(V)+e(1)$ would be mapped to $0$, but $\pi(e(1))=1$. This does not show that no $\pi$ exists with suitably chosen infinite sets $B_y$.

\noindent\emph{(2) Reduction of the dominated case.} Let $y$ and its set $B$ be as in \full{Proposition~10.12}, and let $y'$ be a sequence with $|y'_{t+1}|/|y'_t|\to\infty$. Put $d(t)=\inf_{b\in B}\lvert\log(\lvert y'_t\rvert/\lvert y_b\rvert)\rvert$. If $d$ is unbounded along an infinite set, \full{Lemma~10.11} applies there. Suppose $d$ is bounded. Since the quotients of $y|B$ tend to infinity, for large $t$ there is exactly one $b_t\in B$ with $\lvert y_{b_t}\rvert/\lvert y'_t\rvert$ in a fixed compact interval, and $t\mapsto b_t$ is injective. Thin to a set on which $y_{b_t}/y'_t\to r\ne0$ and put $\rho_t=y_{b_t}-ry'_t=o(\lvert y'_t\rvert)$. The limit of $e(y_{b_t})$ along a free ultrafilter $U$ is $L_y(b_*U)$, where $b_*U$ is the image of $U$ under $t\mapsto b_t$; the image ultrafilter $b_*U$ belongs to $B^*$. Put $W=\operatorname{span}\Delta_y(B)$. So
\[
L_{y'}(U)-L_{y'}(V)=D_{1/r}\bigl(L_y(b_*U)-L_y(b_*V)\bigr)-D_{1/r}\bigl(L_\rho(U)-L_\rho(V)\bigr).
\]
The first term lies in the old span $W$, which is invariant under the $D_c$. So for every infinite set $C$ in the domain, $W+\operatorname{span}\Delta_{y'}(C)=W+\operatorname{span}\Delta_\rho(C)$: the successor problem for $(y',B)$ is the same as for $(y|B,\rho)$, where $\rho$ is of strictly smaller order than $y'$. If $\rho$ is again dominated by $y|B$ the reduction is repeated, and each repetition may need a further infinite thinning. If a convergent or separated remainder is reached after finitely many steps, \full{Proposition~10.12} applies. A common infinite set, or a uniform bound on the number of steps, is not known; this happens when $y'_t$ is to leading order a sum of a growing number of terms $y_s$, for instance $\sum_{s\le t}s\,y_s$ with $y_{s+1}/y_s$ of order $s$, which is the case of Question~\ref{q:depth}. Question~\ref{q:R} asks for the statement that results.

\noindent\emph{(3) A conditional estimate.} Let $y_s>0$ and $m_s=y_{s+1}/y_s\to\infty$, with $m_s\ge2$. For prescribed phases $\theta_s\in\R/\Z$ there is $b$ with $\lVert by_s-\theta_s\rVert\le1/m_s$ for all large $s$: take $b_S$ with $b_Sy_S\equiv\theta_S$ for a large $S$, and then recursively $b_{s+1}$ with $b_{s+1}y_{s+1}\equiv\theta_{s+1}$ and $\lvert b_{s+1}-b_s\rvert\le1/(2y_{s+1})$; the limit $b$ satisfies $\lVert by_s-\theta_s\rVert\le(y_s/2)\sum_{j>s}1/y_j\le1/m_s$, and $b$ can be taken in any given interval. Let $\rho_t=\sum_sa_{t,s}y_s+r_t$ with integer digits $\lvert a_{t,s}\rvert\le D$ and bounded remainder $r_t$, and suppose that the digits of row $t$ vanish for $s<N_t$, where $N_t\to\infty$, and that $\sum_s1/m_s<\infty$. Then
\[
\Bigl\lVert b\rho_t-\sum_sa_{t,s}\theta_s-br_t\Bigr\rVert\le D\sum_{s\ge N_t}\frac1{m_s}\longrightarrow0 .
\]
So the phase of one multiple $b$ along such a sequence is controlled. This is not a proof of admissibility. With several real multipliers $\beta_1,\dots,\beta_k$ the phases of $\beta_jby_s$ must be prescribed together. Linear independence of $1,\beta_1,\dots,\beta_k$ over $\mathbb Q$ is sufficient for that but not necessary: one can prescribe compatible phases on a $\mathbb Q$-basis of their span. What is missing is a summable simultaneous error, and an argument for rows whose supports overlap. The case $\sum1/m_s=\infty$ with weights comparable to $m_s$, and Question~\ref{q:R}, remain open.

\noindent\emph{(4) A recursion under the continuum hypothesis.} Assume CH and enumerate the lacunary sequences as $y_\alpha$, $\alpha<\omega_1$. The natural attempt is to choose infinite sets $B_\alpha$ so that the union of all chosen scale sets $\{\lvert y_{\beta,b}\rvert:b\in B_\beta\}$ stays one lacunary set $\hat y$; then every old span lies in the span of the $L_{\hat y}(U)$, which meets $e(\R)$ only in $0$. This does not work. Let $x_n=2^{2^n}$ and $y=2x$. The sequence $y$ is of depth one over $x$ with zero remainder, but for every infinite $B'$ the scale sets of $x$ and of $y|B'$ contain pairs $x_n$, $2x_n$ of ratio $2$ for infinitely many $n$. Moreover the sequences $ax_n$, $1<a<2$, are all of depth one over $x$, and their scale sets are pairwise disjoint; keeping one value of each would give uncountably many reals, so some bounded interval would contain infinitely many of them before some countable stage. Hence no recursion with that invariant reaches $\omega_1$, and thinning the old sets does not repair it. (The first example only obstructs keeping all old scales; the family $ax_n$ obstructs the global invariant even if the old scales are thinned: for $1<a<b<2$ the equation $ax_n=bx_m$ forces $n=m$, because successive terms of $x$ have ratio at least $2$, and then $a=b$.)

What does work is a weaker invariant. Keep a family $X$ of positive superlacunary base sequences such that for every finite subfamily the increasing enumeration of the merged magnitudes is superlacunary; no condition is put on the union of all of $X$. Let $M_X$ be the span of the $L_x(U)$, $x\in X$, $U$ free, understood to be invariant under the dilations $D_c$, that is, the set of the finite sums of terms $D_cL_x(U)$. An element of $M_X$ uses finitely many sequences of $X$; merge them into one superlacunary sequence and apply \full{Theorem~10.5}. So $M_X\cap e(\R)=\{0\}$. Suppose a new sequence $y$ has, on an infinite set $C$, a representation
\[
y_t=\sum_{j=1}^dc_jx^{(j)}_{\sigma_j(t)}+\tau_t ,
\]
with $d$ finite, $x^{(j)}\in X$, finite-to-one maps $\sigma_j$, and $\tau_t$ either convergent or with $|\tau_t|\to\infty$ and $\inf_n\lvert\log(\lvert\tau_t\rvert/x_n)\rvert\to\infty$ along $C$ for every fixed $x\in X$. In the second case thin $C$ so that $|\tau|$ is superlacunary of constant sign, and add $|\tau|$ to $X$. Then the differences $L_y(U)-L_y(V)$, $U,V$ free on $C$, lie in $M_{X}$ for the new family, and no set chosen earlier is changed. So no thinning is needed at limit stages, and if every sequence considered has such a representation, the span of all chosen differences meets $e(\R)$ only in $0$ (put $\pi=0$ on it and extend). The family $ax$ is handled by the single base $x$ with the coefficients $a$. We do not know that every lacunary sequence has such a representation; infinite depth and variable coefficients are open, and this leaves Question~\ref{q:compactFU} undecided.

A second mechanism uses CH. Suppose that for every finite set $F$ of earlier stages and every infinite $E\subseteq\N$ there is an infinite $C\subseteq E$ such that the span of the old differences of the stages in $F$ and $\Delta_y(C)$ is admissible. Enumerate the finite sets $F_n$ of earlier stages, choose decreasing infinite sets $E_n$ with $E_{n+1}$ good for $F_n$, and let $C=\{c_n\}$ with $c_n\in E_n$ increasing. Then $C\subseteq^*E_{n+1}$ for all $n$, that is, $C\setminus E_{n+1}$ is finite; free ultrafilters ignore finite changes, and a relation among the differences involves only finitely many sequences, so $C$ is good for every finite $F$. The hypothesis is strong. Separate sets of indices, for instance the even and the odd numbers, need not have a common infinite pseudo-intersection, and \full{Proposition~10.12} alone does not supply the hypothesis for fixed old choices and arbitrary finite $F$. Sequences of infinite depth, such as the partial sums of a base, are a separate matter; Proposition~\ref{prop:partialsums} treats their limits.

\subsection{Other sequences}
\begin{question}\label{q:geom}
Let $p,q\ge2$ be multiplicatively independent integers. What is the finest PVG that is coarser than $\xi_{(p)}$ and $\xi_{(q)}$? Is it the PVG of the ideal $\mathcal I_{(p)}+\mathcal I_{(q)}$? And is the Euclidean convergence the coarsest PVG that is finer than both of them, for instance for $p=2$ and $q=3$?
\end{question}

\section*{Acknowledgement}
\phantomsection\addcontentsline{toc}{section}{Acknowledgement}
{\sloppy The author acknowledges OpenAI's Codex, ChatGPT and Anthropic's Claude for assistance with mathematical discussion, review and exposition. The author thanks the developers and the community of Lean and Mathlib. The author assumes responsibility for the final content and any remaining errors.\par}

\end{document}